\documentclass[11pt]{article}
\usepackage[T1]{fontenc}
\usepackage{lmodern}
\usepackage[margin=1in]{geometry}
\usepackage{amsmath,amssymb,amsthm,mathtools}
\usepackage{microtype}
\usepackage{needspace}
\usepackage[numbers,sort&compress]{natbib}
\usepackage{xurl}
\usepackage[colorlinks=true,linkcolor=blue,citecolor=blue,urlcolor=blue]{hyperref}
\numberwithin{equation}{section}
\newtheorem{theorem}{Theorem}[section]
\newtheorem{proposition}[theorem]{Proposition}
\newtheorem{lemma}[theorem]{Lemma}
\newtheorem{corollary}[theorem]{Corollary}
\theoremstyle{remark}

\newcommand{\R}{\mathbb R}
\newcommand{\C}{\mathbb C}
\newcommand{\D}{\mathcal D}
\newcommand{\Db}{\overline{\mathcal D}}
\newcommand{\ip}[2]{\langle #1,#2\rangle}
\newcommand{\norm}[1]{\lVert #1\rVert}
\newcommand{\abs}[1]{\lvert #1\rvert}
\DeclareMathOperator{\spn}{span}
\renewcommand{\Re}{\operatorname{Re}}
\renewcommand{\Im}{\operatorname{Im}}
\title{Minimizing triple junctions and Jacobi fields\\for planar Allen--Cahn systems}
\author{Weiwei Ao, Mingwen Fei, Juncheng Wei and Lukang Yan}
\date{}
\begin{document}
\maketitle
\begin{abstract}
We classify the entire minimizers of the planar Allen--Cahn system for
a class of three-well potentials of the form $W=|f|^2/2$, where $f$ is
a cubic polynomial. We assume that each pair of wells admits a heteroclinic
connection and that the three critical values of a primitive of $f$ are
not collinear. Apart from the constant and one-dimensional solutions,
every entire minimizer is a rigid motion of a single triple junction.
This junction is a diffeomorphism onto the domain enclosed by the three
heteroclinic trajectories. The classification persists under small, compactly supported $C^4$
perturbations in a fixed ball that preserve equal well depths. For both classes of potentials, the two translation fields span the bounded
kernel at the junction. We determine the dimension of the space of Jacobi
fields at each exponential growth rate. Below a threshold determined by
the Hessians at the wells, the dimension increases according to the spectra
of the transverse linearized operators. At the threshold it becomes infinite.
\end{abstract}

\section{Introduction}
\label{sec:introduction}

We consider the planar Allen--Cahn system
\begin{equation}
 -\Delta U+\nabla W(U)=0\quad\hbox{in }\R^2,
 \qquad U:\R^2\longrightarrow\R^2.
 \label{eq:allen-cahn}
\end{equation}
We classify the entire minimizers for two classes of three-well potentials
without prescribing their behavior at infinity. At a minimizing junction
we determine the dimension of the space of Jacobi fields at each exponential
growth rate, including the first rate at which fields other than infinitesimal
rigid motions occur.

We call $u\in H^1_{\rm loc}(\R^2;\R^2)$ an entire minimizer for $V$
if it minimizes the energy with density $\frac12|\nabla u|^2+V(u)$
under all compactly supported $H^1$ perturbations. A blow-down is an $L^1_{\rm loc}$
limit of $u(R_k\,\cdot)$ for some $R_k\to\infty$. We say that $u$ is three-phase if some blow-down consists of three sectors of
positive opening, each occupied by a different well.

For each junction $U$ with potential $V$ considered here, the linearized operator
\begin{equation}
 H=-\Delta+D^2V(U)
 \label{eq:linearized}
\end{equation}
annihilates the bounded translation fields $U_{x_1}$, $U_{x_2}$ and
the rotation field $x^\perp\cdot\nabla U$, which grows linearly along
each ray. Here $x^\perp=(-x_2,x_1)$. A Jacobi field is a real $C^2$
solution of $H\phi=0$ in $\R^2$.

Bronsard--Gui--Schatzman \cite{BronsardGuiSchatzman1996} and Fusco
\cite{Fusco2024Junctions} constructed junctions under symmetry assumptions.
S\'aez Trumper \cite{SaezTrumper2009} studied prescribed behavior at
infinity. Alikakos--Geng \cite{AlikakosGeng2024} and Sandier--Sternberg
\cite{SandierSternberg2024} obtained minimizing triple junctions without
imposing symmetry. Alikakos--Geng \cite[Theorem~1.2]{AlikakosGengGeneral2023}
also treated unequal tensions satisfying the strict triangle inequalities.
See \cite{BronsardSandierSternberg2026} for the equality case and \cite{AlikakosFuscoGeng2026FourJunction} for minimizing four-junctions.

Sandier--Sternberg \cite{SandierSternberg2024} classified the possible
blow-downs for three wells. Under their assumptions, a single two-phase
blow-down consisting of two half-planes implies one-dimensional symmetry. When
the tensions are equal, Geng \cite[Theorem~1.2]{Geng2025BlowDown} constructed
a minimizer with a unique triple-junction blow-down. Geng also proved that
minimizers with this blow-down converge along each end to a fixed translate of
the corresponding profile \cite{Geng2025Rigidity}. The assumptions include
nondegeneracy and uniqueness up to translation of the minimizing connections. For a $D_3$-symmetric quartic potential, Geng
\cite[Theorem~1.2]{Geng2026Classification} classified all bounded
entire minimizers and found the junction explicitly. We treat a class
of potentials $|f|^2/2$ with $f$ cubic and their small perturbations
preserving equal well depths.

We identify the physical and target planes with $\C$ and use the
real scalar product $z\cdot w=\operatorname{Re}(\bar z w)$. We take
\begin{equation}
 f(z)=c\prod_{j=1}^3(z-a_j),\qquad c\ne0,
 \qquad W(z)=\frac12|f(z)|^2,\qquad F'=f.
 \label{eq:potential}
\end{equation}
The zeros $a_j$ are distinct and $W(z)=|c|^2\prod_j|z-a_j|^2/2$.
We assume that each pair of wells admits a finite-energy heteroclinic
connection for $q''=\nabla W(q)$ and that the critical values
$b_j=F(a_j)$ are noncollinear. We order the $b_j$ counterclockwise
and use cyclic indices to define
\begin{equation}
 K=\operatorname{conv}\{b_1,b_2,b_3\},\qquad
 \sigma_i=|b_{i+1}-b_i|,\qquad
 n_i=\frac{b_{i+1}-b_i}{\sigma_i},\qquad e_i=-\mathrm{i}\,n_i.
 \label{eq:geometry}
\end{equation}
The $e_i$ are the outward normals to the sides of $K$ and satisfy
\begin{equation}
 \sum_{i=1}^3\sigma_i e_i=0.
 \label{eq:young}
\end{equation}
The surface tensions are the side lengths $\sigma_i$ of $K$.
Abraham--Townsend \cite[Section~4]{AbrahamTownsend1991} studied
the geometry of the connecting orbits. Alikakos--Betel\'{u}--Chen
\cite{AlikakosBeteluChen2006} described these orbits and computed
their actions in terms of $F$. By Lemma~\ref{lem:connections}, the three
trajectories enclose a domain $\mathcal O$ which $F$ maps
biholomorphically onto $K^\circ$. We normalize the connection $Q_i$
from $a_i$ to $a_{i+1}$ by
\begin{equation}
 \int_\R|Q_i'|^2\,dt=\sigma_i,\qquad
 \int_\R t|Q_i'|^2\,dt=0.
 \label{eq:centering}
\end{equation}
The second condition fixes the transverse translation.

\Needspace{7\baselineskip}
Consider, for instance,
\[
 W_*(z)=\frac12|1-z^3|^2,\qquad
 W_\varepsilon(z)=\frac12|(z^2-1)(z-i\varepsilon)|^2.
\]
The triangle $K$ is equilateral for $W_*$. Both assumptions hold for
$W_\varepsilon$ when $\varepsilon>\sqrt{2\sqrt3-3}$
\cite[Example~3 and Proposition~5.2]{AlikakosBeteluChen2006}.
For large $\varepsilon$, $K$ is acute and isosceles but not equilateral.
Section~\ref{sec:construction} verifies these assertions and shows that
Geng's quartic potential lies outside both classes. The assumptions are
invariant under translations, rotations and uniform dilations of the
target plane and multiplication of the potential by a positive constant.

Write $S_j$ for the closed normal cone of $K$ at $b_j$,
$\Gamma=\bigcup_i\R_+e_i$, and $d(x)=\operatorname{dist}(x,\Gamma)$.
We call a bounded $C^2$ solution of \eqref{eq:allen-cahn} a
\emph{centered triple junction} if there exist $C,\kappa,\theta,S>0$
such that
\begin{equation}
 |U(x)-a_j|+|\nabla U(x)|+|D^2U(x)|
 \le Ce^{-\kappa d(x)}\qquad(x\in S_j),
 \label{eq:phase-decay}
\end{equation}
and
\begin{equation}
 \sum_{k=0}^2\big|D_{s,t}^k\{U(se_i+tn_i)-Q_i(t)\}\big|
 \le Ce^{-\kappa s}\qquad(s\ge S,\ |t|\le\theta s).
 \label{eq:end-decay}
\end{equation}
Here $i,j\in\{1,2,3\}$. The constants may depend on the potential
and need not be uniform as $K$ degenerates.
For applications in bounded domains, \eqref{eq:acute-whole-line} and
interior estimates give exponential convergence on full transverse
lines in $C^{2,\alpha}(\R)$, $0<\alpha<1$, when all successive angles
exceed $\pi/2$. For $W$ this means that $K$ is acute.
Write $\D=\partial_{x_1}-i\partial_{x_2}$.

Jendrej--Smyrnelis \cite{JendrejSmyrnelis2022} proved nondegeneracy
of the one-dimensional connections for potentials of the form
\eqref{eq:potential}. Thus each end has a single translation mode
$Q_i'$. Our first theorem determines which combinations of these
modes extend to bounded Jacobi fields on the plane.

\begin{theorem}
\label{thm:main}
The system \eqref{eq:allen-cahn} has a unique centered minimizing triple
junction $U$. It is smooth, takes values in $\mathcal O$ and satisfies
\begin{equation}
 \D U=\overline{f(U)}.
 \label{eq:first-order}
\end{equation}
The entire minimizers for $W$ are precisely
\[
 a_i,\qquad Q_i(x\cdot\nu-h),\qquad U(O^T(x-y)),
\]
where $i\in\{1,2,3\}$, $\nu\in S^1$, $h\in\R$, $O\in O(2)$ and
$y\in\R^2$. In the last case $O$ and $y$ are unique.

For some $\varepsilon_*>0$, every Jacobi field at $U$ of growth
$O(e^{\varepsilon_*|x|})$ has the form
\begin{equation}
 \phi=\xi\cdot\nabla U+\omega x^\perp\cdot\nabla U,
 \qquad \xi\in\R^2,\quad\omega\in\R.
 \label{eq:rigid-kernel-main}
\end{equation}
The bounded Jacobi fields are precisely the translations ($\omega=0$).
\end{theorem}

The labeled sectors fix $O=I$ even for unequal tensions. Thus a minimizer
with the asymptotics \eqref{eq:phase-decay}--\eqref{eq:end-decay} and
profiles $Q_i(t-h_i)$ is $U(x-y)$ with $h_i=y\cdot n_i$.
Since the $n_i$ span $\R^2$, \eqref{eq:young} shows that these equations
have a unique solution precisely when $\sum_i\sigma_i h_i=0$.
For end positions of $\zeta$-instantons see
\cite[Section~14, Fig.~136]{GaiottoMooreWitten2015}.

By \eqref{eq:rigid-kernel-main}, every polynomially growing Jacobi field
is a rigid motion field. A nonzero translation field approaches a nonzero
multiple of $Q_i'$ on some end, so it neither decays nor belongs to $L^2$.
For translation modes of domain walls see \cite{ItoNaganumaOdaSakai2000},
and for the spectrum in symmetry-restricted spaces see \cite{Kusche2006Spectral}. Alikakos--Fusco
\cite[Theorem~1.8, H5 and H6]{AlikakosFusco2016Rigidity} assumed
uniqueness under their decay condition and a trivial $W^{2,2}$ kernel
in the equivariant class.

Gibbons--Townsend \cite{GibbonsTownsend1999} derived a first-order equation
for intersecting domain walls. For $\lambda\in\C\setminus\{0\}$,
$\Phi(z)=U(\lambda\bar z)$ solves
the $\zeta$-instanton equation
$(\partial_{x_1}+i\partial_{x_2})\Phi=\lambda\overline{f(\Phi)}$
with constant metric, up to normalization.
For prescribed asymptotics, Kapranov--Kontsevich--Soibelman
\cite[Remarks~14.11(b) in arXiv:1408.2673v1]{KapranovKontsevichSoibelman2016}
suggested a bijection onto the polygon interior after composition
with the superpotential. For one complex field, Khan--Moore
\cite[Remark~2.4]{KhanMooreTwisted2024} conjectured a bijection onto
the region bounded by the soliton trajectories. For a square and a
specially chosen K\"ahler metric see
\cite[Section~6]{CarrollHellermanTrodden2000}.

For the fixed equation \eqref{eq:first-order}, Corollary~\ref{cor:triangle}
shows that $U$ and $F\circ U$ are diffeomorphisms
of the plane onto $\mathcal O$ and $K^\circ$, respectively. The only
entire solutions of this first-order equation are the wells, $Q_i(x\cdot n_i-h)$ and the translates
of $U$.

For $W_*$ take $F(z)=z-z^4/4$ \cite{GibbonsTownsend1999,BinosiTerVeldhuis2000}.
For $-F$, Khan--Moore
\cite[Sections~3.2 and~8.1, Eqs.~(107)--(108) and~(324)]{KhanMoore2024}
give virtual dimension zero modulo translations and a signed count of
one for three-ended $\zeta$-instantons. They state uniqueness in
\cite[after Eq.~(2.59)]{KhanMooreTwisted2024} and cite numerical
evidence for existence \cite[Fig.~3]{Saffin1999}. The count alone
gives neither uniqueness nor the bounded kernel.

The classification and the bounded kernel persist under the following
perturbations, even though the first-order equation and the factorization
of $H$ may be lost. Equal well depths are necessary since every
connection $q$ for $V$ satisfies
\[
 \tfrac12|q'|^2-V(q)=-V(q(-\infty))=-V(q(+\infty)).
\]

Fix a closed ball $K_0\subset\R^2$ containing $\overline{\mathcal O}$
in its interior. Let $\mathcal E$ be the Banach space of real $C^4$
functions on $\R^2$ supported in $K_0$, with the $C^4$ norm.
For small $B\in\mathcal E$, denote by $a_j(B)$ the minimum point
of $W+B$ near $a_j$. We consider those $B$ for which
\begin{equation}\label{eq:equal-depth}
 (W+B)(a_1(B))=(W+B)(a_2(B))=(W+B)(a_3(B))=:m(B)
\end{equation}
and write $V_B=W+B-m(B)$. Near zero these perturbations form a
$C^1$ submanifold $\mathcal M$ of codimension two in $\mathcal E$,
as we show in Section~\ref{sec:perturbation}.

For $B\in\mathcal M$ sufficiently small, each $Q_i$ continues to a
centered connection $Q_{i,B}$ from $a_i(B)$ to $a_{i+1}(B)$, which
minimizes the action uniquely up to translation
(Lemma~\ref{lem:least-B}). With $\sigma_i(B)=\int_\R|Q_{i,B}'|^2\,dt$,
the conditions
\[
 e_1(B)=e_1,\qquad \sum_{i=1}^3\sigma_i(B)e_i(B)=0
\]
determine unique unit vectors $e_i(B)$ near $e_i$. We set
$n_i(B)=\mathrm{i}\,e_i(B)$ and keep the cyclic order of the sectors.

\Needspace{10\baselineskip}
\begin{theorem}\label{thm:perturbation}
There exist $h_0,\varepsilon>0$ such that for every $B\in\mathcal M$
with $\|B\|_{C^4}<h_0$, the potential $V_B$ admits a minimizing triple
junction $U_B$ with $U_0=U$. Estimates \eqref{eq:phase-decay} and
\eqref{eq:end-decay} hold uniformly in $B$ for the perturbed wells,
profiles and rays. The entire minimizers for $V_B$ are precisely
\begin{equation}\label{eq:perturbed-classification}
 a_j(B),\qquad Q_{i,B}(y\cdot\nu-b),\qquad U_B(O^T(y-z)),
\end{equation}
where $i,j\in\{1,2,3\}$, $\nu\in S^1$, $b\in\R$, $O\in O(2)$ and
$z\in\R^2$. In the last case $O$ and $z$ are unique. Two minimizers
with a common labeled three-phase blow-down differ only by a translation.

Every Jacobi field at $U_B$ of growth $O(e^{\varepsilon|y|})$ is a
linear combination of the two translations and the rotation.
The translations span the bounded kernel.
\end{theorem}

Proposition~\ref{prop:continuation} also gives local uniqueness among
solutions and $C^1$ dependence on $B$ in coordinates adapted to the ends.
As we show at the end of Section~\ref{sec:perturbation}, the wells and
tensions can vary independently near their original values, and the
junction can change even when the wells and profiles remain fixed.

The least exponential growth rate of a Jacobi field independent of the rigid
motions depends on the spectra along the ends and at the wells. For either Theorem~\ref{thm:main}
or Theorem~\ref{thm:perturbation}, write $V,U,a_j,Q_i$ for the potential,
junction, wells and profiles in physical coordinates. Set
\[
 H=-\Delta+D^2V(U),\qquad
 \mathcal J=\spn_\R\{U_{x_1},U_{x_2},x^\perp\cdot\nabla U\}.
\]
On the $i$th end, let $T_i=-\partial_t^2+D^2V(Q_i)$ act on
$L^2(\R;\R^2)$ with domain $H^2(\R;\R^2)$, and put
$q_i=Q_i'/\|Q_i'\|_2$. Let $m_*>0$ be given by
\[
 m_*^2=\min_k\lambda_{\min}(D^2V(a_k)).
\]
The spectra of the three operators $T_i$ in $(0,m_*^2)$ consist of
finitely many eigenvalues, as we show in Section~\ref{sec:circles}.
List their distinct square roots in increasing order and put
\[
 0=\beta_0<\beta_1<\cdots<\beta_L<\beta_{L+1}=m_*,
 \qquad d_j=\sum_{i=1}^3\dim_\R\ker_{L^2}(T_i-\beta_j^2)
 \quad(1\le j\le L).
\]
If the list is empty, $L=0$ and $\beta_1=m_*$. In either case
\begin{equation}\label{eq:critical-rate}
 \beta_1
 =\min\left\{m_*,\min_{1\le i\le3}
                   \sqrt{\inf\sigma(T_i|_{q_i^\perp})}\right\}>0
\end{equation}
by Lemma~\ref{lem:transverse-gap} and Section~\ref{sec:connections-B}.

For $r=|x|$, $\alpha\ge0$ and $\lambda>0$, set
\[
 \mathcal K_\alpha=\{\phi:H\phi=0,\ |\phi(x)|\le C_\phi e^{\alpha r}\},
 \qquad I_\lambda(\phi,r)=e^{-2\lambda r}\int_{\partial B_r}|\phi|^2\,dS .
\]
Write $\mathcal S_0=\mathcal J$ and
$\mathcal S_j=\mathcal K_{\beta_j}$ for $1\le j\le L$.

\begin{theorem}\label{thm:critical}
For any junction given by Theorem~\ref{thm:main} or~\ref{thm:perturbation},
\begin{equation}\label{eq:critical-count}
 \dim_\R\mathcal K_\alpha=
 \begin{cases}
  2,&\alpha=0,\\
  3+\displaystyle\sum_{\substack{1\le k\le L\\ \beta_k\le\alpha}}d_k,
     &0<\alpha<m_*,\\
  \infty,&\alpha\ge m_* .
 \end{cases}
\end{equation}
For $0<\alpha<m_*$ we have $\mathcal K_\alpha=\mathcal S_j$ whenever
$\beta_j\le\alpha<\beta_{j+1}$, $0\le j\le L$.

For every Jacobi field $\phi$ and $1\le j\le L+1$, the limit of
$I_{\beta_j}(\phi,r)$ as $r\to\infty$ exists in $[0,\infty]$, and
\begin{equation}\label{eq:circle-criterion}
 \lim_{r\to\infty}I_{\beta_j}(\phi,r)=0
 \quad\text{if and only if}\quad \phi\in\mathcal S_{j-1}.
\end{equation}
For each $j$ some Jacobi field has a finite positive limit.
\end{theorem}

Thus $\beta_1$ is the first positive rate at which $\mathcal K_\alpha$
strictly contains $\mathcal J$. Averaging \eqref{eq:circle-criterion}
at $\beta_1$ over $[R,R+1]$ preserves the limit, even when infinite, and gives
\begin{equation}\label{eq:annulus-criterion}
 \phi\in\mathcal J\quad\text{if and only if}\quad
 \liminf_{R\to\infty}\int_{R<|x|<R+1}e^{-2\beta_1|x|}|\phi|^2\,dx=0 .
\end{equation}
Vanishing along a sequence $R_k\to\infty$ suffices, with no growth
assumption between the annuli.
Corollary~\ref{cor:critical-weights} gives the corresponding classification
in weighted $L^2$ spaces at all critical rates.

For scalar Schr\"odinger operators with bounded Lipschitz potentials on
complete manifolds with finitely many cylindrical ends satisfying a
spectral gap condition, Colding, De Lellis and Minicozzi
\cite[Theorem~0.1(i)]{ColdingDeLellisMinicozzi2008} proved that the
space of solutions of growth $o(e^{\alpha r})$ is finite-dimensional
for each $\alpha$, with $r$ the distance to a fixed point.
Here the transverse variable ranges over $\R$ and the Hessians at the
wells determine the threshold $m_*$. For decay under a weighted
Poincar\'e inequality and a related criterion on annuli see
\cite[Theorem~2.4]{LiWang2006} and \cite[Theorem~2.1]{HuaLu2023}.
At a junction the translation modes prevent a positive spectral gap
outside a compact set.

For the quartic potential, Geng
\cite[Proposition~4.2]{Geng2026Classification} obtained a system for
the full gradient. Here \eqref{eq:first-order} prescribes only two
real combinations of derivatives, but $\D(F(U))=|f(U)|^2$ is real.
Thus $F(U)=\nabla P$, and in Section~\ref{sec:construction} we solve
\[
 \Delta P=|f(F^{-1}(\nabla P))|^2,\qquad
 \nabla P\in K^\circ,\qquad U=F^{-1}(\nabla P).
\]
The bounds on $P$ fix the profile centers. For a three-phase minimizer
we match all three transitions on a sequence of large circles by a single
rigid motion of $U$ on each circle. After alignment of the blow-down,
the rotation tends to the identity at an unknown rate. We therefore
keep it in the energy identity on each disk and pass to the limit on
fixed balls to obtain \eqref{eq:first-order}. The affine asymptotes of
$P$ then determine the translation and the additive constant.

In Section~\ref{sec:nondegeneracy} the factorization $H=A^*A$ reduces
the equation for an exponentially decaying Jacobi field $v$ to
$\D v=\overline{f'(U)v}$. The potential with gradient $f(U)v$ solves an equation with
bounded drift. Its oscillation on large circles tends to zero, so the
maximum principle gives $v=0$. For fields of small exponential growth, Green's
identity and \eqref{eq:young} identify the affine terms on all three
ends with a single rigid motion field. The remainder decays exponentially.
Orthogonality to these three modes characterizes the range of
$H:X_\delta\to Y_\delta$ for small $\delta>0$
in \eqref{eq:X-intro}--\eqref{eq:weighted-spaces}.
For related weighted theories for scalar multi-ended solutions and
$\zeta$-instantons see
\cite[Lemma~4.2 and Propositions~5.2 and~6.1]{delPinoKowalczykPacard2013}
and \cite[Theorem~1.1 and Eq.~(2.9)]{Her2020Fredholm}.

In Section~\ref{sec:perturbation} force and torque balance eliminate
the auxiliary sources in the continuation of $U$, and duality gives
\eqref{eq:kernel-B}. To identify the continuation with all three-phase
minimizers, we center minimizers of $V_{B_m}$, $B_m\to0$, so that every
joint blow-down is a triod centered at zero. The jumps of the stress
potential fix the oriented normals. Torque balance aligns the three
profiles by one translation, after which the weighted estimate gives
equality with $U_{B_m}$ for large $m$.
Since a three-phase minimizer exists by
\cite[Theorem~1.1]{SandierSternberg2024}, $U_B$ is itself minimizing.

In Section~\ref{sec:growth} projection onto the modes below $\beta_j^2$
gives the decay needed for \eqref{eq:circle-criterion}. At each discrete
rate $\beta_j$ we construct $d_j$ independent fields modulo $\mathcal S_{j-1}$.
An additional independent field would force exponential growth of the
weighted Gram determinant on circles. At $m_*$ superposition in a single
sector gives infinitely many independent fields.

\section{Construction and classification of minimizers}
\label{sec:construction}

\subsection{Construction and decay along the ends}

Let $B$ be as in Theorem~\ref{thm:perturbation}, possibly $B=0$.
Every entire classical solution of $\Delta u=\nabla V_B(u)$ is bounded
uniformly in $B$. Since $B$ vanishes outside
$K_0$, we have $2z\cdot\nabla V_B(z)=6|c|^2|z|^6+O(|z|^5)$ at infinity.
Thus $w=|u|^2$ satisfies
\[
 \Delta w=2|\nabla u|^2+2u\cdot\nabla V_B(u)\ge b w^3
 \qquad\text{where }w\ge M
\]
for some $b,M>0$. Fix $x_0\in\R^2$ and $R>0$. For $r=|x-x_0|<R$
and $A\ge\sqrt{8/b}$, the function $v=AR/(R^2-r^2)$ satisfies
\[
 \Delta v=\frac{4AR(R^2+r^2)}{(R^2-r^2)^3}\le b v^3 .
\]
At a positive maximum of $w-M-v$ in $B_R(x_0)$ we would have
$\Delta(w-M-v)\ge b(w^3-v^3)>0$. Since $v$ diverges at the boundary,
$w\le M+v$.
Hence $w(x_0)\le M+A/R$. Letting $R\to\infty$, we obtain $w\le M$.

This bound applies to every entire minimizer. Indeed,
$H^1_{\rm loc}(\R^2)\subset L^p_{\rm loc}(\R^2)$ for every finite
$p\ge1$, and $\nabla V_B$ has at most quintic growth. The first
variation gives the weak equation. Interior $W^{2,p}$ estimates
for $1<p<\infty$ and then Schauder estimates give a classical
representative. Since $|u|^2\le M$, the interior estimates on unit
balls are uniform for all small $B$.

A heteroclinic is a solution $q:\R\to\C$ of $q''=\nabla W(q)$ with distinct
well limits and finite action
$\int_\R(\frac12|q'|^2+W(q))\,dt$.

\begin{lemma}
\label{lem:connections}
Let $i\ne j$. The connection $q$ from $a_i$ to $a_j$ is unique up to
translation and satisfies
\begin{equation}
 q'=n_{ij}\overline{f(q)},\qquad
 n_{ij}=\frac{b_j-b_i}{|b_j-b_i|},\qquad
 (F(q))'=n_{ij}|q'|^2.
 \label{eq:connection-first-order}
\end{equation}
Its action is $|b_j-b_i|$. The three trajectories bound a Jordan domain
$\mathcal O$, and $F$ maps $\mathcal O$ biholomorphically onto $K^\circ$.
\end{lemma}

\begin{proof}
The Hamiltonian identity gives $|q'|^2=|f(q)|^2$. If $q$ reached a
well at a finite time, uniqueness for the initial value problem
would make it constant. Following Bazeia--Menezes--Santos
\cite{BazeiaMenezesSantos2001}, we differentiate
$q'/\overline{f(q)}$. Since $q''=f(q)\overline{f'(q)}$ and
$|q'|^2=|f(q)|^2$, the derivative vanishes, so the quotient is a
constant $n$ of modulus one. Integrating $(F(q))'=n|q'|^2$, we obtain
\[
 b_j-b_i=n\int_\R |q'|^2\,dt,
 \qquad
 \int_\R\left(\frac12|q'|^2+W(q)\right)dt
 =\int_\R|q'|^2\,dt=|b_j-b_i|.
\]
Thus $n=n_{ij}$, and $F(q)$ traverses the open segment from $b_i$
to $b_j$ strictly monotonically. In particular, $q$ is injective.

By uniqueness for \eqref{eq:connection-first-order}, two trajectories
from $a_i$ to $a_j$ either coincide up to translation or meet only
at their endpoints. In the latter case they enclose a Jordan domain
on whose boundary $\operatorname{Im}(\overline{n_{ij}}F)$ is constant.
The maximum principle would make this function constant in the
domain, contrary to the open mapping theorem.

The open trajectories for different pairs of wells are disjoint, since $F$
maps them onto distinct open sides of $K$. The three arcs therefore bound a
Jordan domain $\mathcal O$, and $F$ maps its boundary one-to-one onto
$\partial K$.
Applying the maximum principle to the three supporting affine functions
of $K$ composed with $F$, we obtain $F(\mathcal O)\subset K^\circ$.
The winding number of $F(\partial\mathcal O)$ is constant on $K^\circ$ and
equals either $1$ or $-1$. The argument principle gives the positive sign at
any point of $F(\mathcal O)$, hence throughout $K^\circ$.
Every point of $K^\circ$ has exactly one preimage in $\mathcal O$,
counted with multiplicity.
\end{proof}

Since the zeros of $f$ are simple, we have
\begin{equation}
 D^2W(a_j)=|f'(a_j)|^2 I.
 \label{eq:well-hessian}
\end{equation}
Taylor expansion at $a_j$ gives
\begin{equation}
 F(z)-b_j=\frac12 f'(a_j)(z-a_j)^2+O(|z-a_j|^3).
 \label{eq:vertex-expansion}
\end{equation}
Along a connection approaching $a_j$, set $r(t)=|F(q(t))-b_j|$.
By \eqref{eq:connection-first-order} and \eqref{eq:vertex-expansion},
\[
 r'=\pm |f(q)|^2
    =\pm\bigl(2|f'(a_j)|r+O(r^{3/2})\bigr),
\]
with the plus sign if $q(t)\to a_j$ as $t\to-\infty$ and the minus
sign if $q(t)\to a_j$ as $t\to+\infty$. Integration gives exponential
decay of $r$, hence of $q-a_j$ and its derivatives.

For each $Q_i$ let $T_i=-\partial_t^2+D^2W(Q_i)$ on $L^2(\R;\R^2)$.
The real $L^2$ pairing is $\ip{v}{w}=\int_\R v\cdot w\,dt$.
In the planar problem we integrate over $\R^2$.

\begin{lemma}
\label{lem:transverse-gap}
The operator $T_i$ is nonnegative and
$\ker_{L^2}T_i=\spn_\R\{Q_i'\}$. Its quadratic form satisfies
\begin{equation}
 \int_\R\bigl(|v'|^2+v\cdot D^2W(Q_i)v\bigr)\,dt
 \ge\lambda_i\|v\|_{H^1(\R)}^2
 \label{eq:transverse-gap}
\end{equation}
for some $\lambda_i>0$ and every $v\in H^1(\R;\R^2)$ with
$\ip{v}{Q_i'}=0$.
\end{lemma}

\begin{proof}
Using \eqref{eq:connection-first-order} and integrating by parts in
the real pairing, we obtain
\[
 \ip{T_i v}{v}=\int_\R|v'-n_i\overline{f'(Q_i)v}|^2\,dt.
\]
The real-linear map $v\mapsto n_i\overline{f'(Q_i)v}$ is symmetric
and has trace zero. Every $v\in\ker_{L^2}T_i$ lies in $H^2$ and
satisfies $v'=n_i\overline{f'(Q_i)v}$. The function $Q_i'$ solves
the same equation. Since the trace vanishes, $\det(Q_i',v)$ is
constant, and the decay at infinity gives $\det(Q_i',v)=0$.
As $Q_i'$ never vanishes, uniqueness for the first-order equation
gives $v=aQ_i'$ for some $a\in\R$.

The positive definite limits in \eqref{eq:well-hessian} separate the
essential spectrum of $T_i$ from zero. Thus zero is a simple isolated
eigenvalue and the quadratic form controls $\|v\|_2^2$ for $v\perp Q_i'$.
Since $D^2W(Q_i)$ is bounded, we also have
\[
 \|v'\|_2^2
 \le\int_\R|v'-n_i\overline{f'(Q_i)v}|^2\,dt+C\|v\|_2^2
 \le C\ip{T_i v}{v}\qquad(v\perp Q_i').
\]
This proves \eqref{eq:transverse-gap}.
\end{proof}

\begin{proof}[Construction of $U$ in Theorem~\ref{thm:main}]
We choose the additive constant in $F$ so that $K$ has circumcenter
$0$ and write $r_K$ for its circumradius. The origin may lie outside
$K$. On $K^\circ$ set
\begin{equation}
 G(p)=|f(F^{-1}(p))|^2.
 \label{eq:G-J}
\end{equation}
The inverse of $F$ on $\mathcal O$ extends continuously to $K$ by
Lemma~\ref{lem:connections}. Hence $G$ is continuous on $K$ and
vanishes only at the vertices. It is Lipschitz since
$|DG(p)|=2|f'(F^{-1}(p))|$ in $K^\circ$. Near $b_j$,
\eqref{eq:vertex-expansion} gives
\[
 G(p)=2|f'(a_j)|\,|p-b_j|+O(|p-b_j|^{3/2}).
\]
Since
\[
 -2b_j\cdot(b_k-b_j)=|b_k-b_j|^2>0\qquad(k\ne j),
\]
the linear part of $r_K^2-|b_j+v|^2$ is positive in every nonzero
inward direction. Hence $r_K^2-|p|^2$ is comparable to $|p-b_j|$
near each $b_j$. Since both $G(p)$ and $r_K^2-|p|^2$ are positive
away from the vertices, we can choose $m,M$ such that
\begin{equation}
 0<m<M,\qquad m(r_K^2-|p|^2)\le G(p)\le M(r_K^2-|p|^2)
 \quad(p\in K).
 \label{eq:G-comparison}
\end{equation}
We extend $G$ to a bounded Lipschitz function $\widetilde G$ on $\R^2$
by composing it with the nearest-point projection onto $K$.

In view of \eqref{eq:G-comparison} we seek $P\in C^\infty(\R^2)$
satisfying
\begin{equation}
 \Delta P=G(\nabla P),\qquad \nabla P\in K^\circ,
 \qquad L_M\le P\le L_m,
 \label{eq:P-equation}
\end{equation}
where, for $\vartheta>0$,
\begin{equation}
 L_\vartheta(x)=\frac1\vartheta\log\sum_{j=1}^3e^{\vartheta b_j\cdot x},
 \qquad h_K(x)=\max_{1\le j\le3}\{b_j\cdot x\}.
 \label{eq:log-sum}
\end{equation}
The gradient $\nabla L_\vartheta$ is a convex combination of the
$b_j$ with weights proportional to $e^{\vartheta b_j\cdot x}$.
Since $|b_j|=r_K$ for all $j$, we obtain
\begin{equation}
 \Delta L_\vartheta=\vartheta(r_K^2-|\nabla L_\vartheta|^2),
 \qquad h_K\le L_\vartheta\le h_K+\frac{\log3}{\vartheta}.
 \label{eq:barrier-identity}
\end{equation}
Naganuma--Nitta--Sakai \cite[Eqs.~(3.19)--(3.23)]{NaganumaNittaSakai2002}
used the logarithm of a sum of exponentials to construct an exact
solution for a different target metric. Here we use $L_M$ and $L_m$
as barriers for \eqref{eq:P-equation}.

Fix $R>0$ and $0<\alpha<1$. For $v\in C^1(\overline{B_R})$ let
$u$ solve $\Delta u=\widetilde G(\nabla v)$ in $B_R$ with
$u=L_M$ on $\partial B_R$. Since $\widetilde G$ is bounded,
$\|u\|_{W^{2,p}(B_R)}\le C(R,p)$ for $p>2/(1-\alpha)$.
The Lipschitz continuity of $\widetilde G$ and Sobolev embedding
therefore give a continuous compact map $v\mapsto u$ of a sufficiently
large closed ball in $C^1(\overline{B_R})$ into itself.
By Schauder's fixed-point theorem and boundary regularity we obtain
a solution $P_R\in C^{2,\alpha}(\overline{B_R})$ of
\[
 \Delta P_R=\widetilde G(\nabla P_R)\quad\hbox{in }B_R,
 \qquad P_R=L_M\quad\hbox{on }\partial B_R.
\]
By \eqref{eq:G-comparison} and \eqref{eq:barrier-identity},
\[
 \Delta L_M\ge\widetilde G(\nabla L_M),\qquad
 \Delta L_m\le\widetilde G(\nabla L_m).
\]
Since $\widetilde G$ is Lipschitz and $L_M\le L_m$ on $\partial B_R$,
the maximum principle with bounded drift gives
\begin{equation}
 L_M\le P_R\le L_m.
 \label{eq:ball-sandwich}
\end{equation}
By interior estimates a subsequence converges in $C^2_{\rm loc}$ as
$R\to\infty$ to a solution $P$ of $\Delta P=\widetilde G(\nabla P)$
on $\R^2$ with the same bounds.

To show that $\nabla P\in K^\circ$, we use
\eqref{eq:barrier-identity} and the Lipschitz continuity of $h_K$
to obtain
\[
 0\le P-h_K\le\frac{\log3}{m},\qquad
 \sup_{x_0\in\R^2}\operatorname{osc}_{B_2(x_0)}P\le C.
\]
Interior estimates therefore give, after decreasing $\alpha$ if necessary,
\[
 \sup_{x_0\in\R^2}
 \|P(x_0+\cdot)-P(x_0)\|_{C^{2,\alpha}(B_1)}\le C.
\]

For $z\in\R^2$ the bounded function $w_z(x)=P(x+z)-P(x)$ satisfies
$|\Delta w_z|\le(\operatorname{Lip}\widetilde G)|\nabla w_z|$.
Choose $x_l$ so that $w_z(x_l)\to\sup w_z$. After passing to a
subsequence, $P(x_l+\cdot)-P(x_l)$ converges in $C^2_{\rm loc}$ to
a function $P_0$. Its increment $P_0(\cdot+z)-P_0$ satisfies the
same differential inequality and attains its maximum at $0$.
By the strong maximum principle this increment is constant.
For each $k\in\mathbb N$, \eqref{eq:ball-sandwich} gives
\[
 k\sup w_z=P_0(kz)-P_0(0)
 =\lim_{l\to\infty}\bigl(P(x_l+kz)-P(x_l)\bigr)
 \le k h_K(z)+C.
\]
Letting $k\to\infty$, we obtain $w_z\le h_K(z)$ for every $z$.
Taking directional derivatives, we conclude that $\nabla P\in K$.

Suppose $P_\xi(x_0)=h_K(\xi)$ for some $\xi\ne0$.
For $\varepsilon>0$ the functions
\[
 h_K(\xi)-\frac{P(x+\varepsilon\xi)-P(x)}{\varepsilon}
\]
are nonnegative and solve equations with uniformly bounded drift.
We apply Harnack's inequality on each fixed ball centered at $x_0$
and let $\varepsilon\downarrow0$. It follows that
$P_\xi\equiv h_K(\xi)$. Evaluating $P=h_K+O(1)$ at $-r\xi$ gives
\[
 r\{h_K(\xi)+h_K(-\xi)\}=O(1)\qquad(r\to\infty),
\]
contrary to the positive width of $K$ in the direction $\xi$.
Thus $\nabla P\in K^\circ$, where $G$ is smooth, and elliptic regularity
gives $P\in C^\infty$.

Identifying $\nabla P$ with $P_{x_1}+iP_{x_2}$, we use
Lemma~\ref{lem:connections} to define
\begin{equation}
 U=F^{-1}(\nabla P).
 \label{eq:U-construction}
\end{equation}
The map $U$ is smooth and bounded, with $f(U)\ne0$, and
\[
 f(U)\D U=\D(F(U))=\Delta P=|f(U)|^2.
\]
Dividing by $f(U)$ gives \eqref{eq:first-order}. We apply
$\Db=\partial_{x_1}+i\partial_{x_2}$ to obtain
$\Delta U=f(U)\overline{f'(U)}=\nabla W(U)$.

To prove minimality, we complete the square in the energy.
Let $\Omega\subset\R^2$ be a bounded Lipschitz domain and write
\[
 E_\Omega(u)=\int_\Omega\left(\frac12|\nabla u|^2+W(u)\right).
\]
For a smooth map $u$ we have
\begin{equation}
 \frac12|\nabla u|^2+\frac12|f(u)|^2
 =\frac12|\D u-\overline{f(u)}|^2
   +\operatorname{div}F(u)-\det du.
 \label{eq:calibration}
\end{equation}
We regard $F(u)$ as a real vector and use
$|\D u|^2=|\nabla u|^2+2\det du$ and
$\operatorname{Re}(f(u)\D u)=\operatorname{div}F(u)$.
Compactly supported smooth perturbations preserve the integrals
of the last two terms in \eqref{eq:calibration}. Since
$\D U=\overline{f(U)}$, we obtain
\[
 E_\Omega(U+v)-E_\Omega(U)
 =\frac12\int_\Omega
   |\D(U+v)-\overline{f(U+v)}|^2\ge0
 \qquad(v\in C_c^\infty(\Omega;\R^2)).
\]
Density and $H^1(\Omega)\hookrightarrow L^6(\Omega)$ extend this inequality
to every $v\in H^1_0(\Omega;\R^2)$.

On $S_j$ we have $(b_j-b_k)\cdot x\ge c\,d(x)$ for $k\ne j$.
The bounds in \eqref{eq:P-equation} yield
\begin{equation}
 0\le P(x)-b_j\cdot x
 \le\frac1m\log\left(1+\sum_{k\ne j}e^{-m(b_j-b_k)\cdot x}\right)
 \le C e^{-c d(x)}.
 \label{eq:phase-P}
\end{equation}
Since $G(b_j)=0$, the difference $P-b_j\cdot x$ solves an equation
with uniformly bounded drift. For $d(x)\ge2$ we use interior gradient
estimates and \eqref{eq:vertex-expansion} to obtain
\[
 |\nabla P-b_j|\le Ce^{-cd(x)},\qquad
 |U-a_j|\le C|\nabla P-b_j|^{1/2}\le Ce^{-cd(x)/2}.
\]
Interior estimates for the equation of $U$ give the same decay for
its first two derivatives. Increasing $C$ for $d(x)\le2$, we obtain
\eqref{eq:phase-decay} on the closed sector.

To determine the shift of the $i$th profile, set
$\alpha_e=b_i\cdot e_i=b_{i+1}\cdot e_i$ and
$\beta_-=b_i\cdot n_i<\beta_+=b_{i+1}\cdot n_i$.
Since $\partial_{e_i}P\le\alpha_e$ and $P\ge h_K$, the function
$P(se_i+tn_i)-\alpha_e s$ decreases to a finite limit $p(t)$ as
$s\to\infty$. By local compactness,
\[
 P((s+r)e_i+tn_i)-\alpha_e s\longrightarrow\alpha_e r+p(t)
 \quad\text{in }C^2_{\rm loc}(\R^2_{r,t}).
\]
Passing to the limit in \eqref{eq:P-equation}, we obtain
\begin{equation}
 p''=G(\alpha_e e_i+p'n_i),
 \qquad
 \frac1M\log(e^{M\beta_-t}+e^{M\beta_+t})
 \le p(t)\le
 \frac1m\log(e^{m\beta_-t}+e^{m\beta_+t}).
 \label{eq:edge-P}
\end{equation}
These bounds give $p(t)-\beta_\pm t\to0$ as $t\to\pm\infty$.
Since $\alpha_e e_i+p'n_i\in K$, we have $\beta_-\le p'\le\beta_+$.
If $p'$ attained either endpoint at a finite $t$, uniqueness for
its Lipschitz scalar equation would make $p'$ constant, contrary to the asymptotics at the two ends, since $\beta_-<\beta_+$.

We can therefore choose $q(t)$ on the $i$th trajectory so that
$F(q(t))=\alpha_e e_i+p'(t)n_i$. We have $p''=|f(q)|^2>0$, so the
affine asymptotes give $p'(t)\to\beta_\pm$ as $t\to\pm\infty$.
Differentiation gives $f(q)q'=p''n_i=n_i|f(q)|^2$. By
Lemma~\ref{lem:connections}, $q(t)=Q_i(t-h)$ for some $h\in\R$.
Since $p''=|q'|^2$, we integrate by parts and use
\eqref{eq:centering} to obtain
\[
 \sigma_i h=\int_\R t|q'|^2\,dt=[tp'-p]_{-\infty}^{+\infty}=0.
\]
The boundary terms vanish by the exponential decay of $q'$ and the
zero intercepts in \eqref{eq:edge-P}. Thus $h=0$. By compactness and
the injectivity of $F$ on $\overline{\mathcal O}$, we conclude that
\begin{equation}
 U((s+r)e_i+tn_i)\longrightarrow Q_i(t)
 \quad\hbox{in }C^2_{\rm loc}(\R^2_{r,t})\quad\hbox{as }s\to\infty.
 \label{eq:local-end-limit}
\end{equation}
The vanishing first moments enter the torque balance in Section~\ref{sec:perturbation}.

To estimate the shift we extend $U(se_i+tn_i)$ from $|t|\le\theta_0s$
to the whole transverse line. Choose $\theta_0>0$ so that the doubled cones
are disjoint for large $s$. A smooth cutoff in $t/s$ joins $U$ to $a_i$
for $t\le-2\theta_0s$ and to $a_{i+1}$ for $t\ge2\theta_0s$.
Write $\widetilde U$ for this extension. For $(v,V)=(\widetilde U,W)$
we have
\begin{equation}\label{eq:spliced-equation}
 \begin{gathered}
 v_{ss}=-v_{tt}+\nabla V(v)+r,\\
 \|r(s,\cdot)\|_2+\sup_t\|r\|_{C^{0,\alpha}(B_1(s,t))}\le Ce^{-cs}.
 \end{gathered}
\end{equation}
Indeed, the cutoff derivatives of orders one and two are $O(s^{-1})$
and $O(s^{-2})$ on strips at distance comparable to $s$ from the rays.
Thus \eqref{eq:phase-decay} gives the bound after decreasing $c$ to
absorb the strip length $O(s)$.

By \eqref{eq:local-end-limit} and the uniform exponential decay
towards the wells for large $|t|$, we have
\[
 \|\widetilde U(s)-Q_i\|_{H^1(\R)}+\|\widetilde U_s(s)\|_2\longrightarrow0.
\]
Testing \eqref{eq:spliced-equation} against $\widetilde U_t$ gives
$\mathcal M'=\ip{r}{\widetilde U_t}$ for
$\mathcal M=\ip{\widetilde U_s}{\widetilde U_t}$, since the derivatives
vanish at both ends and the wells have equal depth. As $\mathcal M\to0$
and $\|\widetilde U_t\|_2$ stays bounded, $|\mathcal M(s)|\le Ce^{-cs}$.

We derive the decay estimate in a form that allows for the perturbed
profiles of Section~\ref{sec:uniform-ends}, where the limiting shift is unknown.
Let $v$ satisfy \eqref{eq:spliced-equation} and let $q''=\nabla V(q)$.
We shall show that $v$ converges exponentially through two derivatives
to a fixed translate of $q$ under the following assumptions for $s\ge S$.
\[
 |\ip{v_s}{v_t}|\le Ce^{-cs},\qquad
 \inf_{b\in\R}\|v(s)-q(\cdot-b)\|_{H^1(\R)}<\varepsilon_0 .
\]
We also require
\[
 v-q\in C([S,\infty);H^1(\R))\cap C^2([S,\infty);L^2(\R)),
 \qquad \inf_{|\ell|\ge\epsilon}\|q(\cdot-\ell)-q\|_2
 \ge c_\epsilon>0\quad(\epsilon>0).
\]
We assume the gap \eqref{eq:transverse-gap} for $V,q$, uniform local
$C^\alpha$ bounds on $v$, a uniform $C^3$ bound on $V$ on a ball containing
both ranges, and exponential convergence of $q$ to its limits through
three derivatives. All bounds, including the gap and the separation of
translates, are uniform in $V,q$.

For $\varepsilon_0$ sufficiently small we write
\[
 v=q_h+w,\qquad q_h(t)=q(t-h(s)),\qquad
 \ip{w}{q_h'}=0,\qquad \|w\|_{H^1}\le C\varepsilon_0 .
\]
Indeed, fix $s$ and choose $b$ with $\|v-q_b\|_{H^1}<\varepsilon_0$.
The derivative of $\ip{v-q_h}{q_h'}$ with respect to $h$ is
\[
 D_0=\|q'\|_2^2-\ip{v-q_h}{q_h''}.
\]
Since $\|q'\|_2\ge\|q(\cdot-1)-q\|_2$, we have $D_0\ge c_0>0$
in a fixed neighborhood of $b$. At $h=b$ the inner product is
$O(\varepsilon_0)$, so it has a zero within $C\varepsilon_0$ of $b$.
By separation of translates, any two such zeros lie in the same
interval of strict monotonicity. The implicit function theorem thus
gives a single $C^2$ function $h$ on $[S,\infty)$ satisfying
\begin{equation}
 h'=-\frac{\ip{v_s}{q_h'}}{D_0}.
 \label{eq:modulation-h}
\end{equation}

Set $d_0=\frac12\|w\|_2^2$. By orthogonality, $d_0'=\ip{w}{v_s}$.
Differentiating once more and using \eqref{eq:modulation-h}, we obtain
\begin{equation}
 d_0''=\|v_s\|_2^2-\frac{\ip{v_s}{q_h'}^2}{D_0}
          +\ip{w}{-v_{tt}+\nabla V(v)+r}.
 \label{eq:modulation-d}
\end{equation}
We use $\ip{v_s}{q_h'}=\ip{v_s}{v_t}-\ip{v_s}{w_t}$ in the second
term. In the last term we expand $\nabla V$ at $q_h$ and apply
\eqref{eq:transverse-gap} to $w$ after translation. This gives
\[
 \begin{aligned}
 \frac{\ip{v_s}{q_h'}^2}{D_0}
 &\le Ce^{-2cs}+C\varepsilon_0^2\|v_s\|_2^2,\\
 \ip{w}{-v_{tt}+\nabla V(v)+r}
 &\ge c_1\|w\|_{H^1}^2-C\|w\|_\infty\|w\|_2^2-Ce^{-cs}\|w\|_2 .
 \end{aligned}
\]
Since $\|w\|_\infty\le C\varepsilon_0$, we can take $\varepsilon_0$
small enough to obtain
\begin{equation}
 d_0''\ge c_2\bigl(\|v_s\|_2^2+\|w\|_{H^1}^2\bigr)-Ce^{-2cs}.
 \label{eq:modulation-coercive}
\end{equation}

In particular, $d_0''\ge 2c_2d_0-Ce^{-2cs}$. On $[S,L]$ we compare
$d_0$ with
\[
 A\bigl(e^{-\lambda(s-S)}+e^{-\sqrt{2c_2}(L-s)}\bigr),
 \qquad 0<\lambda<\min\{2c,\sqrt{2c_2}\}.
\]
Since $d_0$ is bounded, we can choose $A$ independent of $L$ so that
the comparison holds at both endpoints and in the differential
inequality. Letting $L\to\infty$, we obtain
$d_0(s)\le A e^{-\lambda(s-S)}$. We test \eqref{eq:modulation-coercive}
against a translate of a nonnegative smooth cutoff supported in
$(s-1,s+2)$ and equal to one on $[s,s+1]$. Integrating twice by
parts, we obtain for $s\ge S+1$
\[
 \int_s^{s+1}\|v_s(\ell)\|_2^2\,d\ell
 \le C\int_{s-1}^{s+2}\bigl(d_0(\ell)+e^{-2c\ell}\bigr)\,d\ell
 \le Ce^{-\lambda(s-S)}.
\]
Summing the Cauchy--Schwarz bounds from \eqref{eq:modulation-h} on
successive unit intervals gives
$\int_s^\infty |h'|\le C\sum_{j\ge0}e^{-\lambda(s+j-S)/2}
\le Ce^{-\lambda(s-S)/2}$ for $s\ge S+1$.
Hence $h(s)\to h_\infty$ and, since $\|q_h-q(\cdot-h_\infty)\|_2\le\|q'\|_2|h-h_\infty|$,
\begin{equation}\label{eq:profile-limit}
 |h(s)-h_\infty|+\|v(s)-q(\cdot-h_\infty)\|_2
 \le Ce^{-\lambda(s-S)/2}.
\end{equation}
The coefficient in the equation for $v-q(\cdot-h_\infty)$ is the
average of $D^2V$ along the segment joining the two values, hence
uniformly $C^\alpha$ on unit balls. Using the bound on $r$, interior
$H^2$ estimates, Sobolev embedding in dimension two and Schauder
estimates, we obtain the same decay through two derivatives for
$s\ge S+3$.

For $v=\widetilde U$, $V=W$ and $q=Q_i$ the cutoff gives the
required regularity and Lemma~\ref{lem:transverse-gap} gives the gap.
The two distinct limits of $Q_i$ exclude nonzero periods and separate
the translates for large shifts. Since $\widetilde U(s)-Q_i\to0$
in $L^2$, we have $h_\infty=0$. Taking a narrower cone, we obtain
\eqref{eq:end-decay}.
\end{proof}

If $K$ is acute, equivalently $\sigma_i^2<\sigma_j^2+\sigma_k^2$
for distinct $i,j,k$, the angles between the outward rays exceed $\pi/2$.
For small $\theta>0$ the two regions $s\ge S$, $\pm t\ge\theta s$
lie in the adjacent sectors with $d(se_i+tn_i)\ge c_\theta(s+|t|)$.
The tails of $Q_i$ and \eqref{eq:phase-decay}--\eqref{eq:end-decay}
therefore give, for some $\lambda,\mu>0$,
\begin{equation}
 \sum_{k=0}^2\bigl|D_{s,t}^k\{U(se_i+tn_i)-Q_i(t)\}\bigr|
 \le C e^{-\lambda s-\mu|t|}
 \qquad(s\ge S,\ t\in\R).
 \label{eq:acute-whole-line}
\end{equation}
By uniform local Schauder estimates, the same convergence holds in
$C^{2,\alpha}(\R)$ on each transverse line for every fixed
$0<\alpha<1$, after decreasing the rates. This applies to equal
tensions and also to unequal tensions when $K$ is acute.

If $\angle(e_i,e_j)<\pi/2$, the transverse line meets the $j$th ray
at $|t|=s\tan\angle(e_i,e_j)$. At the intersection $U$ tends to
$Q_j(0)$ as $s\to\infty$, while $Q_i(t)$ tends to a well. At a right
angle the transverse line is parallel to another end. Even uniform
convergence need not give an integrable remainder in $t$. The analysis of Jacobi fields in Section~\ref{sec:nondegeneracy} uses only
\eqref{eq:phase-decay} and \eqref{eq:end-decay} and applies to arbitrary Young
angles.

\subsection{Classification of entire minimizers}

Let
\[
 u_*=\sum_{j=1}^3 a_j\mathbf 1_{S_j^\circ}.
\]

\begin{proposition}\label{prop:three-phase}
Let $u$ be an entire minimizer for $W$. Suppose that some sequence
$R_k\to\infty$ satisfies
\begin{equation}\label{eq:one-blow-down}
 u(R_k\,\cdot)\longrightarrow u_*
 \quad\text{in }L^1_{\rm loc}(\R^2;\R^2).
\end{equation}
Then $u(x)=U(x-y)$ for a unique $y\in\R^2$.
\end{proposition}

\begin{proof}
We choose circles on which each transition has asymptotically minimal
action, as in the two-phase argument of Sandier--Sternberg
\cite[proof of Theorem~1.3 in arXiv:2305.13474v2]{SandierSternberg2024}.
On each circle we fit all three transitions to one rigid motion of $U$.

Write $\Sigma=\sum_i\sigma_i$ and let $\ell$ denote counterclockwise
arclength on $\partial B_r$. Set
\[
 A(r)=\int_{\partial B_r}
 \left(\tfrac12|\partial_\ell u|^2+W(u)\right)d\ell,\qquad
 b(r)=\int_{S^1}|u(r\omega)-u_*(\omega)|^2\,d\omega .
\]
By interior estimates $u$ and its derivatives are uniformly bounded. We compare $u$ with a constant well in $B_{r-1}$, joined
to $u$ by a cutoff in the outer unit annulus. This gives
$E_{B_r}(u)\le Cr$ for $r\ge2$. For $R=R_k$ the boundedness of $u$
and \eqref{eq:one-blow-down} give
\[
 \int_{\delta R}^{4R} b(r)\,dr=o(R)\qquad(0<\delta<4\text{ fixed}).
\]
Since $\int_0^{4R} A(r)\,dr\le CR$, we can choose $L\in[3R,4R]$
with $A(L)\le C$ and $b(L)=o(1)$.

To compute the energy of $U$ on $\partial B_r$, consider a small arc about
$re_i$. Write $t=r\sin\theta$, where $\theta$ is the angle
from $e_i$. By \eqref{eq:end-decay} the energy density equals
$|Q_i'(t)|^2+O(e^{-cr})$. The factor $d\ell/dt=1/\cos\theta$ is
bounded on the arc and tends to one for each fixed $t$.
On the complement of the three arcs \eqref{eq:phase-decay} gives
exponential decay. Thus
\[
 \int_{\partial B_r}\left(\tfrac12|\nabla U|^2+W(U)\right)d\ell
 \longrightarrow\Sigma,\qquad E_{B_r}(U)=\Sigma r+o(r).
\]

In $B_L\setminus B_{L-1}$ we interpolate linearly in the radius between
$p(\omega)=U((L-1)\omega)$ and $q(\omega)=u(L\omega)$. Both traces
converge to $u_*$ in $L^2(S^1)$. On their bounded range we have
\[
 W((1-\lambda)p+\lambda q)\le C(W(p)+|p-q|^2),\qquad 0\le\lambda\le1.
\]
Comparing $u$ with $U$ extended by this interpolation and taking
norms on $S^1$, we obtain
\[
 \begin{aligned}
 E_{B_L}(u)&\le E_{B_{L-1}}(U)
 +\frac C L(\|p'\|_2^2+\|q'\|_2^2)
 +CL\bigl(\|p-q\|_2^2+\|W(p)\|_1\bigr)\\
 &\le \Sigma L+O(1)+o(L)=\Sigma L+o(R).
 \end{aligned}
\]

In a fixed closed subarc of positive length in $S_j^\circ\cap S^1$
we choose a direction $\omega$ with
$|u(r\omega)-a_j|\le C\sqrt{b(r)}$. The three points $r\omega$
divide $\partial B_r$ into arcs from the $i$th phase to the $(i+1)$st.
Let $A_i(r)$ be the contribution of the $i$th arc to $A(r)$.
Integrating $\tfrac12|\partial_\ell u|^2+W(u)\ge|\partial_\ell F(u)|$
along the arc gives $A_i(r)\ge\sigma_i-C\sqrt{b(r)}$.
Hence for $0<\delta<1$,
\[
 \int_0^L(\Sigma-A(r))_+\,dr
 \le\Sigma\delta R+C\left(R\int_{\delta R}^{4R} b(r)\,dr\right)^{1/2}.
\]
We divide by $R$ and let $k\to\infty$ and then $\delta\downarrow0$.
Since $\int_0^L A(r)\,dr\le E_{B_L}(u)$, we obtain
\[
 0\le\int_0^L|A-\Sigma|\,dr
 \le E_{B_L}(u)-\Sigma L+2\int_0^L(\Sigma-A)_+\,dr=o(R).
\]
We can therefore choose $r=r_k\in[R,2R]$ so that
$|A(r)-\Sigma|+b(r)=o(1)$. The lower bounds for $A_i(r)$ give
\[
 b(r)\to0,\qquad A_i(r)\to\sigma_i\quad (i=1,2,3).
\]

Take $\delta_k\downarrow0$ so that $b(r)/\delta_k\to0$. On each side
of $e_i$ choose a point at angular distance between $\delta_k$ and
$2\delta_k$ where $u$ approaches the corresponding well. Between them
choose $r\omega_i$ where $u$ stays a fixed positive distance from all
three wells. Then $\omega_i\to e_i$. On the $i$th arc let $v_{i,k}(\ell)$
denote the trace of $u$ parametrized by arclength, with $\ell=0$ at $r\omega_i$.
The endpoints of the arclength interval $I_i$ tend to $-\infty$ and
$+\infty$. We have
\[
 \frac12\int_{I_i}|v_{i,k}'-n_i\overline{f(v_{i,k})}|^2\,d\ell
 =A_i(r)-n_i\cdot\big[F(v_{i,k})\big]_{\inf I_i}^{\sup I_i}\to0.
\]
By the derivative bounds we can pass to a common subsequence on the
three arcs. On the $i$th arc $v_{i,k}\to q$ in $C^1_{\rm loc}$ with
\[
 q'=n_i\overline{f(q)},\qquad (F(q))'=n_i|q'|^2,\qquad
 \int_\R |q'|^2\le \sigma_i .
\]
Since $q(0)$ stays away from the wells, $q$ is nonconstant.
The function $W(q)$ is uniformly continuous and integrable, so it
tends to zero at both ends. Hence $q$ joins two wells and $F(q)$
traverses a segment in the direction $n_i$. By noncollinearity the
ordered endpoints of $q$ are $a_i,a_{i+1}$. By
Lemma~\ref{lem:connections}, we can shift the origin of arclength
by a fixed amount on each arc so that the limit is $Q_i$.
We retain the notation $r\omega_i$, $I_i$ and $v_{i,k}$ after this shift.

In fact, on the whole arc we have
\begin{equation}\label{eq:arc-strong}
 \|v_{i,k}-Q_i\|_{H^1(I_i)}\longrightarrow0.
\end{equation}
Indeed, $A_i(r)\to\sigma_i$ and $Q_i$ has action $\sigma_i$. Thus
\[
 \lim_{T\to\infty}\lim_{k\to\infty}
 \int_{I_i\setminus[-T,T]}
 \left(\tfrac12|v_{i,k}'|^2+W(v_{i,k})\right)d\ell=0.
\]
For large $T$ and then large $k$ both tails stay in small balls
about the respective wells. Otherwise the passage from the concentric
ball of half the radius to the boundary would cost a fixed positive
action, since the action density dominates
$\sqrt{2W(v_{i,k})}|v_{i,k}'|$. In each ball $W$ controls the squared
distance to the well. Combining these bounds with the exponential
tails of $Q_i$ and local convergence, we obtain \eqref{eq:arc-strong}.

Let $R_\alpha$ denote rotation through $\alpha$. We match the three
origins by solving
\[
 (\omega_i-z)\cdot R_\alpha n_i=0,\qquad i=1,2,3 .
\]
At $\omega_i=e_i$, $z=0$, $\alpha=0$, the derivative in $(z,\alpha)$
has rows $(-n_i^T,-1)$. The first two columns are independent since the $n_i$ span $\R^2$. By
$\sum_i\sigma_i n_i=0$, both are orthogonal to the vector
$(\sigma_1,\sigma_2,\sigma_3)$, whereas the last column is not. Thus the
matrix is invertible.
The implicit function theorem gives $z=z_k\to0$ and
$\alpha=\alpha_k\to0$. Set
\[
 U_k(x)=U(R_{-\alpha}(x-rz)).
\]
We write
\[
 R_{-\alpha}(rR_{\ell/r}\omega_i-rz)=s(\ell)e_i+t(\ell)n_i,
 \qquad w_{i,k}(\ell)=U(s(\ell)e_i+t(\ell)n_i).
\]
The choice of $z$ and $\alpha$ gives
$t(\ell)=r(R_{\ell/r}\omega_i-\omega_i)\cdot R_\alpha n_i$.
Thus $t(0)=0$ and $t'\to1$ locally uniformly.
We choose $a>0$ small enough that $t'\ge1/2$, $s\ge r/2$ and
$|t|\le\theta s$ on $|\ell|\le ar$ for large $k$.
Estimate \eqref{eq:end-decay} gives $w_{i,k}\to Q_i$ in $C^1_{\rm loc}$.

The bound $|t(\ell)|\ge|\ell|/2$ controls the tails of $Q_i(t(\ell))$
on this arc. The remaining points of the transformed arc lie in the
corresponding phase sectors at distance at least $cr$ from the rays
since $|z|+|\alpha|\to0$. We use \eqref{eq:phase-decay},
\eqref{eq:end-decay} and the exponential decay of $Q_i$ at both ends
to obtain, for $1<T<ar$,
\[
 \|w_{i,k}-Q_i\|_{H^1(I_i)}^2
 \le \|w_{i,k}-Q_i\|_{H^1(-T,T)}^2
       +C\int_{|\ell|>T}e^{-c|\ell|}\,d\ell+Cr e^{-cr}.
\]
We let $k\to\infty$ and then $T\to\infty$ to obtain
$\|w_{i,k}-Q_i\|_{H^1(I_i)}\to0$. Estimate \eqref{eq:arc-strong} and
the Sobolev inequality on unit arcs now yield
\begin{equation}\label{eq:circle-match}
 \|u-U_k\|_{H^1(\partial B_r)}+\|u-U_k\|_{L^\infty(\partial B_r)}=o(1).
\end{equation}

Since the preceding estimates do not imply $r\alpha_k^2\to0$, we use the
energy identity in $B_r$ with $\alpha=\alpha_k$. Set
$\mathcal B_\alpha(v)=\D v-e^{-i\alpha}\overline{f(v)}$.
Then $\mathcal B_\alpha(U_k)=0$ and \eqref{eq:calibration} becomes
\[
 \tfrac12|\nabla v|^2+W(v)
 =\tfrac12|\mathcal B_\alpha(v)|^2+
   \operatorname{div}(e^{i\alpha}F(v))-\det dv .
\]
Choose a smooth cutoff $\eta$ with $\eta=0$ on $(-\infty,0]$ and
$\eta(1)=1$. We extend $g(\omega)=u(r\omega)-U_k(r\omega)$ into $B_r$
by $w(\rho\omega)=\eta(\rho-r+1)g(\omega)$. By \eqref{eq:circle-match},
\[
 \|w\|_{H^1(B_r)}^2
 \le C\int_{S^1}(r|g|^2+r^{-1}|g'|^2)\,d\omega=o(1),
 \qquad \|w\|_\infty=o(1).
\]
Since $U_k+w$ and $u$ have the same trace, the divergence and
determinant terms cancel in the energy difference. By minimality of $u$,
\[
 \int_{B_r}|\mathcal B_\alpha(u)|^2
 \le\int_{B_r}|\mathcal B_\alpha(U_k+w)|^2
 \le C\|w\|_{H^1(B_r)}^2=o(1).
\]
We restrict the left side to a fixed ball and let $k\to\infty$.
Since $\alpha_k\to0$, we obtain $\D u=\overline{f(u)}$ throughout $\R^2$.

Since $\D(F(u))=|f(u)|^2$ is real, we can choose a real function $P_u$
with $\nabla P_u=F(u)$ and $\Delta P_u=|f(u)|^2$. To prove that $F(u)$ takes values in $K^\circ$, set $w=\partial_{e_i}P_u$. We
have $\nabla w=f(u)\partial_{e_i}u$ in complex notation and hence
\[
 |\Delta w|
 =2\big|\Re\big(f'(u)\partial_{e_i}u\,\overline{f(u)}\big)\big|
 \le 2\|f'(u)\|_\infty|\nabla w|.
\]
Thus $\Delta w=b\cdot\nabla w$ with bounded drift
$b=(\Delta w)\nabla w/|\nabla w|^2$ where $\nabla w\ne0$ and $b=0$
elsewhere. Since $F(U_k)\in K^\circ$, \eqref{eq:circle-match} gives
$w\le h_K(e_i)+o(1)$ on $\partial B_{r_k}$. By the maximum principle
$w\le h_K(e_i)$ everywhere. Equality at a point would make $w$ constant,
contrary to \eqref{eq:one-blow-down} since the $b_j\cdot e_i$ are not
all equal. The three strict inequalities give $F(u)\in K^\circ$.

To identify the inverse of $F$, we restrict $F$ to
$\overline{\mathcal O}$, where it is a homeomorphism onto $K$.
Both $u(r\omega_i)$ and the preimage of $F(u(r\omega_i))$ under this
restriction tend to $Q_i(0)$. Since $f(Q_i(0))\ne0$, local injectivity
gives equality for large $k$. Thus $u$ enters $\mathcal O$ and cannot
cross its boundary, which $F$ maps onto $\partial K$. We conclude that
$\Delta P_u=G(\nabla P_u)$.

To determine the translation, we keep the circumcenter of $K$ at zero
and set
\[
 c_j=\inf_{x\in\R^2}\{P_u(x)-b_j\cdot x\}.
\]
Even if some $c_j=-\infty$, we have
\begin{equation}\label{eq:intercept-bound}
 e^{mP_u(x)}\le\sum_j e^{m(b_j\cdot x+c_j)},
\end{equation}
where we omit terms with $c_j=-\infty$. For $m$ as in
\eqref{eq:G-comparison}, we have
\[
 (\Delta-m^2r_K^2)e^{mP_u}
 =me^{mP_u}\big[G(\nabla P_u)-m(r_K^2-|\nabla P_u|^2)\big]\ge0 .
\]
Since $\nabla P_u\in K$, integration along a segment gives
$P_u(x)\le P_u(y)+h_K(x-y)$. Choose finite $C_j>c_j$ and $y_j$
such that $P_u(y_j)-b_j\cdot y_j<C_j$. The identity
$2(b_j-b_l)\cdot b_j=|b_j-b_l|^2$ for $l\ne j$ gives
$b_j/r_K\in S_j^\circ$. For directions near $b_j/r_K$ and $|x|$
large we have $x-y_j\in S_j$ and hence
\[
 P_u(x)\le P_u(y_j)+b_j\cdot(x-y_j)< b_j\cdot x+C_j.
\]

On the remaining compact set of directions,
$h_K(\omega)\le r_K-\delta$ for some $\delta>0$.
We choose finitely many $p_l$ with $|p_l|=r_K$ such that
$\max_l\{p_l\cdot\omega\}\ge r_K-\delta/2$ on this set.
Using $P_u(x)\le P_u(0)+h_K(x)$ in these directions, we obtain on
every sufficiently large circle $|x|=L$
\[
 e^{mP_u(x)}
 \le\sum_j e^{m(b_j\cdot x+C_j)}
    +e^{mP_u(0)-m\delta L/2}\sum_l e^{mp_l\cdot x}.
\]
Each term on the right solves $(\Delta-m^2r_K^2)\psi=0$.
The maximum principle extends this inequality to $B_L$.
For fixed $x$ we let $L\to\infty$ and then $C_j\downarrow c_j$,
which proves \eqref{eq:intercept-bound}.

Thus at least one $c_j$ is finite. By \eqref{eq:one-blow-down},
\[
 \nabla[P_u(R_k\,\cdot)/R_k]=F(u(R_k\,\cdot))
 \longrightarrow\nabla h_K\quad\text{in }L^1_{\rm loc}.
\]
The rescaled functions are uniformly Lipschitz and tend to zero at the origin.
Every locally uniform limit therefore has gradient $\nabla h_K$ and vanishes
at the origin. This identifies the limit as $h_K$ and gives locally uniform
convergence along the whole sequence. If $c_j=-\infty$,
we evaluate \eqref{eq:intercept-bound} at $R_k b_j/r_K$, take
logarithms and divide by $mR_k$. Letting $k\to\infty$ gives
\[
 r_K=h_K(b_j/r_K)\le\max_{l\ne j}\{b_l\cdot b_j/r_K\}<r_K,
\]
a contradiction. Hence all three intercepts are finite.

Since the $b_j$ are noncollinear, the equations $c_j=c_0-b_j\cdot y$
determine $y\in\R^2$ and $c_0\in\R$ uniquely.
For $P_1(x)=P_u(x+y)-c_0$ the definition of $c_j$ and
\eqref{eq:intercept-bound} give $h_K\le P_1\le L_m$.
The same bounds hold for $P$ by \eqref{eq:P-equation}, so
$P_1-P\to0$ as $d(x)\to\infty$ by the estimate in \eqref{eq:phase-P}.

Near the $i$th ray we argue as in \eqref{eq:edge-P}.
The function $P_1(se_i+tn_i)-\alpha_e s$ is nonincreasing in $s$
and bounded below by $\max\{\beta_-t,\beta_+t\}$. Interior estimates
give local compactness after subtraction of the longitudinal affine
function. The limit $p_1(t)$ satisfies
\[
 p_1''=G(\alpha_e e_i+p_1'n_i),\qquad
 \max\{\beta_-t,\beta_+t\}\le p_1(t)
 \le m^{-1}\log(e^{m\beta_-t}+e^{m\beta_+t}).
\]
Thus $q=p_1-p$, with $p$ from \eqref{eq:edge-P}, tends to zero at
both ends and satisfies $|q''|\le\operatorname{Lip}(G)|q'|$.
The maximum principle on intervals gives $q=0$. Since the convergence
is uniform for bounded $t$, we have $P_1-P\to0$ also along sequences
tending to infinity at bounded distance from the rays. Hence
$P_1-P\to0$ at infinity. Applying the maximum principle on balls to
\[
 |\Delta(P_1-P)|\le\operatorname{Lip}(G)|\nabla(P_1-P)|,
\]
we obtain $P_1=P$. Taking gradients and using the injectivity of $F$
on $\mathcal O$, we conclude that $u(x+y)=U(x)$. By
\eqref{eq:end-decay} and the injectivity of $Q_i$, any period of $U$
has zero projection on each $n_i$. Thus $y$ is unique.
\end{proof}

\begin{proof}[Proof of the classification in Theorem~\ref{thm:main}]
We verify the hypotheses in Section~1 of Sandier--Sternberg
\cite{SandierSternberg2024}, using the numbering of
arXiv:2305.13474v2. By \eqref{eq:well-hessian} the wells are
nondegenerate, and $z\cdot\nabla W(z)=3|c|^2|z|^6+O(|z|^5)$ at
infinity. In the metric of their equation (1.4), a curve $\gamma$
has length
\[
 \int\sqrt{2W(\gamma)}\,|\gamma'|=\int|(F\circ\gamma)'|.
\]
The connection attains the lower bound $|b_i-b_j|$ for the distance
between $a_i$ and $a_j$, and these distances satisfy the strict
triangle inequalities. The image under $F$ of any shortest curve
traverses the segment from $b_i$ to $b_j$ monotonically.
Its interior contains no critical value. Parametrizing the image by
arclength $s$ and taking $dt/ds=|f(\gamma)|^{-2}$, we obtain
\eqref{eq:connection-first-order}. By \eqref{eq:vertex-expansion},
$t$ ranges over $\R$. Lemma~\ref{lem:connections} then gives uniqueness
of the shortest curve up to reparametrization.

An entire minimizer $u$ is bounded by the estimate at the beginning of
this section and satisfies (1.13) of \cite{SandierSternberg2024}, since
each admissible competitor differs from $u$ by a compactly supported
$H^1$ map. By Proposition~3.1, Theorem~3.6 and Proposition~3.7 of that
paper, along some $R_k\to\infty$ we have $u(R_k\,\cdot)\to v_0$ in
$L^1_{\rm loc}$, where $v_0$ is a well, two half-planes or three sectors
with vertex at zero. Indeed, for every positive integer $m$,
$u(mR_k\,\cdot)\to v_0(m\,\cdot)$ in $L^1(B_1)$ by rescaling the
convergence on $B_m$, so the cones agree on overlapping disks.

For a constant limit, Proposition~4.2 of \cite{SandierSternberg2024}
gives uniform convergence on $\overline B_1$, hence $u(x)=v_0$ by
evaluation at $x/R_k$. For two half-planes take the normal $\nu$ from
$a_i$ to $a_{i+1}$ as the second coordinate axis. Theorem~1.3 of
\cite{SandierSternberg2024} then gives $u(x)=Q_i(x\cdot\nu-h)$.

In the third case let $\tau_i$ be the outward unit vector on the ray
separating $a_i$ and $a_{i+1}$. By (2.1) and (3.4) of
\cite{SandierSternberg2024}, $v_0$ minimizes the weighted perimeter
under compactly supported changes of the partition. In the unit disk
we join a point $z$ near zero to the three points $\tau_i$ by straight
segments and keep the phases on the circular arcs fixed. Thus
$\sum_i\sigma_i|\tau_i-z|$ has a minimum at $z=0$.
Differentiating gives $\sum_i\sigma_i\tau_i=0$. By \eqref{eq:young},
\[
 \tau_i\cdot\tau_j
 =\frac{\sigma_k^2-\sigma_i^2-\sigma_j^2}{2\sigma_i\sigma_j}
 =e_i\cdot e_j\qquad(\{i,j,k\}=\{1,2,3\}).
\]
Since $e_1,e_2$ are independent, these identities determine a unique
$O\in O(2)$ with $Oe_i=\tau_i$ for all $i$. The two bounding rays
determine each sector uniquely since its interior contains no other
ray. Hence $u(O\,\cdot)$ satisfies \eqref{eq:one-blow-down} with
the prescribed labels even when $O$ reverses orientation.
It is still a minimizer, so Proposition~\ref{prop:three-phase} gives
$u(Ox)=U(x-b)$. Thus $u(x)=U(O^T(x-y))$ with $y=Ob$.

Conversely, the constant wells have zero energy and rigid motions
preserve minimality. For $\nu=e^{i\beta}$ the map
$v(x)=Q_i(x\cdot\nu-h)$ satisfies
$\D v=e^{-i\beta}n_i\overline{f(v)}$. The energy identity
\eqref{eq:calibration} with this constant phase proves minimality.
The three cases have respectively one, two and three phases at infinity
by the well limits and \eqref{eq:phase-decay}. In the last case the
labeled rays determine $O$ and Proposition~\ref{prop:three-phase}
determines the translation. For the prescribed sectors $O=I$, so
$h_i=y\cdot n_i$ and centering gives $y=0$.
\end{proof}

The next result gives a strict form of the scalar gradient bound
of Modica \cite{Modica1985} for $U$. The bound can fail for bounded
entire solutions of elliptic systems \cite{Smyrnelis2015Gradient}.

\begin{corollary}\label{cor:triangle}
Let $U$ be the junction of Theorem~\ref{thm:main} and let $P$ be the
function in \eqref{eq:P-equation} and \eqref{eq:U-construction}.
Then $D^2P$ is positive definite throughout $\R^2$, and
\[
 U:\R^2\longrightarrow\mathcal O,\qquad
 F\circ U=\nabla P:\R^2\longrightarrow K^\circ
\]
are orientation-preserving diffeomorphisms. Moreover,
\[
 W(U)-\tfrac12|\nabla U|^2=\det dU>0,\qquad
 \int_{\R^2}\big(W(U)-\tfrac12|\nabla U|^2\big)\,dx=|\mathcal O|.
\]
The entire $C^1$ solutions of $\D u=\overline{f(u)}$ are precisely
\[
 u(x)=a_i,\qquad u(x)=Q_i(x\cdot n_i-h),\qquad u(x)=U(x-y),
\]
where $i\in\{1,2,3\}$, $h\in\R$ and $y\in\R^2$.
\end{corollary}

\begin{proof}
We adapt Korevaar's two-point argument \cite{Korevaar1983} to prove
that $P$ is convex. To control the second differences of $P$
at infinity, let $p_{e_i}$ denote the limit $p$ in \eqref{eq:edge-P}
on the $i$th end. Since $P(se_i+tn_i)-s h_K(e_i)$ decreases to
$p_{e_i}(t)$ and $p_{e_i}''\ge0$, each function
\[
 \underline P_i(x)=h_K(e_i)(x\cdot e_i)+p_{e_i}(x\cdot n_i)
\]
is convex and lies below $P$. Thus $\underline P=\max\{h_K,\underline P_1,\underline P_2,\underline P_3\}$
is a convex minorant of $P$. By \eqref{eq:phase-P},
$P-\underline P\to0$ as $d(x)\to\infty$. On the other hand,
$(P-\underline P_i)(se_i+tn_i)\to0$ as $s\to\infty$, uniformly for $t$ in
bounded intervals, by the convergence preceding \eqref{eq:edge-P}.
It follows that $P(x)-\underline P(x)\to0$ as $|x|\to\infty$.

Set
\[
 Z(x,z)=P(x)-\tfrac12\big(P(x+z)+P(x-z)\big)
 \le P(x)-\underline P(x).
\]
Suppose that $Z(x_0,z_0)=a>0$. Choose $R>|x_0|$ so that
$P-\underline P<a/3$ on $\partial B_R$ and then take
$\lambda>\operatorname{Lip}(G)$ and $\delta>0$ with
$\delta e^{\lambda R}<a/3$. For $|x|\le R$ we have
\[
 P(x+z)+P(x-z)\ge h_K(z)+h_K(-z)-2r_K R
 \ge c_K|z|-2r_K R,
\]
where $c_K>0$ is the minimum width of $K$. Consequently
$Z+\delta e^{\lambda x_1}$ attains its maximum on
$\overline B_R\times\R^2$ at an interior point. Differentiating
there in $z$ and $x$, we find
\[
 \nabla P(x+z)=\nabla P(x-z)
 =\nabla P(x)+\delta\lambda e^{\lambda x_1}(1,0).
\]
By \eqref{eq:P-equation},
\[
 0\ge\Delta_x\big(Z+\delta e^{\lambda x_1}\big)
 \ge\delta\lambda e^{\lambda x_1}\big(\lambda-\operatorname{Lip}(G)\big)>0,
\]
a contradiction. Thus $Z\le0$ and $P$ is convex.

Fix a unit vector $\xi$ and put $v=P_{\xi\xi}\ge0$. We have
\[
 \Delta v-DG(\nabla P)\cdot\nabla v
 =D^2G(\nabla P)[D^2P\,\xi,D^2P\,\xi].
\]
Since $|D^2P\,\xi|^2\le(\Delta P)v$ and
$\nabla P(\overline B_R)\Subset K^\circ$, the absolute value of
the right-hand side is bounded by $C_Rv$ on each ball $B_R$.
If $v$ vanished at a point, the strong minimum principle applied to
$\Delta v-DG(\nabla P)\cdot\nabla v-C_Rv\le0$ on increasing balls
would give $v\equiv0$. Then $P(t\xi)$ would be affine in $t$, contrary
to $P=h_K+O(1)$ and $h_K(\xi)+h_K(-\xi)>0$. This proves the positive
definiteness of $D^2P$.

For $p\in K^\circ$ we have
$P(x)-p\cdot x\ge\operatorname{dist}(p,\partial K)|x|$.
Strict convexity therefore gives a unique solution of $\nabla P(x)=p$.
The inverse function theorem and Lemma~\ref{lem:connections} give
the two diffeomorphisms. Both preserve orientation since
$\det D^2P=|f(U)|^2\det dU>0$. The identity
$2W(U)=|\D U|^2=|\nabla U|^2+2\det dU$ and a change of variables
give the integral formula.

Finally, let $u$ be an entire $C^1$ solution of $\D u=\overline{f(u)}$.
Applying $\Db$ in the sense of distributions gives
$\Delta u=f(u)\overline{f'(u)}$, so $u$ is smooth by elliptic
regularity. By \eqref{eq:calibration} and the same density argument
as for $U$, the map $u$ minimizes the energy. We can therefore apply
the classification of minimizers in Theorem~\ref{thm:main}.
For $u(x)=Q_i(x\cdot\nu-h)$ with $|\nu|=1$ we have
$\D u=\bar\nu n_i\overline{f(u)}$, which forces $\nu=n_i$.
If $u(x)=U(z)$ with $z=O^T(x-y)$, then
\[
 \det du(x)=W(u(x))-\tfrac12|\nabla u(x)|^2=\det dU(z)>0.
\]
Hence $\det O=1$. For a rotation $O$ of angle $\theta$,
$\D u(x)=e^{-i\theta}\D U(z)$. Since $f(U)$ never vanishes,
$O=I$. Conversely, each of the listed maps solves the first-order
equation by \eqref{eq:connection-first-order} and \eqref{eq:first-order}.
\end{proof}

\smallskip
We return to the two examples in the Introduction and verify the hypotheses of
Theorem~\ref{thm:main}. For $a_j=e^{2\pi i(j-1)/3}$,
$j=1,2,3$, we have
\begin{equation}
 W_*(z)=\frac12\prod_{j=1}^3|z-a_j|^2
       =\frac12|1-z^3|^2
 \label{eq:standard-potential}
\end{equation}
with $f(z)=1-z^3$ and $F(z)=z-z^4/4$. We obtain
\begin{equation}
 D^2W_*(a_j)=9I,\qquad F(a_j)=\frac34a_j,\qquad
 \sigma_i=\frac{3\sqrt3}{4}.
 \label{eq:standard-data}
\end{equation}
Thus the three end directions in Theorem~\ref{thm:main} make angles
of $2\pi/3$.

To construct the connections, we use
$\operatorname{Re}F'(z)=1-\operatorname{Re}z^3>0$ for $|z|<1$.
For distinct points $z,w$ of the closed unit disk we integrate along
the open chord to obtain
\[
 \operatorname{Re}\frac{F(z)-F(w)}{z-w}
 =\int_0^1\operatorname{Re}F'(w+t(z-w))\,dt>0.
\]
Hence $F$ is injective on the closed disk. Since
$|F(z)|=|1-z^3/4|\ge3/4$ for $|z|=1$, the argument principle gives
$\{|p|<3/4\}\subset F(\{|z|<1\})$. Each open side of $K$ lies in
this disk and lifts to an arc joining the corresponding roots.
We parametrize the side by $b_i+r n_i$, $0<r<\sigma_i$, and choose
$t$ so that
\[
 \frac{dr}{dt}=|f(F^{-1}(b_i+r n_i))|^2.
\]
By \eqref{eq:vertex-expansion} the right side is comparable to $r$
near $0$ and to $\sigma_i-r$ near $\sigma_i$. Thus $t$ ranges over
$\R$. The lifted curve $q$ satisfies \eqref{eq:connection-first-order},
hence $q''=\nabla W_*(q)$. Since $|q'|^2=2W_*(q)=dr/dt$, its action
is $\sigma_i$.

For $W_\varepsilon$ we take $f_\varepsilon(z)=i(1-z^2)(z-i\varepsilon)$
and choose its primitive $F_\varepsilon$ so that
\[
 F_\varepsilon(\pm1)=\pm\frac{2\varepsilon}{3},
 \qquad F_\varepsilon(i\varepsilon)
 =\frac{i}{12}(\varepsilon^4+6\varepsilon^2-3).
\]
For $\varepsilon>\sqrt{2\sqrt3-3}$ these values form a nondegenerate
isosceles triangle. For large $\varepsilon$ the triangle is acute
and not equilateral. Alikakos--Betel\'u--Chen
\cite[Example~3]{AlikakosBeteluChen2006} note the existence of connections from
$\pm1$ to $i\varepsilon$. Their Proposition~5.2 gives the threshold
$\varepsilon>\sqrt{2\sqrt3-3}$ for the connection from $-1$ to $1$
when $\varepsilon>0$. They use $2q''=\nabla W(q)$ with
$W=2W_\varepsilon$, so the parametrization is the same.
The same critical values, up to a rotation and translation, occur
in Afonso et al.\ \cite[Eqs.~(75)--(77)]{AfonsoEtAl2009} with
$\delta=i\varepsilon$. Setting $\mu_1=0$ and $\mu_2=\varepsilon$ in
the curve of marginal stability of Portugues--Townsend
\cite[Eq.~(6)]{PortuguesTownsend2002} gives
$\varepsilon^4+6\varepsilon^2-3=0$.

For either potential $W$ set
$\widetilde W(z)=\mu W((z-z_0)/\Lambda)$, where $\mu>0$, $z_0\in\C$
and $\Lambda\in\C\setminus\{0\}$. We take
\[
 \widetilde f(z)=\sqrt\mu\,f((z-z_0)/\Lambda),\qquad
 \widetilde F(z)=\sqrt\mu\,\Lambda F((z-z_0)/\Lambda).
\]
The critical values and the $i$th connection for $\widetilde W$ are
$\sqrt\mu\,\Lambda F(a_j)$ and $z_0+\Lambda Q_i(\sqrt\mu\,t/|\Lambda|)$,
respectively. Thus target translations, rotations and uniform dilations,
as well as multiplication of the potential by a positive constant,
preserve both structural assumptions.

In real coordinates $2W_*(u)=|u|^6-2u_1^3+6u_1u_2^2+1$.
The quartic potential of Geng \cite{Geng2026Classification},
\[
 W_{\mathrm q}(u)=|u|^4+2u_1u_2^2-\tfrac23u_1^3-|u|^2+\tfrac23,
\]
satisfies $W_{\mathrm q}(0)=2/3$, $\nabla_u W_{\mathrm q}(0)=0$ and
$\Delta_u W_{\mathrm q}(0)=-4$. Thus $\Delta_u\log W_{\mathrm q}(0)=-6$,
whereas $\log(|g|^2/2)$ is harmonic wherever the holomorphic function
$g$ is nonzero. This excludes such a representation even near zero.
Moreover, $W_{\mathrm q}$ differs from \eqref{eq:potential} by a nonzero
sextic polynomial, which cannot have compact support.

\section{Nondegeneracy and the weighted inverse}\label{sec:nondegeneracy}

For the junction $U$ constructed in Section~\ref{sec:construction} we write
\[
 H=-\Delta+D^2W(U),\qquad
 J_1=U_{x_1},\quad J_2=U_{x_2},\quad J_3=x^\perp\cdot\nabla U.
\]
The linearization of \eqref{eq:first-order} at $U$ is
\[
 A\phi=\D\phi-\overline{f'(U)\phi}.
\]
With respect to the real inner product, the map
$\phi\mapsto\overline{f'(U)\phi}$ is symmetric and $\D^*=-\Db$.
Using \eqref{eq:first-order}, we compute
\[
 \Db\overline{f'(U)}
 =\overline{f''(U)\D U}
 =f(U)\overline{f''(U)}.
\]
Hence
\begin{equation}\label{eq:jacobi-factorization}
 A^*A\phi
 =-\Delta\phi+\abs{f'(U)}^2\phi
       +f(U)\overline{f''(U)}\,\bar\phi
 =H\phi.
\end{equation}
In particular, the quadratic form of $H$ satisfies
\begin{equation}\label{eq:jacobi-square}
 \mathcal Q(\phi)
 :=\int_{\R^2}\bigl(\abs{\nabla\phi}^2+
                  \phi\cdot D^2W(U)\phi\bigr)
 =\int_{\R^2}\abs{A\phi}^2
 \qquad\bigl(\phi\in C_c^\infty(\R^2;\R^2)\bigr).
\end{equation}

\begin{proof}[Completion of the proof of Theorem~\ref{thm:main}]
Suppose $Hv=0$ and $|v(x)|\le Ce^{-c|x|}$ for some $c>0$.
We use the factorization of $H$ to prove that $v=0$. Since $v$ and $\Delta v=D^2W(U)v$ lie
in $L^2(\R^2)$, we have $v\in H^2(\R^2)$. By density,
\eqref{eq:jacobi-square} gives
\[
 \|Av\|_2^2=\ip{Hv}{v}=0.
\]
Thus $v$ satisfies
\begin{equation}\label{eq:linearized-bps}
 \D v=\overline{f'(U)v}.
\end{equation}
Using \eqref{eq:first-order} and \eqref{eq:linearized-bps}, we obtain
\[
 \D\bigl(f(U)v\bigr)
 =f'(U)\overline{f(U)}v+f(U)\overline{f'(U)v}
 =2\Re\bigl(f'(U)\overline{f(U)}v\bigr).
\]
The imaginary part gives $\operatorname{curl}(f(U)v)=0$.
Hence there exists a real function $\psi$ on $\R^2$ such that
\begin{equation}\label{eq:jacobi-scalar-potential}
 \psi_{x_1}+i\psi_{x_2}=f(U)v.
\end{equation}
Since $U$ takes values in $\mathcal O$, $f(U)$ never vanishes.
Substituting $v=(\psi_{x_1}+i\psi_{x_2})/f(U)$ into the real part,
we obtain
\begin{equation}\label{eq:jacobi-drift}
 \Delta\psi-\beta\cdot\nabla\psi=0,
 \qquad
 \beta=(2\Re a,-2\Im a),\qquad
 a=f'(U)\frac{\overline{f(U)}}{f(U)}.
\end{equation}
Although $f(U)\to0$ as $d(x)\to\infty$, the quotient
$\overline{f(U)}/f(U)$ has modulus one. The boundedness of $U$ gives
\begin{equation}\label{eq:jacobi-drift-bound}
 \abs{\beta}=2\abs{f'(U)}\le C.
\end{equation}

Equation~\eqref{eq:jacobi-scalar-potential} gives $|\nabla\psi(x)|\le Ce^{-c|x|}$.
Integration along each ray gives a limit $L(\nu)$ with
\begin{equation}\label{eq:scalar-ray-limit}
 |\psi(R\nu)-L(\nu)|\le C\int_R^\infty e^{-cr}\,dr
 \qquad(\nu\in S^1).
\end{equation}
Fix $x,y\in\R^2$ and take $R>\max\{|x|,|y|\}$. We apply the
maximum principle to $\psi$ and $-\psi$ in \eqref{eq:jacobi-drift} to obtain
\begin{equation}\label{eq:scalar-circle-osc}
 \begin{aligned}
 |\psi(x)-\psi(y)|
 &\le\operatorname{osc}_{B_R}\psi
 \le\operatorname{osc}_{\partial B_R}\psi\\
 &\le 2\pi R\sup_{\partial B_R}|\nabla\psi|
 \le CR e^{-cR}\longrightarrow0.
 \end{aligned}
\end{equation}
Thus $\psi$ is constant and all the limits in \eqref{eq:scalar-ray-limit}
coincide. Since $f(U)$ never vanishes, \eqref{eq:jacobi-scalar-potential}
gives $v=0$.

Now let $\phi$ be a Jacobi field satisfying
\begin{equation}\label{eq:slow-jacobi-growth}
 \abs{\phi(x)}\le C_\phi e^{\varepsilon_0\abs{x}}
\end{equation}
for a small $\varepsilon_0>0$ to be chosen independently of $\phi$.
In a narrow cone about each end the field has the expansion
\begin{equation}\label{eq:jacobi-affine-ends}
 \phi(se_i+tn_i)=(\ell_i^0+\ell_i^1 s)Q_i'(t)+R_i(s,t),
 \qquad
 \abs{D^kR_i(s,t)}\le C_\phi e^{-\kappa_0 s},
 \quad 0\le k\le2.
\end{equation}
Here $\ell_i^0,\ell_i^1\in\R$ and $\kappa_0>0$.
Outside the cones $\phi$ and its first two derivatives decay
exponentially in $\abs{x}$.

Before choosing $\varepsilon_0$, we fix $\theta_1,S>0$ so that the cones
$\{s>S,\ |t|<2\theta_1s\}$ are disjoint and lie in the cones of
\eqref{eq:end-decay}. Interior estimates give \eqref{eq:slow-jacobi-growth}
for the first two derivatives of $\phi$ as well.
By \eqref{eq:well-hessian} and \eqref{eq:phase-decay}, we can choose
$m,R_0,T_0>0$ such that $D^2W(U)\ge mI$ for $\abs{x}\ge R_0$ and
$d(x)\ge T_0$. In this region Kato's inequality gives
$(-\Delta+m)\abs{\phi}\le0$.

Fix $a_0>0$ small. For large $d(x)$ the square centered at $x$
with side length $2a_0d(x)$ lies in this region. By
\eqref{eq:slow-jacobi-growth}, $|\phi|\le C_\phi e^{C_0\varepsilon_0|x|}$
on its boundary. Comparison with exponential barriers on the square
and interior estimates give
\begin{equation}\label{eq:jacobi-phase-bound}
 \abs{D^k\phi(x)}
 \le C_\phi e^{C_0\varepsilon_0\abs{x}-c_0d(x)},
 \qquad 0\le k\le2.
\end{equation}
We increase $C_\phi$ to include points with bounded $d(x)$.
Outside the narrower cones $\{s>S,\ |t|<\theta_1s\}$ we have
$d(x)\ge c_{\theta_1}|x|$ for large $|x|$. We take
$C_0\varepsilon_0<c_0c_{\theta_1}$ so that
\eqref{eq:jacobi-phase-bound} gives exponential decay there.

To apply the transverse spectral gap on the $i$th end, we choose
$\chi\in C_c^\infty((-2\theta_1,2\theta_1))$ with $\chi=1$ on
$[-\theta_1,\theta_1]$ and set
\[
 \widetilde\phi(s,t)=\chi(t/s)\phi(se_i+tn_i).
\]
For $s>S$ and $t\in\R$, the equation $H\phi=0$ gives
\begin{equation}\label{eq:cutoff-jacobi-equation}
 (-\partial_s^2+T_i)\widetilde\phi=g,
\end{equation}
where we write $\chi$ for $\chi(t/s)$ and set
\begin{equation}\label{eq:cutoff-jacobi-source}
 g=\chi[D^2W(Q_i)-D^2W(U)]\phi
       -2\nabla\chi\cdot\nabla\phi-(\Delta\chi)\phi.
\end{equation}
The derivatives of $\chi$ vanish except where $d(x)\ge cs$, and
$|D^k\chi|\le Cs^{-k}$ for $1\le k\le3$. Since $g(s,\cdot)$ has
support of length $O(s)$, \eqref{eq:end-decay} and
\eqref{eq:jacobi-phase-bound} give
\[
 \norm{g(s,\cdot)}_2
 \le C_\phi s^{1/2}
 \left(e^{-(\kappa-C\varepsilon_0)s}
       +(s^{-1}+s^{-2})e^{-(c-C\varepsilon_0)s}\right).
\]
We differentiate \eqref{eq:cutoff-jacobi-source} once and use
\eqref{eq:end-decay} for the first derivatives of $U-Q_i$ and
\eqref{eq:jacobi-phase-bound} for the second derivatives of $\phi$
on the support of $\nabla\chi$. After decreasing $\varepsilon_0$
we obtain, for some $\gamma_0>0$,
\begin{equation}\label{eq:cutoff-source-bound}
 \norm{g(s,\cdot)}_{L^2(\R)}
 +\sup_t\norm{g}_{C^{0,\alpha}(B_1(s,t))}
 \le C_\phi e^{-\gamma_0s}
\end{equation}
for large $s$ and any fixed $0<\alpha<1$.

By Lemma~\ref{lem:transverse-gap}, $Q_i'$ spans the $L^2$ kernel
of $T_i$. Since $\|Q_i'\|_2^2=\sigma_i$, we set
\[
 \ell(s)=\sigma_i^{-1}\ip{\widetilde\phi(s,\cdot)}{Q_i'},\qquad
 w(s,t)=\widetilde\phi(s,t)-\ell(s)Q_i'(t).
\]
Then $\ip{w(s,\cdot)}{Q_i'}=0$. We project
\eqref{eq:cutoff-jacobi-equation} onto $Q_i'$ and its orthogonal
complement to obtain
\begin{equation}\label{eq:jacobi-projected-equations}
 -\ell''=\sigma_i^{-1}\ip{g}{Q_i'},\qquad
 -w_{ss}+T_i w=g-\sigma_i^{-1}\ip{g}{Q_i'}Q_i'.
\end{equation}
We integrate the first equation twice and use
\eqref{eq:cutoff-source-bound} to find $\ell_i^0,\ell_i^1\in\R$ such that
\begin{equation}\label{eq:affine-coefficient-decay}
 \abs{\ell(s)-\ell_i^0-\ell_i^1s}+\abs{\ell'-\ell_i^1}+\abs{\ell''}
 \le C_\phi e^{-\gamma_0s}.
\end{equation}

We test the second equation in \eqref{eq:jacobi-projected-equations}
against $w$. By \eqref{eq:transverse-gap} and \eqref{eq:cutoff-source-bound},
for some $\mu>0$ we have
\[
 \begin{aligned}
 \bigl(\|w(s,\cdot)\|_2^2\bigr)''
 &=2\|w_s\|_2^2+2\ip{T_i w}{w}-2\ip{g}{w}\\
 &\ge \mu\|w(s,\cdot)\|_2^2-C_\phi e^{-2\gamma_0s}.
 \end{aligned}
\]
On the other hand, \eqref{eq:slow-jacobi-growth} gives
\[
 \|w(s,\cdot)\|_2^2\le\|\widetilde\phi(s,\cdot)\|_2^2
 \le C_\phi(1+s)e^{C_1\varepsilon_0s}.
\]
We take $\varepsilon_0$ small enough that $C_1\varepsilon_0<\sqrt\mu$
and fix $0<\lambda<\min\{\sqrt\mu,2\gamma_0\}$. For each $\epsilon>0$
and all sufficiently large $T$, comparison on $[S,T]$ gives
\[
 \|w(s,\cdot)\|_2^2\le C_\phi e^{-\lambda(s-S)}
                 +\epsilon e^{\sqrt\mu(s-S)}.
\]
Indeed, for large $C_\phi$ the first term is a supersolution
and dominates $\|w(S,\cdot)\|_2^2$ at $S$. The second dominates
$\|w(T,\cdot)\|_2^2$ at $T$. We let $T\to\infty$
and then $\epsilon\downarrow0$ to obtain
$\|w(s,\cdot)\|_2^2\le C_\phi e^{-\lambda(s-S)}$.

Since $Q_i'\in L^1(\R)$, \eqref{eq:cutoff-source-bound} gives
$\|\ip{g}{Q_i'}\|_{C^{0,\alpha}([s,s+1])}\le C_\phi e^{-\gamma_0s}$.
Interior $H^2$ estimates on strips of fixed width, Sobolev embedding
and local Schauder estimates for \eqref{eq:jacobi-projected-equations}
now give
\[
 \sup_t\sum_{k=0}^2|D^kw(s,t)|
 \le C_\phi\bigl(e^{-\lambda(s-S)/2}+e^{-\gamma_0s}\bigr).
\]
Together with \eqref{eq:affine-coefficient-decay}, this proves
\eqref{eq:jacobi-affine-ends} where $\chi=1$.

For $p\in\R^2$, translation and rotation invariance
give $H(dU\,p)=HJ_3=0$. On the $i$th end we have $x^\perp=sn_i-te_i$,
so \eqref{eq:end-decay} yields
\[
 \begin{aligned}
 dU\,p&=(p\cdot n_i)Q_i'(t)+O_{C^1}(e^{-\kappa s}),\\
 J_3&=sU_t-tU_s=sQ_i'(t)+O_{C^1}((1+s)e^{-\kappa s}).
 \end{aligned}
\]

For $J=dU\,p$ or $J_3$, Green's identity on $B_R$ gives
\[
 0=\int_{\partial B_R}
       \bigl(\partial_\nu\phi\cdot J-\phi\cdot\partial_\nu J\bigr)\,dS.
\]
The arcs outside the cones contribute $o(1)$ by
\eqref{eq:jacobi-phase-bound} and \eqref{eq:phase-decay}.
On the arc in the $i$th cone we write $s=(R^2-t^2)^{1/2}$. Then
\[
 \partial_\nu=\frac sR\partial_s+\frac tR\partial_t,
 \qquad dS=\frac Rs\,dt.
\]
The leading terms of $\phi$ and $J$ are multiples of $Q_i'(t)$
with coefficients depending only on $s$, so their transverse
Wronskian vanishes. Since $(s/R)\,dS=dt$, the leading term in
$(\partial_\nu\phi\cdot J-\phi\cdot\partial_\nu J)\,dS$ is
\[
 \begin{cases}
 \ell_i^1(p\cdot n_i)|Q_i'(t)|^2\,dt &\text{for }J=dU\,p,\\
 \bigl(\ell_i^1s-(\ell_i^0+\ell_i^1s)\bigr)|Q_i'(t)|^2\,dt
       =-\ell_i^0|Q_i'(t)|^2\,dt &\text{for }J=J_3.
 \end{cases}
\]
Since $s\ge cR$, the exponential errors tend to zero after integration
even for the rotation. By the decay of $Q_i'$ and \eqref{eq:centering},
the integral of $|Q_i'|^2$ over the corresponding interval in $t$ is
$\sigma_i+o(1)$. Summing over $i$ and letting $R\to\infty$, we obtain
\begin{equation}\label{eq:affine-green-constraints}
 \sum_i\sigma_i\ell_i^1 n_i=0,\qquad
 \sum_i\sigma_i\ell_i^0=0.
\end{equation}
The calculation uses only stationarity, the Jacobi equation and the stated end
estimates, so both identities hold for any junction and Jacobi field
satisfying these conditions.

Rotating \eqref{eq:young} gives $\sum_i\sigma_i n_i=0$.
Since the $n_i$ span $\R^2$, this relation is unique up to a factor.
The first identity in \eqref{eq:affine-green-constraints} gives
$\ell_1^1=\ell_2^1=\ell_3^1=:\omega$. We also have
\[
 \{(\xi\cdot n_i)_{i=1}^3:\xi\in\R^2\}
 =\left\{r\in\R^3:\sum_i\sigma_i r_i=0\right\},
\]
since the space on the left lies in the one on the right and both
have dimension two. By the second identity in
\eqref{eq:affine-green-constraints}, there exists a unique $\xi\in\R^2$
such that $\ell_i^0=\xi\cdot n_i$ for all $i$.

Set $v=\phi-dU\,\xi-\omega J_3$. In each end cone
\eqref{eq:jacobi-affine-ends} gives
\[
 |v(se_i+tn_i)|\le C_\phi\bigl(e^{-\kappa_0s}+(1+s)e^{-\kappa s}\bigr)
 \le C_\phi e^{-c|x|}
\]
since $s\ge c|x|$. Outside the cones we have $d(x)\ge c|x|$ for
large $|x|$, so \eqref{eq:phase-decay} and \eqref{eq:jacobi-phase-bound}
give the same decay. Since every exponentially decaying Jacobi field vanishes, $v=0$. Thus
\eqref{eq:rigid-kernel-main} holds with $\varepsilon_*=\varepsilon_0$.

For fixed $t$, as $s\to\infty$, the expansion
$\phi(se_i+tn_i)=(\xi\cdot n_i+\omega s)Q_i'(t)+o(1)$
and $Q_i'(t)\ne0$ force $\omega=0$ for bounded fields. Since translations
are bounded,
\begin{equation}\label{eq:bounded-kernel-main}
 \ker_{L^\infty}H=\spn_\R\{U_{x_1},U_{x_2}\}.
\end{equation}
Decay forces $\xi\cdot n_i=0$ for all $i$, hence $\xi=0$.
This also proves independence of $J_1,J_2,J_3$. Their span contains
every polynomially growing field by \eqref{eq:slow-jacobi-growth}.
\end{proof}

Write $\langle x\rangle=(1+|x|^2)^{1/2}$. By smooth angular interpolation
outside a ball, choose a smooth positive $\rho$ with bounded first and
second derivatives such that $c_\rho\langle x\rangle\le\rho\le C_\rho\langle x\rangle$
and $\rho=s_i=x\cdot e_i$ outside the ball in cones slightly larger
than those in \eqref{eq:end-decay}. For $\delta>0$ set
\begin{equation}
 X_\delta=\{v:e^{\delta\rho}v\in H^2(\R^2;\R^2)\},
 \qquad \|v\|_{X_\delta}=\|e^{\delta\rho}v\|_{H^2},
 \label{eq:X-intro}
\end{equation}
and
\begin{equation}\label{eq:weighted-spaces}
 Y_\delta=\{g:e^{\delta\rho}g\in L^2(\R^2;\R^2)\},\qquad
 \norm{g}_{Y_\delta}=\norm{e^{\delta\rho}g}_{L^2}.
\end{equation}
For $u\in X_\delta$, integration by parts gives
\[
 \int_{\R^2}Hu\cdot J_k=0,\qquad k=1,2,3.
\]

\begin{proposition}\label{prop:weighted-linear}
We can choose $\delta_*>0$ and a nonnegative
$\zeta\in C_c^\infty(\R^2)$ so that the following conclusions hold
for every $0<\delta<\delta_*$.
The operator $H:X_\delta\to Y_\delta$ is injective and Fredholm
of index $-3$. Its range is
\begin{equation}\label{eq:weighted-range}
 \left\{g\in Y_\delta:
       \int_{\R^2}g\cdot J_k=0,\quad k=1,2,3\right\}.
\end{equation}
Set $Z_j=\zeta J_j$ and $\mathbf c=(c_1,c_2,c_3)$. The map
\[
 X_\delta\times\R^3\longrightarrow Y_\delta,\qquad
 (u,\mathbf c)\longmapsto Hu-\sum_{j=1}^3c_jZ_j
\]
is a bounded isomorphism. Its inverse sends $g\in Y_\delta$ to a
pair $(u,\mathbf c)$ satisfying
\[
 \norm{u}_{X_\delta}+\abs{\mathbf c}\le C_\delta\norm{g}_{Y_\delta}.
\]
\end{proposition}

\begin{proof}
Conjugating $H$ by $e^{\delta\rho}$ gives
\begin{equation}\label{eq:weighted-conjugation}
 H_\delta=e^{\delta\rho}He^{-\delta\rho}
 =H+2\delta\nabla\rho\cdot\nabla
       +\delta\Delta\rho-\delta^2\abs{\nabla\rho}^2.
\end{equation}
On the $i$th end we compare $H_\delta$ with
\[
 H_{i,\delta}=-\partial_s^2+2\delta\partial_s-\delta^2+T_i,\qquad
 T_i=-\partial_t^2+D^2W(Q_i(t)).
\]
After complexifying this real system and taking the Fourier
transform in $s$, we obtain
\[
 T_i+\xi^2-\delta^2+2i\delta\xi.
\]
On the complex span of $Q_i'$ the multiplier has modulus
$\xi^2+\delta^2$. On the orthogonal complement, \eqref{eq:transverse-gap}
bounds the real part from below by $\xi^2+\lambda_i/2$ if
$\delta^2<\lambda_i/2$. Plancherel's theorem and elliptic estimates give
\begin{equation}\label{eq:end-model-estimate}
 \norm{v}_{H^2}\le C_\delta\norm{H_{i,\delta}v}_2
 \qquad(v\in C_c^\infty(\R^2;\R^2)).
\end{equation}
In the $i$th cone outside $B_R$ we have $\rho=s_i$. Hence for $v$
supported there, \eqref{eq:end-decay} and \eqref{eq:end-model-estimate} give
\[
 \|v\|_{H^2}\le C_\delta\bigl(\|H_\delta v\|_2+e^{-cR}\|v\|_2\bigr).
\]
For fixed $\delta$ we take $R$ large enough to absorb the last term.

Away from the end cones, $D^2W(U)\ge mI$ for large $|x|$ by
\eqref{eq:phase-decay}. For $v$ supported in this region we integrate
by parts and obtain
\[
 \Re\ip{H_\delta v}{v}
 =\norm{\nabla v}_2^2+
       \int_{\R^2}v\cdot D^2W(U)v
       -\delta^2\int_{\R^2}\abs{\nabla\rho}^2\abs{v}^2
 \ge\|\nabla v\|_2^2+\tfrac m2\|v\|_2^2
\]
if $\delta^2\|\nabla\rho\|_\infty^2\le m/2$. Elliptic estimates
again give $\|v\|_{H^2}\le C_\delta\|H_\delta v\|_2$.

We use an angular partition of unity subordinate to the end cones
and phase regions, with a radial cutoff equal to zero on $B_R$ and
one outside $B_{2R}$. Each cutoff $\chi$ satisfies $|D^k\chi|\le CR^{-k}$
for $k=1,2$. Since
\[
 [H_\delta,\chi]v
 =-2\nabla\chi\cdot\nabla v-(\Delta\chi)v
             +2\delta\nabla\rho\cdot\nabla\chi\,v,
\]
we have $\|[H_\delta,\chi]v\|_2\le C_\delta R^{-1}\|v\|_{H^2}$.
For fixed $\delta$ we enlarge $R$ to absorb these terms and use
the interior estimate to obtain
\begin{equation}\label{eq:weighted-apriori}
 \norm{v}_{H^2}
 \le C_\delta\bigl(\norm{H_\delta v}_2+
                         \norm{v}_{H^1(B_{2R})}\bigr).
\end{equation}
By density, \eqref{eq:weighted-apriori} holds for all $v\in H^2(\R^2)$.
Since the restriction from $H^2(\R^2)$ to $H^1(B_{2R})$ is compact,
$H_\delta$ has a finite-dimensional kernel and closed range.
If $u\in X_\delta$ and $Hu=0$, Sobolev embedding gives $u(x)\to0$
as $|x|\to\infty$. By \eqref{eq:bounded-kernel-main} and the limits
on the ends, $u=0$.

Under the unweighted integral pairing, every functional annihilating
$H(X_\delta)$ has the form
\[
 g\longmapsto\int_{\R^2}g\cdot\phi,\qquad
 e^{-\delta\rho}\phi\in L^2.
\]
Taking $g=Hu$ with $u\in C_c^\infty(\R^2;\R^2)$, we obtain $H\phi=0$
in the sense of distributions. Interior elliptic estimates give
\[
 \abs{D^k\phi(x)}
 \le C\|\phi\|_{L^2(B_1(x))}
 \le C_\phi e^{C_\rho\delta\abs{x}},\qquad 0\le k\le2.
\]
We choose $\delta_*$ small enough that $C_\rho\delta_*<\varepsilon_*$
and the preceding estimates hold for $0<\delta<\delta_*$.
Then \eqref{eq:rigid-kernel-main} gives
$\phi\in\spn_{\R}\{J_1,J_2,J_3\}$.

Conversely, the $J_k$ grow at most linearly and define three
independent continuous functionals on $Y_\delta$. Integration by
parts and density in $X_\delta$ show that they annihilate
$H(X_\delta)$. Since the range is closed, it equals
\eqref{eq:weighted-range} and has codimension three. Thus $H$ has
index $-3$. By the bounded inverse theorem, for each $g$ in this
range the unique solution of $Hu=g$ in $X_\delta$ satisfies
\[
 \norm{u}_{X_\delta}\le C_\delta\norm{g}_{Y_\delta}.
\]

By compactness of the unit sphere in $\R^3$, the restrictions of the $J_k$ to
a sufficiently large ball are linearly independent. We choose a nonnegative
$\zeta\in C_c^\infty(\R^2)$, positive on this ball and independent of
$\delta$. Then the matrix $\mathsf C$ with entries
\[
 \mathsf C_{kj}=\int_{\R^2}\zeta J_j\cdot J_k
\]
is positive definite. For $g\in Y_\delta$ we test
$Hu-\sum_j c_jZ_j=g$ against each $J_k$ to obtain
\[
 \mathbf c=-\mathsf C^{-1}\left(\int_{\R^2}g\cdot J_k\right)_{k=1}^3.
\]
Then $g+\sum_jc_jZ_j$ satisfies \eqref{eq:weighted-range}, so
$Hu=g+\sum_jc_jZ_j$ has a unique solution $u\in X_\delta$.
Continuity of the pairings and the estimate on the range give
\[
 \abs{\mathbf c}\le C_\delta\norm{g}_{Y_\delta},\qquad
 \norm{u}_{X_\delta}\le C_\delta
 \Big\|g+\sum_jc_jZ_j\Big\|_{Y_\delta}
 \le C_\delta\norm{g}_{Y_\delta}.
\]
\end{proof}

\Needspace{11\baselineskip}
\section{Perturbations of the potential}
\label{sec:perturbation}

To prove Theorem~\ref{thm:perturbation}, we continue $U$ to nearby potentials
and show that every three-phase minimizer is a rigid motion of this
continuation.
We write $h=\|B\|_{C^4}$ and take $h$ sufficiently small.
Unless otherwise stated, the constants are uniform in $B$.
We use $x$ for the original coordinates and $y$ for the physical
coordinates of the perturbed junction.

\subsection{Continuation of the junction}\label{sec:connections-B}

By \eqref{eq:well-hessian} and the implicit function theorem,
each $a_j$ continues to a critical point $a_j(B)$ of $W+B$ which
depends $C^1$ on $B$. We choose disjoint balls about the $a_j$ on
which $W+B$ is uniformly strictly convex. Outside these balls $W$
has a positive lower bound. Thus, under \eqref{eq:equal-depth},
$V_B\ge0$ and its only zeros are the $a_j(B)$.

We subtract the critical value at $a_1(B)$ from those at
$a_2(B)$ and $a_3(B)$. At $B=0$ the derivative of this map is
\[
 b\longmapsto (b(a_2)-b(a_1),b(a_3)-b(a_1)).
\]
Two functions supported near $a_2$ and $a_3$ give a right inverse.
Hence $\mathcal M$ is a $C^1$ submanifold of codimension two near
zero. We use projection onto $T_0\mathcal M$ as a local chart.
A dot denotes differentiation along a $C^1$ curve in $\mathcal M$.
Since $a_j(B)$ is a critical point, $\dot m=\dot B(a_j(B))$ for each $j$.

Fix $i$ and write $Q=Q_i$, $p=Q'$, $T=T_i$ and $\sigma=\sigma_i$.
We use the subscripts $-$ and $+$ for $a_i$ and $a_{i+1}$.
Choose smooth functions $\chi_-+\chi_+=1$ with $\chi_-=1$ on
$(-\infty,-1]$ and $\chi_-=0$ on $[1,\infty)$. Set
\[
 D_B(t)=\sum_{\pm}\chi_\pm(t)(a_\pm(B)-a_\pm),\qquad
 q=Q+D_B+w .
\]
For $r_1(t)=(1+t^2)^{1/2}$ let $H^k_\beta=e^{-\beta r_1}H^k(\R;\R^2)$
with norm $\|e^{\beta r_1}w\|_{H^k}$, and put $L^2_\beta=H^0_\beta$.
We seek $(w,c)\in H^2_\beta\times\R$ satisfying
\begin{equation}\label{eq:connection-aug}
 -q''+\nabla V_B(q)-cp=0,\qquad
 \int_\R t|q'|^2\,dt=0 .
\end{equation}
For $\beta>0$ smaller than the decay rates of $Q$ at both ends,
the two left-hand sides define a $C^1$ map into $L^2_\beta\times\R$.
Indeed, on either tail $q=a_\pm(B)+z$ with $z=Q-a_\pm+w$, and
\[
 \nabla V_B(q)=\int_0^1 D^2V_B(a_\pm(B)+lz)z\,dl.
\]
Differentiation in the well positions leaves the decaying factor
$z$. Sobolev embedding controls the products, and the bound
on $|t|e^{-2\beta r_1}$ controls the moment integral.

At $(B,w,c)=(0,0,0)$ the derivative in $(w,c)$ is
\[
 (w,c)\longmapsto(Tw-cp,Lw),\qquad
 Lw=2\int_\R t p\cdot w'\,dt,\qquad Lp=-\sigma .
\]
For $(g,d)\in L^2\times\R$ we choose $c=-\langle g,p\rangle/\sigma$
so that $g+cp\perp p$. Lemma~\ref{lem:transverse-gap} and the
Lax--Milgram theorem give a unique weak solution $w_0\perp p$ of
$Tw_0=g+cp$. The equation holds also against $p$ and gives
$\|w_0\|_{H^2}\le C\|g\|_2$. Since $Lp=-\sigma$, the solution
at weight zero is $w=w_0+(Lw_0-d)p/\sigma$.
Conjugation by $e^{\beta r_1}$ adds
\[
 2\beta r_1'\partial_t+\beta r_1''-\beta^2(r_1')^2
\]
to $T$ and replaces $-p$ and $L$ by $-e^{\beta r_1}p$ and
$L(e^{-\beta r_1}\,\cdot\,)$. Since $Lw=-2\langle p+tp',w\rangle$
and $p,p'$ decay exponentially, the operator changes by $O(\beta)$
in norm from $H^2\times\R$ to $L^2\times\R$. We fix $\beta>0$
small enough for invertibility on all three ends.

The implicit function theorem gives a locally unique $C^1$ family
with $\|w\|_{H^2_\beta}+|c|\le Ch$. We test \eqref{eq:connection-aug}
against $q'$ and use \eqref{eq:equal-depth} to obtain
\[
 c\langle p,q'\rangle
 =\left[V_B(q)-\tfrac12|q'|^2\right]_{-\infty}^{+\infty}=0 .
\]
Since $\langle p,q'\rangle=\sigma+O(h)$, we obtain $c=0$ and set $Q_{i,B}=q$.
The moment condition fixes the translation uniquely, since replacing $q(t)$ by
$q(t-b)$ adds $b\|q'\|_2^2$ to the moment. For $\|\dot B\|_{C^4}\le1$ we have
\begin{equation}\label{eq:connection-tails-B}
 |w^{(k)}(t)|\le Ch e^{-\beta|t|},\qquad
 |\dot w^{(k)}(t)|\le C e^{-\beta|t|},\qquad 0\le k\le3 .
\end{equation}
Sobolev embedding gives these bounds for $k\le1$. For $k=2$ we
subtract the two integral formulas for $\nabla V_B(q)$ and
$\nabla W(Q)$ on each tail, expanding about the respective wells.
For $k=3$ we use the identity on the same tails
\[
 w'''=(D^2V_B(q)-D^2W(Q))Q'+D^2V_B(q)w'.
\]
We differentiate the same identities in $B$ to estimate $\dot w$.

The transverse operator $T_{i,B}=-\partial_t^2+D^2V_B(q)$
annihilates $q'$. For $u\perp q'$ write $u=u_0+ap$ with $u_0\perp p$.
Then $|a|=|\langle u,p-q'\rangle|/\sigma\le Ch\|u\|_2$.
Since the potential matrices differ by $O(h)$ uniformly,
\[
 \langle T_{i,B}u,u\rangle
 \ge\lambda_i\|u_0\|_{H^1}^2-Ch\|u\|_2^2
 \ge\tfrac12\lambda_i\|u\|_{H^1}^2
\]
for small $h$. In particular, the transverse kernel remains simple.

The first integral gives $\tfrac12|q'|^2=V_B(q)$. Consequently
\begin{equation}\label{eq:action-B}
 \sigma_i(B)=\int_\R\left(\tfrac12|q'|^2+V_B(q)\right)dt
 =\int_\R|q'|^2\,dt,\qquad
 \dot\sigma_i=\int_\R(\dot B(q)-\dot m)\,dt .
\end{equation}
Indeed, when we differentiate the action and integrate by parts,
the equation cancels the terms in $\dot q$ and $q'\cdot\dot q$
tends to zero at both ends. The difference $\dot B(q)-\dot m$
decays exponentially by \eqref{eq:connection-tails-B} and the
decay of $Q-a_\pm$ on the two tails.

Let $R_\alpha$ be counterclockwise rotation through $\alpha$.
Set $e_i(B)=R_{\alpha_i}e_i$, $n_i(B)=R_{\alpha_i}n_i$ and
$\alpha_1=0$. At $B=0$ and zero angles the derivative of
$\sum_i\sigma_i(B)e_i(B)$ in $(\alpha_2,\alpha_3)$ has columns
$\sigma_2n_2,\sigma_3n_3$. These columns are independent. By
\eqref{eq:young} and the implicit function theorem the balance
condition determines unique small angles depending $C^1$ on $B$,
with $|\alpha_i|\le Ch$. Differentiation at zero gives
\[
 \sigma_2\dot\alpha_2 n_2+\sigma_3\dot\alpha_3 n_3
 =-\sum_i\dot\sigma_i e_i .
\]

\begin{lemma}\label{lem:least-B}
Let $B\in\mathcal M$ be sufficiently small. The connection $Q_{i,B}$
minimizes the action from $a_i(B)$ to $a_{i+1}(B)$ uniquely up to
translation. The distance between these wells in the metric
$\sqrt{2V_B}\,|dz|$ equals $\sigma_i(B)$. The three distances
satisfy the strict triangle inequalities.
\end{lemma}

\begin{proof}
Consider any sequence $B_m\to0$ in $\mathcal M$. Write
$V_m=V_{B_m}$, $a_{j,m}=a_j(B_m)$ and $h_m=\|B_m\|_{C^4}$.
In the target plane we choose a diffeomorphism $\Theta_m$ equal to
$z\mapsto z+a_{j,m}-a_j$ near each $a_j$ and to the identity outside
small disjoint balls about the wells. We use fixed cutoffs in these
balls so that
\begin{equation}\label{eq:move-wells}
 \|\Theta_m-I\|_{C^2}\le Ch_m,\qquad
 (1-Ch_m)W\le V_m\circ\Theta_m\le(1+Ch_m)W .
\end{equation}
Near $a_j$ the difference $V_m\circ\Theta_m-W$ vanishes to second
order and has Hessian of size $O(h_m)$. There $W\ge c|z-a_j|^2$.
Elsewhere the difference is $O(h_m)$ and $W$ has a positive lower
bound. The bound on $D\Theta_m-I$ gives the same multiplicative
comparison for the kinetic energies. Thus the distances between
the new wells tend to the corresponding $|b_i-b_j|$, and the
triangle inequalities remain strict.

By the geodesic description in
\cite[(1.4)--(1.7) in arXiv:2305.13474v2]{SandierSternberg2024},
each pair of wells admits a shortest curve which avoids the third
well. In the equipartition parametrization this curve minimizes the
action and solves the connection equation. Conversely,
\[
 \tfrac12|q'|^2+V_m(q)\ge\sqrt{2V_m(q)}\,|q'|
\]
forces every action minimizer to trace a shortest curve and satisfy
equipartition.

Let $q_m$ be any action minimizer from $a_{i,m}$ to $a_{i+1,m}$.
We translate $q_m$ so that $q_m(0)$ stays a fixed positive distance
from all the wells. Its image is uniformly bounded since a curve
from a fixed large radius $L_0$ to radius $L>L_0$ has metric length
at least $c\int_{L_0}^L r^3\,dr$. Equipartition and the equation
give local $C^2$ compactness.

Set $z_m=\Theta_m^{-1}\circ q_m$. The limits of $F(z_m(t))$ at
$-\infty$ and $+\infty$ differ by $b_{i+1}-b_i=\sigma_i n_i$.
Thus \eqref{eq:move-wells} gives
\[
 \frac12\int_\R |z_m'-n_i\overline{f(z_m)}|^2\,dt
 =\int_\R\left(\frac12|z_m'|^2+W(z_m)\right)dt-\sigma_i=o(1).
\]

Every subsequential limit $q$ is nonconstant, has finite action
and satisfies $q'=n_i\overline{f(q)}$. Bounded derivatives and
integrability of $W(q)$ imply $W(q(t))\to0$ at either end, so
each end tends to a well. Since $(F(q))'=n_i|q'|^2$ and the critical
values are noncollinear, the ordered pair of limits is $a_i,a_{i+1}$.
By Lemma~\ref{lem:connections}, a further fixed translation gives
$q=Q_i$.

Since $Q_i$ accounts for the whole limiting action, we have
\[
 \lim_{T\to\infty}\limsup_{m\to\infty}\int_{|t|>T}
 \left(\tfrac12|q_m'|^2+V_m(q_m)\right)dt=0
\]
along this subsequence. If $q_m$ left the corresponding well
neighborhood on either tail, it would cross an annulus at a fixed
positive cost. Thus on the right $v=|q_m-a_{i+1,m}|^2$ satisfies
$v''\ge cv$, and comparison gives a uniform exponential bound.
We argue in the same way on the left and use equipartition and the
equation to obtain exponential bounds for the first two derivatives.
In particular,
$\int_\R t|q_m'|^2\,dt\to0$, so a translation tending to zero
centers $q_m$. With $D_{B_m}$ as defined before \eqref{eq:connection-aug},
local convergence and the tail bounds give
\[
 \|q_m-Q_i-D_{B_m}\|_{H^2_{\beta'}}\longrightarrow0
\]
for a fixed sufficiently small $\beta'\in(0,\beta)$. The implicit
function theorem for \eqref{eq:connection-aug} applies at $\beta'$,
and the family constructed at $\beta$ lies in this neighborhood of
uniqueness. Thus $q_m=Q_{i,B_m}$ for all large $m$ along the
subsequence. A sequence of distinct centered minimizers would
contradict this equality. The equipartition parametrization also
gives uniqueness of the shortest curve up to reparametrization.
\end{proof}

A rotation by $\theta$ moves $se_i$ a normal distance $s|\sin\theta|$.
We therefore rotate the ends by $\Phi_B$ and account for the changes
in the wells and profiles through $A_B$. Choose $R$ so large
that $B_R$ contains the supports of the $Z_j$ in
Proposition~\ref{prop:weighted-linear} and the end estimates hold
beyond $R$ in three disjoint narrow cones. In polar coordinates
$x=(r,\theta)$ choose a smooth $\chi(r)$ equal to zero for $r\le R$
and one for $r\ge2R$. Let $\zeta_i$ be smooth angular cutoffs
supported in these cones and equal to one near the respective rays.
We set
\begin{equation}\label{eq:end-map}
 \Phi_B(r,\theta)=(r,\theta+f_B(r,\theta)),\qquad
 f_B(r,\theta)=\chi(r)\sum_i\alpha_i \zeta_i(\theta).
\end{equation}
The Jacobian ${\mathfrak j}=\det D\Phi_B=1+\partial_\theta f_B$ lies between
$1/2$ and $3/2$ for small $h$. Thus $\Phi_B$ maps each circle
diffeomorphically onto itself and is the identity on $B_R$.
Set $M=D\Phi_B$ and $G={\mathfrak j}M^{-1}M^{-T}$. In the orthonormal polar
frames at $x$ and $\Phi_B(x)$ the matrix of $M$ is
\[
 \begin{pmatrix}1&0\\ r\partial_r f_B&{\mathfrak j}\end{pmatrix}.
\]
Outside $B_{2R}$ each angular differentiation in a Cartesian
derivative contributes a factor $r^{-1}$. On the fixed annulus
$R<r<2R$ we also estimate $r\partial_r f_B$ and its derivatives.
Thus in Cartesian coordinates
\begin{equation}\label{eq:metric-B}
 |D^k(M-I)|+|D^k(G-I)|+|D^k({\mathfrak j}-1)|
 \le C h\langle x\rangle^{-k},\qquad 0\le k\le2 .
\end{equation}
For $\|\dot B\|_{C^4}\le1$ the corresponding bounds for
$\dot M,\dot G,\dot {\mathfrak j}$ hold without the factor $h$.
In particular $G$ is uniformly elliptic. Where $\Phi_B$ is a rigid
rotation, $G=I$ and ${\mathfrak j}=1$.

Write $\mathcal N_B(u)=-\Delta_y u+\nabla V_B(u)$.
For $u^\sharp=u\circ\Phi_B$ the change of variables in the weak equation gives
\begin{equation}\label{eq:pullback-B}
 \mathcal F_B(u^\sharp):=-\operatorname{div}_x(G\nabla_x u^\sharp)+{\mathfrak j}\nabla V_B(u^\sharp)
 ={\mathfrak j}\,\mathcal N_B(u)\circ\Phi_B .
\end{equation}
Here $G$ acts on the spatial gradient of each component. The factor
${\mathfrak j}$ makes the linearization symmetric for the unweighted integral
pairing in $x$.

Choose smooth angular cutoffs $d_i$ equal to one on smaller cones
about the rays, with supports in the interior of $\{\zeta_i=1\}$.
For $x$ in the interior of $S_j$ put $D_B^*(\theta)=a_j(B)-a_j$.
With $t_i=x\cdot n_i$ define
\begin{equation}\label{eq:reference-map}
 A_B(x)=U(x)+\chi(r)\left[
 \sum_i d_i(\theta)(Q_{i,B}(t_i)-Q_i(t_i))
 +\Big(1-\sum_i d_i(\theta)\Big)D_B^*(\theta)\right].
\end{equation}
The coefficient of $D_B^*$ vanishes near every jump, so the last
product extends smoothly by zero across the rays. By
\eqref{eq:connection-tails-B}, the map $B\mapsto A_B-U$ is $C^1$
in the uniform $C^2$ norm and $\|A_B-U\|_{C^2}\le Ch$.

\begin{proposition}\label{prop:continuation}
There exist $\eta>0$ and $h_0>0$ such that for $B\in\mathcal M$ with
$\|B\|_{C^4}<h_0$ the equation $-\Delta u+\nabla V_B(u)=0$ has a
solution $U_B$ with $U_0=U$ satisfying \eqref{eq:phase-decay} and
\eqref{eq:end-decay} uniformly for the perturbed data.
The map $B\mapsto v_B=U_B\circ\Phi_B-A_B$ is $C^1$ into $X_\eta$ and
$\|v_B\|_{X_\eta}\le C\|B\|_{C^4}$. Any solution $u$ with
$\|u\circ\Phi_B-A_B\|_{X_\eta}$ sufficiently small equals $U_B$.

Set $H_B=-\Delta+D^2V_B(U_B)$ and $\rho_B=\rho\circ\Phi_B^{-1}$.
The weighted kernel of $H_B$ satisfies
\begin{equation}\label{eq:kernel-B}
 \begin{aligned}
 &\{\phi:H_B\phi=0,\ e^{-\eta\rho_B}\phi\in L^2(\R^2;\R^2)\}\\
 &\qquad=\spn_\R\{\partial_{y_1}U_B,\partial_{y_2}U_B,
                              y^\perp\cdot\nabla U_B\}.
 \end{aligned}
\end{equation}
The same identity holds with $e^{-\mu\langle y\rangle}$ in place
of $e^{-\eta\rho_B}$ for all sufficiently small $\mu>0$, uniformly in $B$.
\end{proposition}

\begin{proof}
The residual $E_B=\mathcal F_B(A_B)$ satisfies, for some $a>0$,
\begin{equation}\label{eq:residual-B}
 |E_B(x)|+|\nabla E_B(x)|\le Ch e^{-ar},\qquad
 |\dot E_B(x)|\le C e^{-ar}\quad(\|\dot B\|_{C^4}\le1).
\end{equation}
For $r>2R$ we compare $A_B$ locally with a solution $P_B$ of
$\mathcal F_B(P_B)=0$. In a cone about the $i$th ray where $d_i=1$,
we take $P_B=Q_{i,B}(t_i)$ since $G=I$ and ${\mathfrak j}=1$.
In $S_j$ away from the rays we take $P_B=a_j(B)$. We let the two
regions overlap and require $d(x)\ge cr$ in the second.
In either region we set $z_B=A_B-P_B$ and write
\[
 E_B=-\operatorname{div}(G\nabla z_B)
       +{\mathfrak j}\int_0^1 D^2V_B(P_B+\ell z_B)z_B\,d\ell .
\]
In the cone $z_B=U-Q_i(t_i)$ is independent of $B$. In the second
region
\[
 z_B=U-a_j+\sum_i d_i(\theta)
       \big(Q_{i,B}(t_i)-Q_i(t_i)-a_j(B)+a_j\big).
\]
On the support of each summand $|t_i|\ge c'r$, and the two profiles
approach $a_j(B)$ and $a_j$, respectively. By
\eqref{eq:phase-decay}, \eqref{eq:end-decay} and \eqref{eq:connection-tails-B},
in both regions we have
\[
 \sum_{k=0}^3\big(|D^k z_B|+|D^k\dot z_B|\big)\le Ce^{-ar}
 \qquad (\|\dot B\|_{C^4}\le1).
\]
To bound the third derivatives of $U-Q_i$ and $U-a_j$ we use
interior estimates for their difference equations on unit balls
in slightly larger regions.

We differentiate the formula for $E_B$ once in $B$ and at most once
in $x$. Each term contains $z_B$, $\dot z_B$ or one of their
derivatives, and the derivatives of $V_B$ have order at most four.
Thus \eqref{eq:metric-B} gives
\[
 |\dot E_B(x)|+|\nabla\dot E_B(x)|\le Ce^{-ar}.
\]
On $B_{2R}$ the same bound follows from \eqref{eq:connection-tails-B},
\eqref{eq:metric-B} and \eqref{eq:reference-map}. The segment from $0$ to $B$ in the local chart corresponds to a curve of
length $O(h)$ in $\mathcal M$. Integrating the derivative bound along this
curve and using $E_0=0$ gives \eqref{eq:residual-B}.

Fix $0<\eta<\delta_*$ with $C_\rho\eta<a$, where $\delta_*$
is given by Proposition~\ref{prop:weighted-linear}. By
\eqref{eq:residual-B}, $\|E_B\|_{Y_\eta}\le Ch$ and, uniformly in $B$,
\[
 \sup_{\dot B\in T_B\mathcal M,\ \|\dot B\|_{C^4}\le1}
 \int_{|x|>S} e^{2\eta\rho}|\dot E_B|^2\,dx
 \le C\int_S^\infty r e^{-2(a-C_\rho\eta)r}\,dr\longrightarrow0.
\]
On compact sets the derivative is continuous in operator norm.
Hence $B\mapsto E_B$ is $C^1$ into $Y_\eta$.

For $v\in X_\eta$ and $\mathbf c\in\R^3$ consider
\begin{equation}\label{eq:perturbed-augmented}
 \mathcal F_B(A_B+v)-\sum_{j=1}^3 c_j Z_j=0 .
\end{equation}
The difference $\mathcal F_B(A_B+v)-E_B$ equals
\[
 -\operatorname{div}(G\nabla v)
 +{\mathfrak j}\int_0^1D^2V_B(A_B+lv)v\,dl .
\]
Since the first two derivatives of $\rho$ are bounded,
\[
 \sum_{k=0}^2\|e^{\eta\rho}D^kv\|_2\le C_\eta\|v\|_{X_\eta}.
\]
By \eqref{eq:metric-B} and $X_\eta\hookrightarrow L^\infty$, the
nonlinear remainder in $v$ has $Y_\eta$ norm at most
$C\|v\|_\infty\|v\|_{X_\eta}$. Differentiating the difference in $B$
leaves a factor $v$ or one of its derivatives. Thus the left-hand
side of \eqref{eq:perturbed-augmented} is $C^1$ into $Y_\eta$ near
the origin. Its derivative in $(v,\mathbf c)$ at the origin is the
isomorphism of Proposition~\ref{prop:weighted-linear}. The implicit
function theorem gives a locally unique $C^1$ family $(v_B,\mathbf c_B)$
with
\begin{equation}\label{eq:perturbation-small}
 \|v_B\|_{X_\eta}+|\mathbf c_B|\le Ch .
\end{equation}

Set $u_B=A_B+v_B$ and $U_B=u_B\circ\Phi_B^{-1}$. The force and torque identities for $\mathbf c_B$ depend on the behavior of
$U_B$ along the ends. By
\eqref{eq:perturbed-augmented},
\[
 -\operatorname{div}(G\nabla v_B)
 +{\mathfrak j}\left(\int_0^1D^2V_B(A_B+lv_B)\,dl\right)v_B
 =\sum_j c_{j,B}Z_j-E_B .
\]
Fix $0<\alpha<1$. Since $\nabla\rho$ is bounded, local Sobolev
embedding and \eqref{eq:perturbation-small} give
\[
 \|v_B\|_{C^{0,\alpha}(B_2(x))}\le Ch e^{-\eta\rho(x)}.
\]
The coefficients of the equation for $v_B$ and the first derivatives
of $G$ have uniformly bounded local $C^{0,\alpha}$ norms. Each
$Z_j$ has compact support. Since $C_\rho\eta<a$, estimates
\eqref{eq:residual-B} and \eqref{eq:perturbation-small} give
\[
 \Big\|\sum_j c_{j,B}Z_j-E_B\Big\|_{C^{0,\alpha}(B_2(x))}
 \le Ch e^{-\eta\rho(x)}.
\]
The interior Schauder estimate now yields
\begin{equation}\label{eq:correction-B}
 \begin{aligned}
 \|v_B\|_{C^{2,\alpha}(B_1(x))}
 &\le C\left(\|v_B\|_{L^\infty(B_2(x))}
    +\Big\|\sum_j c_{j,B}Z_j-E_B\Big\|_{C^{0,\alpha}(B_2(x))}\right)\\
 &\le Ch e^{-\eta\rho(x)} .
 \end{aligned}
\end{equation}
In the smaller cones at infinity we have
$y=se_i(B)+tn_i(B)=\Phi_B(se_i+tn_i)$. Hence
\[
 U_B(y)-Q_{i,B}(t)=U(se_i+tn_i)-Q_i(t)+v_B(se_i+tn_i).
\]
Estimates \eqref{eq:end-decay} and \eqref{eq:correction-B} give
the end estimate for $U_B$. Inside these cones we use the tails of
$Q_{i,B}$ to deduce the phase estimate. Outside them we use
$A_B=a_j(B)+z_B$. The angular maps preserve the cyclic order and
are uniformly bi-Lipschitz, so both estimates hold in the new sectors.

If all three angles between successive rays exceed $\pi/2$, the proof
of \eqref{eq:acute-whole-line} gives the same estimate for $U_B$ on
the full transverse lines. The constants and decay rates may depend
on the angles. They are uniform when the angles are at least
$\pi/2+\delta_0$ for some fixed $\delta_0>0$.

Since $\Phi_B$ is the identity on $B_R$ and $B_R$ contains the
supports of the $Z_j$, \eqref{eq:pullback-B} gives
$\mathcal N_B(U_B)=\sum_j c_{j,B}Z_j$ in physical coordinates.
For a map $u$ define its stress tensor by
\[
 \mathcal T_{\alpha\beta}
 =\partial_\alpha u\cdot\partial_\beta u
 -\left(\tfrac12|\nabla u|^2+V_B(u)\right)\delta_{\alpha\beta}.
\]
Its divergence has components
$-\mathcal N_B(u)\cdot\partial_\beta u$. For a translation or
rotation field $X$, the contraction of $\mathcal T$ with $\nabla X$
vanishes by symmetry. Hence
\begin{equation}\label{eq:stress-identity}
 \int_{\partial B_S}X\cdot\mathcal T\nu\,dS
 =-\int_{B_S}\mathcal N_B(u)\cdot du X\,dy .
\end{equation}
Let $E_i$ be the unit directions of the three ends and $H_i\in\R$.
In coordinates $y=sE_i+tE_i^\perp$ suppose $u$ converges
exponentially in $C^1$ to $Q_{i,B}(t-H_i)$ in the $i$th cone as in
\eqref{eq:end-decay}, and to the respective wells outside the cones.
Equipartition gives, in the $i$th cone,
\[
 \mathcal T=-|Q_{i,B}'(t-H_i)|^2 E_i\otimes E_i+O(e^{-cs}).
\]
On each end arc $(\nu\cdot E_i)\,dS=dt$ and $y^\perp\cdot E_i=-t$.
Using the moment condition in \eqref{eq:connection-aug}, we obtain
for every constant vector $\xi$
\begin{align}
 \lim_{S\to\infty}\int_{\partial B_S}\xi\cdot\mathcal T\nu\,dS
 &=-\sum_i\sigma_i(B)\xi\cdot E_i,\label{eq:stress-translation}\\
 \lim_{S\to\infty}\int_{\partial B_S}y^\perp\cdot\mathcal T\nu\,dS
 &=\sum_i\int_\R t|Q_{i,B}'(t-H_i)|^2\,dt
 =\sum_i\sigma_i(B)H_i.\label{eq:stress-rotation}
\end{align}
The errors are $O(S^2e^{-cS})$ even for rotation. For $u=U_B$,
$E_i=e_i(B)$ and $H_i=0$, so both limits vanish by force balance
and the centering of the profiles.

Put
\[
 J_{1,B}=\partial_{y_1}U_B,\qquad J_{2,B}=\partial_{y_2}U_B,\qquad
 J_{3,B}=y^\perp\cdot\nabla U_B .
\]
We apply \eqref{eq:stress-identity} to $U_B$ with the two coordinate
translations and the rotation. Passing to the limit gives
\[
 \mathsf C_B\mathbf c_B=0,\qquad
 (\mathsf C_B)_{kj}=\int_{\R^2}Z_j\cdot J_{k,B}\,dy .
\]
On the support of $\zeta$ we have $U_B=U+v_B$, so
\eqref{eq:correction-B} gives $\mathsf C_B\to\mathsf C$, the positive
definite matrix of Proposition~\ref{prop:weighted-linear}. Thus
$\mathsf C_B$ is invertible for small $h$ and $\mathbf c_B=0$.
If $u$ solves $\mathcal N_B(u)=0$ and $u\circ\Phi_B-A_B$ is small
in $X_\eta$, then $(u\circ\Phi_B-A_B,0)$ solves
\eqref{eq:perturbed-augmented}. Local uniqueness gives $u=U_B$.

In the fixed $x$ coordinates the linearization is
\[
 L_Bw=-\operatorname{div}(G\nabla w)+{\mathfrak j}D^2V_B(u_B)w
     ={\mathfrak j}[H_B(w\circ\Phi_B^{-1})]\circ\Phi_B .
\]
For fixed $\eta$ we differentiate \eqref{eq:perturbed-augmented}
in $(v,\mathbf c)$ at $(B,v_B,0)$. By continuity and
Proposition~\ref{prop:weighted-linear}, the derivative
\[
 (w,\mathbf c)\longmapsto L_Bw-\sum_j c_jZ_j
\]
remains an isomorphism from $X_\eta\times\R^3$ onto $Y_\eta$ with
uniformly bounded inverse. Hence $L_B(X_\eta)$ is closed and has
codimension three.

Let $\phi$ belong to the space on the left of \eqref{eq:kernel-B}
and put $\psi=\phi\circ\Phi_B$. Since $dy={\mathfrak j}\,dx$ and ${\mathfrak j}\ge1/2$,
$e^{-\eta\rho}\psi\in L^2$. For $w\in C_c^\infty$,
\[
 \int_{\R^2}L_Bw\cdot\psi\,dx
 =\int_{\R^2}H_B(w\circ\Phi_B^{-1})\cdot\phi\,dy=0 .
\]
By density the identity holds for all $w\in X_\eta$. The functional
$g\mapsto\int_{\R^2}g\cdot\psi\,dx$ therefore annihilates $L_B(X_\eta)$. Since
this functional determines $\psi$ and hence $\phi$, the space on the left of
\eqref{eq:kernel-B} embeds into the three-dimensional annihilator of
$L_B(X_\eta)$ in $Y_\eta^*$.

Translation and rotation invariance give $H_BJ_{k,B}=0$. These
three fields grow at most linearly and are independent since
$\mathsf C_B$ is invertible. This proves \eqref{eq:kernel-B}.

The map $\Phi_B$ preserves the distance to the origin, so for
$0<\mu\le c_\rho\eta$ we have
\[
 e^{-\eta\rho_B(y)}\le e^{-c_\rho\eta\langle y\rangle}
 \le e^{-\mu\langle y\rangle}.
\]
All three fields satisfy the condition with weight
$e^{-\mu\langle y\rangle}$. Hence this weight gives the same kernel.
In particular every Jacobi field of growth $O(e^{\varepsilon|y|})$
belongs to this kernel for $0<\varepsilon<c_\rho\eta$, uniformly in $B$.
For fixed $t$ the end estimate gives
\[
 J_{3,B}(se_i(B)+tn_i(B))=sQ_{i,B}'(t)+o(1)
 \qquad(s\to\infty).
\]
Thus a field in \eqref{eq:kernel-B} is bounded exactly when its
rotation coefficient is zero.
\end{proof}

\subsection{Limits on expanding disks}

By Lemma~\ref{lem:least-B}, nondegeneracy of the wells and radial growth
at infinity, $V_B$ satisfies \cite[(1.2)--(1.7)]{SandierSternberg2024}.
The blow-down argument for Theorem~\ref{thm:main} applies
through the one- and two-phase cases, with Lemma~\ref{lem:least-B}
identifying the minimizing profiles in \eqref{eq:perturbed-classification}
by \cite[Theorem~1.3]{SandierSternberg2024}. Conversely, the wells
minimize, and comparison on lines parallel to $\nu$ gives minimality of
each planar profile since the remaining kinetic energy is nonnegative.

By \cite[Theorem~1.1]{SandierSternberg2024} a three-phase minimizer exists,
since the family of triods in their (1.15) is compact in $L^1_{\rm loc}$.

Let $B_m\to0$ in $\mathcal M$ and let $u_m$ be arbitrary three-phase minimizers
for $V_m$ in the notation of Lemma~\ref{lem:least-B}. To rule out a sequence of
counterexamples, it suffices to identify $u_m$ with $U_{B_m}$ up to a
rigid motion for all large $m$ along a subsequence. We use $y$ for the
physical point and $x$ for the variable after rescaling.

In $B_R(y)$ we compare $u_m$ with a well joined to $u_m$ in the
outer unit annulus. The uniform bounds at the beginning of
Section~\ref{sec:construction} give
\begin{equation}\label{eq:linear-growth-B}
 \int_{B_R(y)}\left(\tfrac12|Du_m|^2+V_m(u_m)\right)\le CR
 \qquad (R\ge1,\ y\in\R^2).
\end{equation}
Every sequence of translates of $u_m$ has a subsequence converging
in $C^2_{\rm loc}$ to a minimizer for $W$. Indeed, the minimizing inequality passes to the limit for smooth compactly
supported variations. Density and the embedding $H^1\hookrightarrow L^6$
on bounded disks then give minimality under compactly supported
$H^1$ variations. Theorem~\ref{thm:main} applies to each limit.

For a partition $v$ of locally finite perimeter taking the values
$a_j$, put $D_j=\{v=a_j\}$ and define
\[
 \mathcal P(v;\Omega)=\sum_{j<k}\tau_{jk}
 \mathcal H^1(\Omega\cap\partial^*D_j\cap\partial^*D_k),
 \qquad \tau_{jk}=|b_j-b_k|.
\]
We identify partitions which agree almost everywhere. Minimality for
$\mathcal P$ refers to compactly supported changes with no volume
constraint.

For $y_m\in\R^2$ and $R_m\to\infty$ put $\epsilon_m=1/R_m$ and
\[
 v_m(x)=u_m(y_m+R_m x),\qquad z_m=\Theta_m^{-1}\circ v_m,\qquad
 e_\epsilon(z)=\tfrac{\epsilon}2|Dz|^2+\epsilon^{-1}W(z).
\]
Denote the rescaled energy measure by
\[
 d\nu_m=\left(\tfrac{\epsilon_m}2|Dv_m|^2+
             \epsilon_m^{-1}V_m(v_m)\right)dx.
\]

\begin{lemma}\label{lem:expanding}
Let $y_m\in\R^2$ and $R_m\to\infty$. The maps and energy measures
defined above converge along a common subsequence,
\[
 \begin{aligned}
 v_m,\ z_m&\longrightarrow v &&\text{in }L^1_{\rm loc},\\
 \nu_m,\ e_{\epsilon_m}(z_m)\,dx&\rightharpoonup
 \mathcal P(v;\cdot) &&\text{locally as measures}.
 \end{aligned}
\]
The partition $v$ minimizes $\mathcal P$. It is constant, consists
of two half-planes, or is a rigid motion of $u_*$. All three
opening angles in the last case lie in $(0,\pi)$.
\end{lemma}

\begin{proof}
Set $I_\epsilon(z;\Omega)=\int_\Omega e_\epsilon(z)$.
For any disk $D$ the measure $\nu_m(D)$ equals the energy of $u_m$
in $y_m+R_mD$ divided by $R_m$. Thus \eqref{eq:linear-growth-B}
and \eqref{eq:move-wells} bound both measures locally. If $w=z_m$
outside a compact subset of $\Omega$, we compare $v_m$ with
$\Theta_m\circ w$ and use \eqref{eq:move-wells} to obtain
\[
 I_{\epsilon_m}(z_m;\Omega)
 \le\frac{1+Ch_m}{1-Ch_m} I_{\epsilon_m}(w;\Omega).
\]
The same estimate holds on a disk when $w$ and $z_m$ have the
same trace. Extending $w$ by $z_m$ outside the disk, we cancel the common exterior energy
for $V_m$ before applying \eqref{eq:move-wells}. No bound on $h_mR_m$ is needed.

Take smooth cutoffs $\chi_j$, $0\le\chi_j\le1$, equal to one near
$a_j$ and supported in disjoint small balls about the wells. Since
$D\chi_j$ vanishes near all wells and the energies are locally
bounded, on every bounded set $\Omega$ we have
\[
 |D(\chi_j\circ z_m)|\le C e_{\epsilon_m}(z_m),\qquad
 \int_\Omega W(z_m)=O(\epsilon_m).
\]
The uniform bound on $z_m$ and compactness in $BV$ on disks give
local $L^1$ convergence to a partition along a subsequence. Since
$v_m-z_m\to0$ uniformly, both maps have the same limit $v$.
With the Frobenius norm on matrices we have
\[
 |D(F\circ z_m)|=|f(z_m)|\,|Dz_m|\le e_{\epsilon_m}(z_m),\qquad
 |D(F\circ v)|(\Omega)=\mathcal P(v;\Omega).
\]
The second identity expresses the total variation of $F\circ v$.
Lower semicontinuity gives the lower bound for the energy.

For the upper bound let $B_r$ have arbitrary center and let
$\widetilde v$ agree with $v$ outside a compact subset of $B_r$.
Fix $\delta>0$. On $B_{r+\delta}$ we take a recovery sequence $w_m$
for $\widetilde v$ and the fixed potential $W$ with no prescribed
boundary values, as in \cite[Theorem~2.2(ii)]{Gazoulis2025Gamma}.
Indeed, $W$ is smooth with finitely many zeros, increases radially
outside a large ball and has at least quadratic growth there.
The coefficients of the limiting energy are $\tau_{jk}$ by
Lemma~\ref{lem:connections} and the length comparison in
Section~\ref{sec:construction}. Radial projection onto a sufficiently
large closed ball bounds $w_m$ uniformly without increasing its energy.

We divide $A=B_{r+\delta}\setminus B_r$ into annuli of widths
between $\epsilon_m$ and $2\epsilon_m$. Averaging gives an annulus
$A_m$ on which
\begin{align*}
 &\int_{A_m}\left(e_{\epsilon_m}(z_m)+e_{\epsilon_m}(w_m)
                   +\epsilon_m^{-1}|z_m-w_m|^2\right)\\
 &\hspace{12mm}\le
 \frac C\delta\left(\epsilon_m+\int_A|z_m-w_m|^2\right)=o(1)
\end{align*}
since both sequences are bounded and converge to $v$ in $L^1(A)$.
We set $w=w_m$ inside the inner circle of $A_m$ and take
$w=(1-\lambda)w_m+\lambda z_m$ on $A_m$, where $\lambda$ increases linearly
with the radius from zero to one. Since
$|\nabla\lambda|\le\epsilon_m^{-1}$ and $f$ is Lipschitz on a fixed
ball containing both ranges,
\[
 I_{\epsilon_m}(w;A_m)
 \le C\int_{A_m}\left(e_{\epsilon_m}(w_m)+e_{\epsilon_m}(z_m)
        +\epsilon_m^{-1}|z_m-w_m|^2\right)=o(1).
\]
The traces of $w$ and $z_m$ agree on the outer circle of $A_m$.
Comparison on the disk bounded by this circle yields
\[
 \mathcal P(v;B_r)\le\liminf_m I_{\epsilon_m}(z_m;B_r)
 \le\limsup_m I_{\epsilon_m}(z_m;B_r)
 \le\mathcal P(\widetilde v;B_{r+\delta}).
\]
At radii with $\mathcal P(v;\partial B_r)=0$ we let
$\delta\downarrow0$. This proves minimality. Taking $\widetilde v=v$
gives energy convergence on these disks. For any weak limit of
$e_{\epsilon_m}(z_m)\,dx$ we use all centers and all radii of
continuity for both measures to identify the limit with
$\mathcal P(v;\cdot)$. By \eqref{eq:move-wells} the two energy
measures differ by $O(h_m)$ locally in total variation.

For three nonempty phases the classification is due to
Alikakos \cite[Section~5, Theorem~2 in arXiv:1302.7261v2]{Alikakos2013Structure}.
We give the argument for arbitrary vertices and possibly absent
phases. Suppose at least two phases have positive measure.
Set $\mu=\mathcal P(v;\cdot)$ and $\Sigma=\sum_i\sigma_i$.
For distinct $i,j,k$,
\[
 c_i=\tfrac12(\tau_{ij}+\tau_{ik}-\tau_{jk})>0,\qquad
 c_i+c_j=\tau_{ij},\qquad
 \mu=\sum_i c_i|D\mathbf 1_{D_i}|.
\]
By slicing we can exhaust the plane by disks whose boundary circles
have zero $\mu$-measure and on which the two traces agree and have
finitely many jumps \cite[Lemma~2.1]{Novack2025}. We extend each
competitor with the same trace by $v$ outside the disk. This adds
no perimeter on the circle. We compare in a larger disk and rescale
the original disk to the unit disk. The resulting partition minimizes
the perimeter with fixed trace and no volume constraint. In
\cite[(2.5)]{Novack2025} the exterior chamber and the circle
contribute a constant depending only on the trace and the weights.

By \cite[Theorem~1.6 and Section~6]{Novack2025} with $\delta=0$
and $N=3$, the support of $\mu$ consists locally of finitely many
straight segments meeting only at triple junctions. For two phases
we may compare with two-phase competitors and use the case $N=2$
with all weights one, since this only rescales the interior cost.
At a triple junction we vary the vertex and keep the three endpoints
fixed on a small circle. The outgoing unit vectors $e_i'$ separating
phases $i$ and $i+1$ satisfy
\[
 \sum_i\sigma_i e_i'=0,\qquad
 e_i'\cdot e_j'=\frac{\sigma_k^2-\sigma_i^2-\sigma_j^2}
 {2\sigma_i\sigma_j}=e_i\cdot e_j
 \quad(i,j,k\ \text{distinct}).
\]
Thus the three labeled sectors agree locally with those of $u_*$
up to a rigid motion, and all angles lie in $(0,\pi)$.

If there are no junctions, the interfaces are disjoint complete
lines. Suppose two consecutive lines are a distance $d$ apart, with
successive phases $i,j,k$ across them. We replace a rectangle of
length $L$ and width $d$ in the intervening strip by phase $i$.
For large $L$ the change in perimeter is
\[
 2d\tau_{ij}-L(\tau_{ij}+\tau_{jk}-\tau_{ik})<0,
\]
also when $i=k$ with $\tau_{ii}=0$. Hence there is at most one line.

Suppose now that $z$ is a triple junction. Put $D(r)=\mu(B_r(z))/r$,
so $D(r)=\Sigma$ for small $r$. With $T$ the tangent line, we have
\begin{equation}\label{eq:ratio-perimeter}
 D(R)-D(r)=\int_{B_R(z)\setminus B_r(z)}
 \frac{|P_{T^\perp}(x-z)|^2}{|x-z|^3}\,d\mu(x)
 \qquad (0<r<R).
\end{equation}
Indeed, we integrate the tangential divergence of
$(x-z)(1/\max\{r,|x-z|\}-1/R)_+$ along the weighted segments.
The balance at each vertex cancels the boundary terms.
By \eqref{eq:linear-growth-B} and the measure convergence,
$\mu(B_r(z))\le Cr$. Thus $D(r)$ is nondecreasing and has a finite
limit $D_\infty$ at infinity.

Since circles have zero $\mu$-measure, we can choose $m_k$ increasing
so that
\[
 \max_{1\le n\le k}\left|\frac nk\nu_{m_k}(B_{k/n}(z))-D(k/n)\right|<k^{-1}.
\]
Applying the compactness argument with centers $y_{m_k}+R_{m_k}z$
and radii $kR_{m_k}$, we obtain a limit measure $\mu_\infty$ with the same
local segment structure. For every fixed positive integer $n$,
\[
 n\mu_\infty(B_{1/n})=\lim_{k\to\infty}\frac nk
 \nu_{m_k}(B_{k/n}(z))=D_\infty .
\]
For large $n$ the left side is $0$, $2\tau_{ij}$ or $\Sigma$.
Since $2\tau_{ij}<\Sigma\le D_\infty$, we have $D_\infty=\Sigma$.
Thus $D$ is constant and the integral in \eqref{eq:ratio-perimeter}
vanishes on every annulus. Every segment lies on a line through $z$.
No other point can be a junction, so the three
rays from $z$ extend to infinity and there is no further interface.
\end{proof}

To locate the junction we choose the cutoffs $\chi_j$ in the proof
of Lemma~\ref{lem:expanding} so that the support of $\chi_j$ avoids
the closed connection arc between the other two wells. The map $F$
takes this arc to the side opposite $b_j$. Set
\[
 P_{j,m}(y,s)=\frac1{|B_s|}\int_{B_s(y)}\chi_j(u_m),\qquad
 \lambda_{3,m}=\min_j P_{j,m},\qquad \lambda_{2,m}=1-\max_j P_{j,m}.
\]
These quantities are continuous in $s$. At expanding scales the
averages converge along the subsequence in Lemma~\ref{lem:expanding}
to the corresponding area fractions in the unit disk. Let
$\lambda=\min_j|S_j\cap B_1|/\pi$.

We claim that after rigid motions and passage to a subsequence,
\begin{equation}\label{eq:core-limit}
 u_m\longrightarrow U\qquad\text{in } C^2_{\rm loc}(\R^2).
\end{equation}
To locate a disk on which all three averages are at least
$\lambda/2$, we set
\[
 s_m=\inf\{s\ge1:\ \lambda_{3,m}(y,s)\ge\lambda/2
                         \text{ for some }y\in\R^2\}.
\]
For each large $m$ this set is nonempty. Indeed, along a three-phase
blow-down of $u_m$ the averages at the origin tend to the sector
fractions since $\chi_j(a_{j,m})=1$. By Lemma~\ref{lem:least-B}
and Young's law, $\sigma_i(B_m)\to\sigma_i$ implies that the
smallest of these fractions tends to $\lambda$ as $m\to\infty$.

We choose $y_m,r_m$ with $s_m\le r_m<2s_m$ and
$\lambda_{3,m}(y_m,r_m)\ge\lambda/2$. Suppose $s_m\to\infty$ along
a subsequence. By Lemma~\ref{lem:expanding}, after passing to a
further subsequence, $u_m(y_m+r_m\,\cdot)$ converges to a partition
in which all three phases meet $B_1$ in positive measure. The limit
is a triod with some vertex $z$. In $B_{1/4}(z)$ we obtain
\[
 \lambda_{3,m}(y_m+r_m z,r_m/4)\longrightarrow\lambda .
\]
For large $m$ this yields $s_m\le r_m/4<s_m$, a contradiction.

We can therefore pass to a subsequence with $r_m\to r_*\in[1,\infty)$
and $u_m(y_m+\cdot)\to u$ in $C^2_{\rm loc}$, where $u$ minimizes
the energy for $W$. Since $u_m(y_m+r_m x)\to u(r_*x)$
uniformly on $B_1$, the three averages of $\chi_j(u)$ over
$B_{r_*}$ are positive. By the choice of the supports
this excludes both a well and any one-dimensional connection.
Theorem~\ref{thm:main} now gives \eqref{eq:core-limit} after a
fixed rigid motion.

A centered triod has vertex zero and a centered line passes through
zero. Write $1\ll L_m\ll R_m$ when $L_m\to\infty$ and $L_m/R_m\to0$.
Fix $\delta>0$ sufficiently small. We call $p$ a transition point of
$u_m$ if $\min_j|u_m(p)-a_{j,m}|\ge\delta$.

\begin{lemma}\label{lem:phase-scale}
Every $L^1_{\rm loc}$ limit of $u_m(R_m\,\cdot)$ with $R_m\to\infty$
is a centered triod.

Let $v$ be a limit in Lemma~\ref{lem:expanding} for arbitrary centers
$y_m$. Suppose $v=a_j$ on an open set $G$. Each compact set
$K\subset G$ admits constants $C,c>0$ such that, along the same
subsequence,
\begin{equation}\label{eq:inside-phase}
 \sup_{x\in K}
 \big(|u_m-a_{j,m}|+|Du_m|+|D^2u_m|\big)(y_m+R_m x)
 \le C e^{-cR_m}.
\end{equation}
Let $p_m$ be transition points with $r_m=|p_m|\to\infty$.
Every local limit of $u_m(p_m+\cdot)$ is one-dimensional.
Every $L^1_{\rm loc}$ limit of $u_m(p_m+L_m\,\cdot)$ is a centered
line partition if $1\ll L_m\ll r_m$.
\end{lemma}

\begin{proof}
Suppose $s_m\to\infty$ and $u_m(y_m+s_m\,\cdot)$ converges to a
centered triod or a centered line partition. To control the phase
fractions on larger disks we take $(\lambda_m,c)=(\lambda_{2,m},1/2)$
in either case and also $(\lambda_m,c)=(\lambda_{3,m},\lambda)$ for
a triod. We claim that
\[
 \lambda_m(y_m,t)>c/2\qquad(t\ge s_m)
\]
for all large $m$. Otherwise we pass to a subsequence and let
$\ell_m$ be the first scale of equality. Homogeneity of the initial
limit and $\liminf_m\lambda_m(y_m,s_m)\ge c$ give
\[
 \frac{\ell_m}{s_m}\longrightarrow\infty,\qquad
 \lambda_m(y_m,\theta\ell_m)>c/2
 \quad\text{for each fixed }0<\theta<1\text{ and all large }m.
\]
In the limit at scale $\ell_m$ every disk about zero meets all
three phases for $\lambda_{3,m}$ and at least two for $\lambda_{2,m}$.
In the first case Lemma~\ref{lem:expanding} puts the vertex at zero,
so the smallest area fraction is $\lambda$. In the second case zero
lies on the interface. Each phase is convex and lies in a half-plane
bounded by a line through zero, so its fraction is at most $1/2$.
Both cases contradict equality at $\ell_m$.

If $t_m/s_m\to\infty$, we apply the bound at $\theta t_m$ to obtain
the same conclusions about the vertex or the interface at scale $t_m$.
For bounded ratios $t_m/s_m\ge1$ they follow by homogeneity.
Given $t_m\to\infty$, we use \eqref{eq:core-limit} and the blow-down
of $U$ to choose $1\ll s_m\ll t_m$ by a diagonal argument so that
$u_m(s_m\,\cdot)\to u_*$. The bound for $\lambda_{3,m}$ proves the
first assertion. The same argument applies at any centers where
the local limit is a rigid motion of $U$.

At transition points every local limit is nonconstant. By
Theorem~\ref{thm:main} the same diagonal choice along a subsequence
gives a centered line or triod at scale $s_m$. Suppose
$(p_m-y_m)/t_m\to x_0$ for transition points $p_m$ and
$u_m(y_m+t_m\,\cdot)\to v$. Then
$u_m(p_m+t_m\,\cdot)\to v(x_0+\cdot)$, so the bound for
$\lambda_{2,m}$ puts $x_0$ on the interface of $v$.

This excludes transition points in compact subsets of each open
phase for every fixed small $\delta$. In a small disk inside this
phase, $L^1$ convergence gives a point near the corresponding well.
A segment joining it to a point near a different well would contain
a transition point. Thus the maps converge locally uniformly to the
corresponding wells in the open phases.

By uniform strict convexity near $a_{j,m}$,
$w=|u_m-a_{j,m}|^2$ satisfies $\Delta w\ge cw$ there. If the image
of $B_L(y_0)$ lies in this neighborhood, comparison in the square
$|y_\alpha|\le L/2$ gives
\[
 w(y_0+y)\le C\sum_{\alpha=1}^2
 \frac{\cosh(\sqrt c\,y_\alpha)}{\cosh(\sqrt c\,L/2)},\qquad
 w(y_0)\le Ce^{-c'L}.
\]
For $x\in K$ we take $y_0=y_m+R_mx$ and $L$ proportional to $R_m$.
Interior estimates on unit balls now give \eqref{eq:inside-phase}.

Finally suppose $r_m=|p_m|\to\infty$. After passage to a subsequence
$p_m/r_m$ tends to a point on a ray of the centered limiting triod.
Thus the limit about $p_m$ at scale $r_m$ has vertex at distance
one from zero. A local triple junction would give a centered triod
at that scale by the first part of the proof. The local limit must
therefore be one-dimensional.

At every intermediate scale $L_m$ the limiting interface contains
zero. Suppose the limit were a translated triod $v$. For each fixed
positive integer $K$ we have
$u_m(p_m+KL_m\,\cdot)\to v(K\,\cdot)$ in $L^1_{\rm loc}$.
Since $L_m/r_m\to0$, a diagonal choice gives
\[
 K_m\to\infty,\quad K_mL_m=o(r_m),\quad
 u_m(p_m+K_mL_m\,\cdot)\longrightarrow
 \lim_{K\to\infty}v(K\,\cdot)\quad\text{in }L^1_{\rm loc}.
\]
The right-hand side is a centered triod. The bound for
$\lambda_{3,m}$ would then put the vertex at zero at scale $r_m$,
again a contradiction.
\end{proof}
\Needspace{14\baselineskip}
\subsection{Directions and profiles at infinity}\label{sec:uniform-ends}

The preceding argument locates the vertex at the origin but leaves the
orientation of the limiting triod undetermined. To recover the oriented
normals we use the stress tensor $\mathcal T_m$ of $u_m$ for $V_m$ as in
\eqref{eq:stress-identity}. Let $\mathcal R$ be the counterclockwise
quarter turn, $\mathcal R x=x^\perp$. Since the rows of
$\mathcal T_m$ are divergence free, the rows of
$\mathcal T_m\mathcal R$ are curl free. We choose
$\Psi_m:\R^2\to\R^2$ such that
\begin{equation}\label{eq:stress-primitive}
 D\Psi_m=\mathcal T_m\mathcal R,\qquad \Psi_m(0)=0 .
\end{equation}
This is the planar stress potential of
Smyrnelis \cite[Section~4, (34)--(35) in arXiv:1401.4847v4]{Smyrnelis2015Gradient}
in vector form. The scalar potential $S$ there satisfies
$D^2S=2\mathcal R\mathcal T_m\mathcal R$, so
$\Psi_m=-\mathcal R\nabla S/2$ up to a constant.

For $U$, equation \eqref{eq:first-order} gives
\[
 A:=D(F\circ U)=(DU)^TDU+(\det DU)I,\qquad
 \operatorname{tr}A=2W(U).
\]
Thus $\mathcal T_U\mathcal R=(A-(\operatorname{tr}A)I)\mathcal R
=-\mathcal R A$. By \eqref{eq:core-limit} we have locally
\[
 \Psi_m\longrightarrow\Psi_U=-\mathcal R\big(F(U)-F(U(0))\big).
\]

Consider a closed rectangle $D$ about a regular edge in the limit of
Lemma~\ref{lem:expanding}, disjoint from the vertex and all
other edges. Let $N$ be the unit normal pointing from phase $i$ to phase
$i+1$ and put $E=-\mathcal R N$. In this rectangle,
\begin{equation}\label{eq:stress-limit}
 R_m\mathcal T_m(y_m+R_m x)\,dx
 \ \rightharpoonup\
 -\sigma_i E\otimes E\,\mathcal H^1\!\lfloor_{\rm edge}.
\end{equation}
Indeed, set $\epsilon=\epsilon_m$ and $z=z_m$. By \eqref{eq:move-wells}
we can replace the scaled stress by
$\epsilon(Dz)^TDz-e_\epsilon(z)I$ with an error in total variation
on $D$ of at most $Ch_m I_{\epsilon_m}(z_m;D)$. We use the normal
$n_i$ determined by the critical values in the identity
\[
 e_\epsilon(z)-n_i\cdot\partial_N F(z)
 =\tfrac{\epsilon}2|\partial_E z|^2+
 \tfrac12\left|\sqrt\epsilon\,\partial_N z
       -\epsilon^{-1/2}n_i\overline{f(z)}\right|^2 .
\]
Both terms on the left have the same measure limit by
Lemma~\ref{lem:expanding} and $n_i\cdot(b_{i+1}-b_i)=\sigma_i$.
Hence the two nonnegative terms on the right tend to zero locally
in $L^1$. Cauchy--Schwarz gives
\[
 \epsilon\,\partial_Ez\cdot\partial_Nz\longrightarrow0,\qquad
 \epsilon|\partial_Nz|^2-e_\epsilon(z)\longrightarrow0
 \quad\text{in }L^1_{\rm loc},
\]
which proves \eqref{eq:stress-limit}.

Write $x=x_*+\xi E+tN$ with $x_*$ on the edge. Let
$I\times(t_-,t_+)$ be the interior of the rectangle in these
coordinates, $t_-<0<t_+$, and put $\psi_m(\xi,t)=\Psi_m(y_m+R_m x)$.
Take $\varphi\in C_c^\infty(I)$ with $\int_I\varphi=1$. Since the
sides $t=t_\pm$ have zero limiting energy measure, we can integrate
$\partial_t\psi_m=-R_m\mathcal T_m(y_m+R_m x)E$ and use
\eqref{eq:stress-limit} to obtain
\[
 \begin{aligned}
 &\int_I\varphi(\xi)\big[\psi_m(\xi,t_+)-\psi_m(\xi,t_-)\big]\,d\xi\\
 &\qquad=-\int_D\varphi(\xi) R_m\mathcal T_m(y_m+R_m x)E\,dx
 \longrightarrow\sigma_i E .
 \end{aligned}
\]
On each side the oscillation of $\psi_m$ is $O(R_me^{-cR_m})$
by \eqref{eq:inside-phase}. Thus for $x_-,x_+$ on the respective
sides we have
\begin{equation}\label{eq:ordered-jump}
 \Psi_m(y_m+R_m x_+)-\Psi_m(y_m+R_m x_-)
 \longrightarrow -\sigma_i\mathcal R N .
\end{equation}
By \eqref{eq:inside-phase} we may move either point along any fixed
path of finite length inside its open phase.

\Needspace{12\baselineskip}
\begin{lemma}\label{lem:all-directions}
We use the coordinates of \eqref{eq:core-limit}. The rescaled maps
satisfy
\begin{equation}\label{eq:joint-cone}
 u_m(R_m\,\cdot)\longrightarrow u_*\quad\text{in }L^1_{\rm loc}
 \qquad\text{for every }R_m\to\infty.
\end{equation}
Let $p_m$ be transition points with $r_m=|p_m|\to\infty$ and
$p_m/r_m\to e_i$. The rescalings about $p_m$ satisfy
\[
 u_m(p_m+L_m x)\longrightarrow
 a_i\mathbf 1_{\{x\cdot n_i<0\}}+a_{i+1}\mathbf 1_{\{x\cdot n_i>0\}}
 \quad\text{in }L^1_{\rm loc}
\]
for every sequence $L_m$ with $1\ll L_m\ll r_m$.
The translates have a subsequence along which
\begin{equation}\label{eq:remote-profile}
 u_m(p_m+x)\longrightarrow Q_i(x\cdot n_i-b)
 \quad\text{in }C^2_{\rm loc},\qquad |b|\le C_\delta .
\end{equation}
\end{lemma}

\begin{proof}
Consider either the orthogonal images of $u_*$ or the labeled
centered line partitions, restricted to $B_4$. Put
$v_{m,s}=u_m(y_m+s\,\cdot)$, where $L_m\le s\le H_m$ and $L_m\to\infty$.
Suppose that for every $s_m\in[L_m,H_m]$ all subsequential limits of
$v_{m,s_m}$ in $L^1(B_4)$ belong to the chosen family. If $v_{m,L_m}$
or $v_{m,H_m}$ converges to $w$ in $L^1(B_4)$, we claim that
\begin{equation}\label{eq:fixed-directions}
 \sup_{L_m\le s\le H_m}\|v_{m,s}-w\|_{L^1(B_4)}\longrightarrow0 .
\end{equation}

For each phase $j$ of $w$ choose a unit vector $\omega_j$ in its
interior. By compactness we can fix $\kappa,\epsilon_0>0$ so that
every partition in the family within $\epsilon_0$ of $w$ in $L^1(B_4)$
equals $a_j$ on $B_{2\kappa}(\omega_j)$ for all such $j$.

Suppose \eqref{eq:fixed-directions} fails. Along a subsequence we
fix $0<\epsilon<\epsilon_0$ below the supremum in
\eqref{eq:fixed-directions}. Write $s_m^*$ for the end of the
interval at which $v_{m,s_m^*}\to w$. Starting at $s_m^*$ we take
the first scale $\ell_m$ at which the distance equals $\epsilon$.
Continuity gives such a scale. By Lemma~\ref{lem:expanding} we can
pass to a further subsequence with $v_{m,\ell_m}\to w'$ and
$\|w'-w\|_{L^1(B_4)}=\epsilon$.

For all large $m$ and every $s$ between $s_m^*$ and $\ell_m$,
$u_m$ maps $B_{\kappa s}(y_m+s\omega_j)$ into a fixed small
neighborhood of $a_{j,m}$. Otherwise we could pass to a limit at a
sequence of exceptional scales and contradict \eqref{eq:inside-phase}
on $\overline B_\kappa(\omega_j)$. The comparison in
Lemma~\ref{lem:phase-scale} and interior estimates give
$|D\Psi_m(y_m+s\omega_j)|\le Ce^{-cs}$ throughout this interval.
Integrating along each of the chosen directions, we obtain
\[
 |\Psi_m(y_m+\ell_m\omega_j)-\Psi_m(y_m+s_m^*\omega_j)|
 \le C\int_{L_m}^\infty e^{-cs}\,ds=o(1).
\]
We apply Lemma~\ref{lem:expanding} at $s_m^*$ and $\ell_m$ along
a common subsequence. For each adjacent pair of phases $i,i+1$,
\eqref{eq:ordered-jump} with $x_-=\omega_i$ and $x_+=\omega_{i+1}$
now gives the same oriented normal $N_i$ for $w$ and $w'$.
These normals determine the labeled half-planes. They also determine
the centered triod since its $j$th open sector is given by
$N_{j-1}\cdot x>0$ and $N_j\cdot x<0$. Thus $w'=w$, a contradiction.

Given $H_m\to\infty$, we use \eqref{eq:core-limit} and the blow-down
of $U$ to choose $1\ll L_m\ll H_m$ by a diagonal argument so that
$u_m(L_m\,\cdot)\to u_*$. With $y_m=0$,
Lemma~\ref{lem:phase-scale} and \eqref{eq:fixed-directions} give
the same limit at $H_m$. We apply this argument to each fixed
positive multiple of $H_m$ to obtain \eqref{eq:joint-cone}.

For the transition points $p_m$ choose $c_*>0$ so that
$\overline B_{4c_*}(e_i)$ misses the vertex and the other rays.
We take $y_m=p_m$, $H_m=c_*r_m$ and $1\ll L_m\ll r_m$.
Consider $s_m\in[L_m,H_m]$. If $s_m/r_m\to0$, every limit is a
centered line partition by Lemma~\ref{lem:phase-scale}.
If $s_m/r_m\to l>0$, then \eqref{eq:joint-cone} gives the limit
$u_*(e_i+l x)$, the stated line partition on $B_4$. We can therefore
apply \eqref{eq:fixed-directions} starting at $H_m$ to obtain the
same partition at $L_m$. Replacing $L_m$ by each fixed positive
multiple gives convergence in $L^1_{\rm loc}$.

Finally we pass to a subsequence on which $u_m(p_m+\cdot)$ converges
locally to a one-dimensional minimizer $q$. By a diagonal argument
we choose $1\ll L_m\ll r_m$ such that
\[
 \sup_{|x|\le4L_m}|u_m(p_m+x)-q(x)|\longrightarrow0.
\]
The blow-down of $q$ is the same oriented line. Theorem~\ref{thm:main}
gives \eqref{eq:remote-profile}, and
$\min_j|Q_i(-b)-a_j|\ge\delta$ bounds $|b|$.
\end{proof}

All limits as $m,s\to\infty$ below are joint. For any given tolerance
the estimates hold for $m\ge m_0$ and $s\ge S$ with $S$ independent of $m$.
On each closed angular subsector of $S_j^\circ$, \eqref{eq:joint-cone}
and \eqref{eq:inside-phase} give
\begin{equation}\label{eq:sector-m}
 |u_m(y)-a_{j,m}|+|Du_m(y)|+|D^2u_m(y)|
 \le Ce^{-c|y|}\qquad (m\ge m_0,\ |y|\ge S).
\end{equation}
Indeed, if $u_m(y)$ failed to enter a fixed well neighborhood in a
slightly larger subsector, we could pass to a limit at scales
$|y|\to\infty$ and contradict \eqref{eq:inside-phase}. The ball
comparison in Lemma~\ref{lem:phase-scale} then gives the estimate
in the smaller subsector.

We integrate \eqref{eq:stress-primitive} radially along the bisector
of $S_j$ and denote the limit of $\Psi_m$ there by $k_{j,m}$.
We join the directions of any fixed closed subsector of $S_j^\circ$
to the bisector by circular arcs in a larger closed subsector.
For $r=|y|$ and $m$ sufficiently large, depending on the
subsector, \eqref{eq:sector-m} gives
\[
 |\Psi_m(y)-k_{j,m}|
 \le Cr e^{-cr}+C\int_r^\infty e^{-cs}\,ds\le Ce^{-c'r}.
\]
On the bisector we let $m\to\infty$ at fixed radius and then let
the radius tend to infinity. By \eqref{eq:phase-decay} and the
formula for $\Psi_U$ we obtain
\begin{equation}\label{eq:base-jump}
 k_{j,m}\longrightarrow k_j=-\mathcal R(b_j-F(U(0))),\qquad
 k_{i+1}-k_i=\sigma_i e_i .
\end{equation}
We define the directions of the ends by the differences of these
limits. Thus
\begin{equation}\label{eq:stress-directions}
 d_{i,m}=k_{i+1,m}-k_{i,m},\qquad
 E_{i,m}=\frac{d_{i,m}}{|d_{i,m}|}\to e_i,\qquad
 N_{i,m}=\mathcal R E_{i,m}\to n_i .
\end{equation}

\begin{proof}[Completion of the proof of Theorem~\ref{thm:perturbation}]
For suitable
shifts $H_{i,m}\to0$ and constants $\theta,S,c,C>0$ independent of large $m$,
we have for $s\ge S$ and $|t|\le\theta s$
\begin{equation}\label{eq:uniform-on-end}
 \sum_{k=0}^2\left|D_{s,t}^k\big\{
 u_m(sE_{i,m}+tN_{i,m})-Q_{i,B_m}(t-H_{i,m})\big\}\right|
 \le Ce^{-cs}.
\end{equation}
Fix $i$ and suppress $i,m$ in $E,N,d$. Extend $u_m(sE+tN)$ from
$|t|\le\theta_0s$ to $\widetilde u$ as in Section~\ref{sec:construction},
using $a_{i,m}$ for $t\le-2\theta_0s$ and $a_{i+1,m}$ for $t\ge2\theta_0s$.
For small fixed $\theta_0$ the enlarged cones are disjoint.
By \eqref{eq:sector-m} on the cutoff strips, \eqref{eq:spliced-equation}
holds for $(v,V)=(\widetilde u,V_m)$ with a common $S$ and uniform
constants for fixed $0<\alpha<1$. For a related extension see
\cite[(5.67)--(5.72)]{Geng2026HalfSpace}.

\Needspace{7\baselineskip}
For $|t|\le\theta_0s$ we have
$\partial_t\Psi_m(sE+tN)=-\mathcal T_m(sE+tN)E$. Since
\[
 \Psi_m(sE+\theta_0sN)-\Psi_m(sE-\theta_0sN)
 =k_{i+1,m}-k_{i,m}+O(e^{-cs})=d+O(e^{-cs}),
\]
we take the component along $N$ and add the exponentially small
contribution of the cutoff strips to obtain
\begin{equation}\label{eq:momentum-m}
 \mathcal M_m(s)=\int_\R\widetilde u_s\cdot\widetilde u_t\,dt
       =-N\cdot d+O(e^{-cs})=O(e^{-cs}).
\end{equation}
Our choice of $E$ gives $N\cdot d=0$. In the original coordinates
we would have the constant $-n_i\cdot d$. Its convergence to zero
as $m\to\infty$ gives no integrable bound in $s$.

The values $u_m(sE\pm\theta_0sN)$ lie near different wells. We choose
a transition point $p=sE+t_0N$ with $|t_0|\le\theta_0s$ on each
section. Equations \eqref{eq:joint-cone} and \eqref{eq:inside-phase}
give $t_0=o(s)$ as $m,s\to\infty$ for every such choice.
We claim that for some $T>0$ and $0<c_1<1/4$, whenever
$|t|\le2\theta_0s$ and $L=|t-t_0|\ge T$,
\begin{equation}\label{eq:transverse-ball}
 u_m(B_{c_1L}(sE+tN))\subset B_\delta(a_{j,m}),
 \qquad j=\begin{cases} i+1& t>t_0,\\ i& t<t_0.\end{cases}
\end{equation}
We take $\delta$ small enough for the well comparison above. Suppose
the claim fails for arbitrarily large $m,s,T$. We can then choose a
sequence with $m,s,L\to\infty$ and pass to a subsequence along which
$L/s$ converges.

If $L/s\to0$, the limit at scale $L$ about $p$ is the oriented line
of Lemma~\ref{lem:all-directions}. The rescaled closed ball lies
strictly in the appropriate half-plane. If $L/s\to l>0$, the ball
at scale $s$ about zero tends to a ball of radius $c_1l$ about
$e_i\pm l n_i$, where $l\le2\theta_0$. For small fixed $\theta_0$
this ball also lies strictly in the prescribed phase. Both cases
contradict \eqref{eq:inside-phase}.

Comparison on these balls gives exponential decay in $|t-t_0|$
of the difference from the corresponding well through order two.
The same bounds hold for $\widetilde u$ on the cutoff strips.
Set $q=Q_{i,B_m}$. Given any sequence $m,s\to\infty$, we take a
subsequence as in \eqref{eq:remote-profile} and use the shift $b$
in that formula. Since $t_0=o(s)$ and $(E,N)\to(e_i,n_i)$,
\[
 (\widetilde u,\widetilde u_t,\widetilde u_s)(s,t_0+z)
       -(q,q',0)(z-b)\longrightarrow0
\]
locally uniformly in $z$. At each end the two profiles approach the same
perturbed well. Since $|b|\le C_\delta$, the preceding estimates and
\eqref{eq:connection-tails-B} bound the difference by $Ce^{-c|z|}$.
With the shift $t_0+b$, dominated convergence gives
\begin{equation}\label{eq:orbit-distance}
 \inf_{b\in\R}\|\widetilde u(s,\cdot)-q(\cdot-b)\|_{H^1(\R)}
       +\|\widetilde u_s(s,\cdot)\|_2\longrightarrow0
 \qquad (m,s\to\infty).
\end{equation}

We verify the hypotheses of \eqref{eq:profile-limit} for $(\widetilde u,V_m,q)$.
By \eqref{eq:momentum-m} and \eqref{eq:orbit-distance} the momentum
and distance bounds hold for a common $S$ and all $m\ge m_0$.
The cutoff gives the required $H^1$ continuity and $C^2$ dependence
on $s$ in $L^2$ for $\widetilde u-q$. The local $C^\alpha$ bounds on
$\widetilde u$ and $C^3$ bounds on $V_m$ on fixed balls are uniform,
as are the tails and the gap on $(q')^\perp$ by
\eqref{eq:connection-tails-B} and the estimate following it.
For each $\epsilon>0$, $\|q(\cdot-\ell)-q\|_2$ is bounded away from
zero uniformly for $|\ell|\ge\epsilon$. On bounded intervals of shifts
this follows by compactness and absence of nonzero periods. For large
$|\ell|$ the two profiles approach distinct wells on an interval of
length tending to infinity. (For the related local bound on the squared $H^1$ distance to the
translation orbit in terms of the excess action, see
\cite[Lemma~4.5]{Schatzman2002Asymmetric}.) Thus $h(s)\to H_{i,m}$ with the uniform bound in \eqref{eq:profile-limit}.
The ensuing derivative estimates give
\eqref{eq:uniform-on-end} in a smaller cone after increasing $S$
and decreasing $c$ independently of $m$.

For fixed $s\ge S$ we set $t=0$ in \eqref{eq:uniform-on-end} and
use \eqref{eq:core-limit} to obtain
\[
 \limsup_{m\to\infty}|Q_{i,B_m}(-H_{i,m})-Q_i(0)|
 \le Ce^{-cs}+|U(se_i)-Q_i(0)|.
\]
Letting $s\to\infty$, we see that the shifts are bounded, since the profiles
converge uniformly to the wells at both ends and $Q_i(0)$ is not a well. Every limit $H'$ satisfies
$Q_i(-H')=Q_i(0)$, so injectivity of $Q_i$ gives $H_{i,m}\to0$.

Fix a large $m$. We integrate
$\partial_t\Psi_m=-\mathcal T_m E_{i,m}$ on $|t|\le\theta s$.
The endpoints lie in fixed interior subsectors. By equipartition
and \eqref{eq:uniform-on-end},
\[
 \begin{aligned}
 \mathcal T_m(sE_{i,m}+tN_{i,m})
 &=-|Q_{i,B_m}'(t-H_{i,m})|^2 E_{i,m}\otimes E_{i,m}+O(e^{-cs}),\\
 d_{i,m}
 &=E_{i,m}\lim_{s\to\infty}\int_{-\theta s}^{\theta s}
     |Q_{i,B_m}'(t-H_{i,m})|^2\,dt
 =\sigma_i(B_m)E_{i,m}.
 \end{aligned}
\]
Summing the differences in \eqref{eq:stress-directions} gives
$\sum_i\sigma_i(B_m)E_{i,m}=0$. Let $R_m^*$ be the rotation sending
$e_1$ to $E_{1,m}$. Since $R_m^*\to I$, uniqueness of the angles
near the original ones gives $R_m^*e_i(B_m)=E_{i,m}$ on all three
ends.

To remove the shifts we apply \eqref{eq:stress-identity} and
\eqref{eq:stress-rotation} using \eqref{eq:sector-m} and
\eqref{eq:uniform-on-end}. Since $u_m$ solves the equation, we obtain
\begin{equation}\label{eq:shift-balance}
 \sum_i\sigma_i(B_m)H_{i,m}=0 .
\end{equation}
For equal tensions in the quartic case see
\cite[Lemma~4.1 and Remark~4.1]{Geng2026Classification}.
Solve $b_m\cdot N_{i,m}=H_{i,m}$ for $i=1,2$. Since $N_{i,m}\to n_i$
and $n_1,n_2$ are independent, the solution is unique and
$|b_m|\le C\max_i|H_{i,m}|\to0$. Force balance and
\eqref{eq:shift-balance} give the third equation.

Set
\[
 \widehat u_m(y)=u_m(R_m^*y+b_m),\qquad
 w_m=(\widehat u_m-U_{B_m})\circ\Phi_{B_m}.
\]
For $y=se_i(B_m)+tn_i(B_m)$ we have
\[
 R_m^*y+b_m=(s+b_m\cdot E_{i,m})E_{i,m}+(t+H_{i,m})N_{i,m}.
\]
In slightly smaller cones, \eqref{eq:uniform-on-end} and
Section~\ref{sec:connections-B} therefore give the same leading
profile $Q_{i,B_m}(t)$ for $\widehat u_m$ and $U_{B_m}$. Outside
these cones both maps approach the same wells exponentially by
\eqref{eq:sector-m} and the phase estimates for $U_{B_m}$ since
$R_m^*\to I$ and $b_m\to0$. We use \eqref{eq:metric-B},
\eqref{eq:reference-map}, \eqref{eq:correction-B} and
\eqref{eq:core-limit} to obtain, for some $a_*>0$ independent of
large $m$,
\begin{equation}\label{eq:decay-corrections}
 \sum_{k=0}^2|D^k w_m(x)|\le Ce^{-a_*|x|},
 \qquad w_m\longrightarrow0\quad\text{in }C^2_{\rm loc}.
\end{equation}
Fix $0<\eta'<\min\{\eta,\delta_*,a_*/C_\rho\}$. The exponential bound gives $w_m\in X_{\eta'}$. Together with local
convergence it also gives $\|w_m\|_\infty\to0$.

We subtract the two equations \eqref{eq:pullback-B} for
$\widehat u_m$ and $U_{B_m}$ to obtain
\[
 Hw_m=\operatorname{div}((G_m-I)\nabla w_m)
       +\big(D^2W(U)-K_m\big)w_m,\qquad
 K_m={\mathfrak j}_m\int_0^1D^2V_m(u_{B_m}+\ell w_m)\,d\ell ,
\]
where $G_m,{\mathfrak j}_m$ correspond to $\Phi_{B_m}$. Since
$\|u_{B_m}-U\|_\infty\le Ch_m$ by \eqref{eq:reference-map} and
\eqref{eq:perturbation-small}, \eqref{eq:metric-B} yields
\[
 \|G_m-I\|_{W^{1,\infty}}+\|K_m-D^2W(U)\|_\infty
 \le C(h_m+\|w_m\|_\infty).
\]
Applying Proposition~\ref{prop:weighted-linear} to $(w_m,0)$ gives
\[
 \|w_m\|_{X_{\eta'}}\le C_{\eta'}\|Hw_m\|_{Y_{\eta'}}
 \le C'_{\eta'}(h_m+\|w_m\|_\infty)\|w_m\|_{X_{\eta'}} .
\]
The coefficient on the right tends to zero, so $w_m=0$ and
$\widehat u_m=U_{B_m}$ for all large $m$.

This excludes a sequence of counterexamples. Thus for every sufficiently small
$B\in\mathcal M$, all three-phase minimizers for $V_B$ are rigid motions
of $U_B$. Since such a minimizer exists and rigid motions preserve
minimality under compactly supported variations, $U_B$ and all its
rigid motions minimize the energy. In particular,
\[
 \int_{\R^2}\bigl(|\nabla\phi|^2+\phi\cdot D^2V_B(U_B)\phi\bigr)\,dy
 \ge 0 \qquad\bigl(\phi\in C_c^\infty(\R^2;\R^2)\bigr).
\]

As in the proof of Theorem~\ref{thm:main}, the number of phases distinguishes the
three cases in \eqref{eq:perturbed-classification}, and the labeled
rays fix $O$. Any period $p$ of $U_B$ induces a period $p\cdot n_i(B)$
of each $Q_{i,B}$ by passage to the limit along the end. The distinct
well limits force all these projections to vanish, hence $p=0$.
Thus $z$ is unique and a common labeled blow-down fixes the minimizer
up to translation.
\end{proof}

The map
\[
 B\in\mathcal M\longmapsto
 \big((a_j(B))_{j=1}^3,(\sigma_i(B))_{i=1}^3\big)
 \in(\R^2)^3\times\R^3
\]
is locally onto at zero. Indeed, every $b\in T_0\mathcal M$ has
the same value at all three wells. Differentiating the critical
point equations and using \eqref{eq:action-B}, we obtain
\[
 \dot a_j=-[D^2W(a_j)]^{-1}\nabla b(a_j),\qquad
 \dot\sigma_i=\int_\R\big(b(Q_i(t))-b(a_1)\big)\,dt .
\]
For each $j$ we take the two coordinate functions of $z-a_j$ cut
off near $a_j$. These six functions prescribe the well velocities.
By Lemma~\ref{lem:connections} we can also choose three nonnegative
smooth functions, each positive at an interior point of one
trajectory and supported away from the other two and the wells.
We take all nine supports in the interior of $K_0$. The last three
functions leave the wells fixed and give a positive diagonal matrix
for the tension derivatives. Thus in our local chart on $\mathcal M$
the derivative in these nine directions is invertible. The inverse
function theorem gives the assertion.

For any one of the last three functions $b$ take $B=\tau b$.
Exactly one tension has nonzero derivative at zero, so by force
balance $\dot\alpha_i\ne0$ for some $i$. For fixed small $\tau\ne0$
the two limits along the original ray differ,
\[
 \lim_{s\to\infty}U_{\tau b}(se_i)\in\{a_1,a_2,a_3\},\qquad
 \lim_{s\to\infty}U(se_i)=Q_i(0).
\]
This explains the change of coordinates in Proposition~\ref{prop:continuation}.

The profiles can also stay fixed while the junction varies.
Let $B=\tau B_0$ with $B_0\in\mathcal E$ and
$B_0=\nabla B_0=0$ on $\partial\mathcal O$. Write $W_\tau=W+\tau B_0$.
Taylor's formula at the wells and compact support give $|B_0|\le CW$.
For small $|\tau|$ the wells stay fixed and both $W$ and $W_\tau$ are positive in
$\mathcal O$. Each $Q_i$ solves the new centered equation. Local
uniqueness and the definitions give
\[
 Q_{i,B}=Q_i,\qquad \sigma_i(B)=\sigma_i,\qquad
 \Phi_B=\mathrm{Id},\qquad A_B=U,\qquad U_{\tau B_0}=U+v_{\tau B_0}.
\]
Differentiating $\nabla B_0(Q_i)=0$ along the connection gives
$D^2B_0(Q_i)Q_i'=0$, although $D^2B_0(Q_i)$ itself need not vanish.

Suppose $B_0$ is nonzero somewhere in $\mathcal O$
and $\tau\ne0$. If $W_\tau$ were half the squared modulus of a
holomorphic function there, $u=\log(W_\tau/W)$ would be harmonic.
It is bounded by the comparison $|B_0|\le CW$ and tends to zero
on the boundary except possibly at the wells. Fix
$D>\operatorname{diam}(\mathcal O)$ and $\epsilon>0$. We remove
small disks about the wells and apply the maximum principle to
obtain
\[
 \pm u(z)\le\epsilon\sum_{j=1}^3\log\frac{D}{|z-a_j|}
 \qquad(z\in\mathcal O)
\]
as the radii tend to zero. We let
$\epsilon\downarrow0$ and obtain $u=0$, a contradiction.

Since the coordinates and the reference map are fixed, we can
differentiate the equation at $\tau=0$ in the original variables.
With $\dot U_0=\left.\frac{d}{d\tau}U_{\tau B_0}\right|_{\tau=0}$
we obtain
\begin{equation}
 H\dot U_0=-\nabla B_0(U),\qquad \dot U_0\in X_\eta.
 \label{eq:first-variation}
\end{equation}
Choose $B_0\in C_c^\infty(\mathcal O;\R)$ with
$\nabla B_0(U(x_0))\ne0$ at some $x_0$. Then
\eqref{eq:first-variation} implies $\dot U_0\ne0$.

\Needspace{13\baselineskip}
\section{Jacobi fields of prescribed exponential growth}\label{sec:growth}

Fix a junction $U$ of Theorem~\ref{thm:main} or
Theorem~\ref{thm:perturbation}. We use the physical coordinates
and notation of Theorem~\ref{thm:critical}, with $m_*$ and $T_i$
defined by the wells and profiles of the fixed potential $V$.
All constants may depend on $V$.
By \eqref{eq:rigid-kernel-main} and \eqref{eq:bounded-kernel-main}
for $W$ and \eqref{eq:kernel-B} for $V_B$, we have
\[
 \mathcal K_0=\spn_\R\{U_{x_1},U_{x_2}\},\qquad
 \mathcal K_{\varepsilon_*}=\mathcal J
 \quad\text{for some }\varepsilon_*>0 .
\]

\subsection{Estimates on circles}\label{sec:circles}

Write $M(x)=D^2V(U(x))$ and $M_i(t)=D^2V(Q_i(t))$.
On the $i$th end we use coordinates $x=se_i+yn_i$.
By \eqref{eq:end-decay} we can choose disjoint cones
$s>S_0$, $|y|<2\theta s$ in which $|M(x)-M_i(y)|\le Ce^{-cs}$.
Outside the narrower cones $|y|<\theta s$, the distance to the rays
is at least $c_\theta r$ for large $r$. In the $k$th sector
\eqref{eq:phase-decay} then gives
\begin{equation}\label{eq:well-sector-rate}
 |M(x)-D^2V(a_k)|\le Ce^{-cr}.
\end{equation}
We choose a smooth angular partition $\sum_{i=0}^3\chi_i^2=1$.
For $1\le i\le3$, $\chi_i$ is supported in the directions of the
$i$th cone and equals one on the narrower cone. Thus
\eqref{eq:well-sector-rate} holds on $\operatorname{supp}\chi_0$ for large $r$.

The translation mode $q_i$ prevents a positive lower bound for $H$
outside any disk. To see this, take $\eta\in C_c^\infty((1,2))$
with $\|\eta\|_2=1$ and set $w_R=R^{-1/2}\eta(s/R)\chi_i q_i(y)$.
Since $T_iq_i=0$ and $q_i,q_i'$ are exponentially small where
$R<s<2R$ and $\nabla\chi_i\ne0$, we obtain
\[
 \|w_R\|_2\longrightarrow1,\qquad
 \ip{Hw_R}{w_R}=R^{-2}\|\eta'\|_2^2+O(e^{-cR}).
\]

The spectral subspace of $T_i$ below $m_*^2$ is finite-dimensional. Exponential convergence of the profiles
to the wells gives, for some $b_0>0$,
\[
 M_i(t)-m_*^2 I\ge -Ce^{-b_0|t|}I,\qquad |M_i'(t)|\le Ce^{-b_0|t|}.
\]
If $w\in H^1(\R;\R^2)$ and $w(R)=0$, then
\[
 \int_R^\infty Ce^{-b_0t}|w|^2\,dt
 \le\int_R^\infty Ce^{-b_0t}(t-R)\,dt\int_R^\infty|w'|^2\,dt
 =\frac{C e^{-b_0 R}}{b_0^2}\int_R^\infty|w'|^2\,dt .
\]
We take $R$ so large that $Ce^{-b_0 R}/b_0^2<1/2$ and use the
same estimate on $(-\infty,-R)$ when $w(-R)=0$. If $w$ vanishes
at the points of a finite partition of $[-R,R]$ of mesh $h$, then
$\int_{-R}^R|w|^2\le h^2\int_{-R}^R|w'|^2$. Taking $Ch^2\le1$,
we obtain a subspace of finite codimension on which the form of
$T_i-m_*^2$ is nonnegative. Since $T_i\ge0$ by
Lemma~\ref{lem:transverse-gap} and Section~\ref{sec:connections-B},
its spectral subspace below $m_*^2$ lies in the operator domain.
The form is strictly negative on every nonzero vector of this
subspace, which must therefore be finite-dimensional.

On each end we choose a real orthonormal basis $\mathcal B_i$
of eigenfunctions in this subspace, including the zero mode $q_i$.
We write $T_i z=\mu^2 z$ for $z\in\mathcal B_i$, where
$\mu=\mu_{i,z}\in[0,m_*)$, and count each pair $(i,z)$ separately
in sums over $\mu$. For large $|t|$ we have
$M_i(t)-\mu^2 I\ge dI$ for some $d>0$, so $(|z|^2)''\ge 2d|z|^2$.
Since $z,z'\to0$ at both ends, we compare $|z|^2$ with decaying
exponentials on the two half-lines and integrate $z''=(M_i-\mu^2 I)z$.
After decreasing $b_0$ we obtain
\[
 |z(t)|+|z'(t)|+|z''(t)|\le Ce^{-b_0|t|}.
\]

Let $\varphi$ denote the polar angle. We use the norm and inner
product of $L^2(S^1,d\varphi;\R^2)$. For a Jacobi field $\phi$
and $\lambda>0$ set $u=\sqrt r\,\phi$ and $v=e^{-\lambda r}u$.
With primes denoting radial derivatives at fixed angle, $H\phi=0$ becomes
\[
 u''=\mathcal L_r u,\qquad
 \mathcal L_r=-r^{-2}\partial_\varphi^2+M-\frac{1}{4r^2}I .
\]
Thus $v''+2\lambda v'=(\mathcal L_r-\lambda^2)v$. For
${\mathsf F}(r)=I_\lambda(\phi,r)=\|v\|^2$ we obtain
\begin{equation}\label{eq:circle-identity}
 \tfrac12 {\mathsf F}''+\lambda {\mathsf F}'
 =\|v'\|^2+\ip{(\mathcal L_r-\lambda^2)v}{v}.
\end{equation}

On the $i$th cone let $\varphi_i$ be the angle of $e_i$ and
$t=r(\varphi-\varphi_i)$ the signed arclength. Since
$y=r\sin(t/r)$ has the sign of $t$, $|y|\ge c|t|$ and
$|y-t|\le |t|^3/(6r^2)$, the decay of $M_i'$ gives
\begin{equation}\label{eq:circle-potential}
 |M(x)-M_i(t)|\le Ce^{-cr}+Cr^{-2}|t|^3 e^{-c|t|}\le Cr^{-2}.
\end{equation}
For $z\in\mathcal B_i$ set $k_{i,z}=\sqrt r\,\chi_i(\varphi)z(t)$
on this arc and extend it by zero. For $0<a\le m_*$ we have
\begin{equation}\label{eq:circle-form}
 \ip{\mathcal L_r v}{v}\ge
 (a^2-Cr^{-2})\|v\|^2
 -\sum_{\mu<a}(a^2-\mu^2)|\ip{v}{k_{i,z}}|^2 .
\end{equation}
The angular partition gives
\[
 \ip{\mathcal L_r v}{v}
 =\sum_{i=0}^3\left(\ip{\mathcal L_r(\chi_i v)}{\chi_i v}
                  -r^{-2}\|(\partial_\varphi\chi_i)v\|^2\right).
\]
For $i=0$ we use \eqref{eq:well-sector-rate} and
$D^2V(a_k)\ge m_*^2 I$. For $i\ge1$ we extend
$w_i(t)=r^{-1/2}(\chi_i v)(\varphi_i+t/r)$ by zero from the arc
to the line. The change of variables gives
\[
 \|w_i\|_2=\|\chi_i v\|,\quad
 \|\partial_t w_i\|_2=r^{-1}\|\partial_\varphi(\chi_i v)\|,\quad
 \ip{w_i}{z}_{L^2(\R)}=\ip{v}{k_{i,z}} .
\]
By \eqref{eq:circle-potential}, the forms of $\mathcal L_r$ on $\chi_i v$
and $T_i$ on $w_i$ differ by at most $Cr^{-2}\|w_i\|_2^2$.
We obtain \eqref{eq:circle-form} by projecting $w_i$ onto the
eigenspaces below $a^2$ and their orthogonal complement.

The functions $k=k_{i,z}$ in \eqref{eq:circle-form} vary with $r$.
Differentiating at fixed $\varphi$, we obtain
\[
 k'=r^{-1/2}\chi_i(z/2+tz'),\qquad
 k''=r^{-3/2}\chi_i(-z/4+tz'+t^2z''),
\]
where primes on $z$ denote derivatives in $t$. In
$(\mathcal L_r-\mu^2)k$ we use $-z''+(M_i(t)-\mu^2 I)z=0$ and
\eqref{eq:circle-potential}. Since $d\varphi=dt/r$ and the derivatives
of $\chi_i$ have support in $|t|\ge cr$, the decay of $z,z',z''$ gives
\begin{equation}\label{eq:moving-mode}
 \|k\|\le1,\qquad \|k'\|\le C/r,\qquad
 \|k''\|+\|(\mathcal L_r-\mu^2)k\|\le C/r^2 .
\end{equation}
To estimate $b(r)=\ip{u}{k}$ without a bound on $u'$ at infinity, we write
\[
 b''-\mu^2 b=f+h',\qquad
 f=\ip{u}{(\mathcal L_r-\mu^2)k-k''},\qquad h=2\ip{u}{k'} .
\]
By \eqref{eq:moving-mode}, $|f|+r^{-1}|h|\le Cr^{-2}\|u\|$.

Fix $1\le j\le L+1$ and $\beta_{j-1}<\lambda_*\le\lambda\le\beta=\beta_j$.
For $\mu<\beta$ we have $\mu\le\beta_{j-1}$. Set
$\mathsf S_\mu(x)=\sinh(\mu x)/\mu$ for $\mu>0$,
$\mathsf S_0(x)=x$ and $\mathsf C_\mu=\mathsf S_\mu'$.
We solve for $b$ on $[S,\infty)$ with $S$ large. Integrating by
parts in the term with $h'$, we obtain
\[
 \begin{aligned}
 b(r)={}&\mathsf C_\mu(r-S)b(S)+\mathsf S_\mu(r-S)(b'(S)-h(S))\\
        &+\int_S^r\{\mathsf S_\mu(r-s)f(s)+\mathsf C_\mu(r-s)h(s)\}\,ds .
 \end{aligned}
\]
Put $4c=\lambda_*-\beta_{j-1}>0$. Since $\lambda-\mu\ge4c$, we can
bound the integral term multiplied by $e^{-\lambda r}$ in absolute value by
\[
 C\int_S^r(1+r-s)e^{-4c(r-s)}s^{-1}{\mathsf F}(s)^{1/2}\,ds .
\]
Choose $C_S$ to bound both $|{\mathsf F}'(S)|$ uniformly in $\lambda$ and
the sum of $|b(S)|^2+|b'(S)-h(S)|^2$ over $\mu<\beta$. Define
\[
 {\mathsf P}(r)=C_S e^{-c(r-S)}+\int_S^r e^{-c(r-s)}s^{-2}{\mathsf F}(s)\,ds .
\]
Applying Cauchy--Schwarz with respect to $(1+x)e^{-4cx}\,dx$
on $\R_+$, we obtain
\begin{equation}\label{eq:lower-modes}
 B_{<}(v):=\sum_{\mu<\beta}|\ip{v}{k_{i,z}}|^2\le C{\mathsf P}(r).
\end{equation}

Let $a=\beta_{j+1}$ if $j\le L$ and $a=m_*$ if $j=L+1$.
Bessel's inequality on each line gives
\[
 B_\beta(v):=\sum_{\mu=\beta}|\ip{v}{k_{i,z}}|^2
 \le\sum_{i=1}^3\|w_i\|_2^2\le {\mathsf F},\qquad {\mathsf Q}:={\mathsf F}-B_\beta(v)\ge0 .
\]
Set $g=a^2-\beta^2$. At $\beta=m_*$ the sum defining $B_\beta$
is empty and $g=0$. By \eqref{eq:circle-identity},
\eqref{eq:circle-form} and \eqref{eq:lower-modes},
\[
 {\mathsf F}''+2\lambda {\mathsf F}'\ge 2(\beta^2-\lambda^2){\mathsf F}+2g{\mathsf Q}-C(r^{-2}{\mathsf F}+{\mathsf P}).
\]
Set $Y={\mathsf F}'+C_1{\mathsf P}$ with $C_1\ge\max\{1,C,C/(2\lambda_*-c)\}$.
Since ${\mathsf P}'=r^{-2}{\mathsf F}-c{\mathsf P}$,
\[
 Y(S)\ge0,\qquad
 Y'+2\lambda Y\ge 2g{\mathsf Q}+(C_1-C)r^{-2}{\mathsf F}+
                  \big((2\lambda-c)C_1-C\big){\mathsf P}\ge2g{\mathsf Q} .
\]
Thus $Y\ge0$. We choose $A$ so that $Ac>C_1$. For all large $r$
we have, uniformly in $\lambda\in[\lambda_*,\beta]$,
\begin{equation}\label{eq:circle-monotone}
 \begin{aligned}
 Z&=e^{-A/r}({\mathsf F}-A{\mathsf P}),\qquad {\mathsf P}'=-(c-A/r^2){\mathsf P}+r^{-2}e^{A/r}Z,\\
 Z'&=e^{-A/r}\big[{\mathsf F}'+(Ac-A^2/r^2){\mathsf P}\big]\ge e^{-A/r}Y\ge0 .
 \end{aligned}
\end{equation}

If $Z$ has a finite limit, the forcing term in the equation for ${\mathsf P}$ is
$O(r^{-2})$ and the damping coefficient is bounded below by a positive
constant for large $r$. Hence ${\mathsf P}\to0$ and ${\mathsf F}$ has the same limit as $Z$. If
$Z\to\infty$, then ${\mathsf F}\to\infty$ since ${\mathsf P}\ge0$. This proves the existence of
the limit in \eqref{eq:circle-criterion}.

If ${\mathsf F}\to0$, monotonicity gives $Z\le0$ for all large $r$. Then
${\mathsf F}\le A{\mathsf P}$ and ${\mathsf P}'\le-c{\mathsf P}/2$, so
\[
 I_{\lambda-\epsilon}(\phi,r)=e^{2\epsilon r}{\mathsf F}(r)\longrightarrow0
 \qquad(0<\epsilon<c/4).
\]
If $I_\beta(\phi,r)\to0$, we reach any fixed
$\lambda_*\in(\beta_{j-1},\beta)$ in finitely many such steps. Hence
\begin{equation}\label{eq:circle-descent}
 I_\lambda(\phi,r)\to0\qquad(\beta_{j-1}<\lambda<\beta).
\end{equation}

For $1\le j\le L+1$ define
$\mathcal N_j=\{\phi:H\phi=0,\ I_{\beta_j}(\phi,r)\to0\}$.
By definition $\mathcal N_j\subseteq\mathcal N_{j+1}$ for $j\le L$.
Fix $1\le j\le L$ and let $\phi_1,\ldots,\phi_d$ be Jacobi fields
linearly independent modulo $\mathcal N_j$. With $\beta=\beta_j$,
put $v_\ell=\sqrt r\,e^{-\beta r}\phi_\ell$ and
$G=(\ip{v_\ell}{v_m})_{\ell,m=1}^d$. If $d>d_j$, then for some
$c_0,\kappa>0$ depending on the family we have
\begin{equation}\label{eq:gram-growth}
 \det G(r)\ge c_0 e^{\kappa r}\qquad\hbox{for all large }r.
\end{equation}

For arbitrary $d$ we apply the estimates at $\lambda=\beta$ to
$\sum_\ell\xi_\ell\phi_\ell$, $\xi\in\R^d$, with the common initial
bound $C_S|\xi|^2$. We identify the quadratic forms with their
matrices. Then ${\mathsf F}$ corresponds to the Gram matrix $G$ and
${\mathsf P}(S)=C_S I_d$. For each unit
vector $\xi$, the limits of $\xi^T Z\xi$ and $\xi^T G\xi$ coincide
and are positive or infinite by independence modulo $\mathcal N_j$.
Monotonicity of $Z$ and compactness of the unit sphere give a common
radius $R$ with $Z(R)>0$.

We take $R$ large enough that $c-A/R^2\ge c/2$. Then ${\mathsf P}(R)\le C Z(R)$
and $Z(s)\le Z(r)$ for $R\le s\le r$. We integrate the equation for ${\mathsf P}$
in \eqref{eq:circle-monotone} and split the integral at $r/2$.
For $r\ge2R$ we obtain, in the order of quadratic forms,
\[
 \begin{aligned}
 0\le {\mathsf P}(r)&\le e^{-c(r-R)/2}{\mathsf P}(R)
      +C\int_R^r e^{-c(r-s)/2}s^{-2}Z(s)\,ds\\
 &\le C\left(e^{-cr/4}\Big(1+\int_R^{r/2}s^{-2}\,ds\Big)
       +r^{-2}\int_{r/2}^r e^{-c(r-s)/2}\,ds\right) Z(r)\\
 &\le Cr^{-2}Z(r).
 \end{aligned}
\]
The identity $G=e^{A/r}Z+A{\mathsf P}$ and \eqref{eq:lower-modes} now give
\begin{equation}\label{eq:gram-relative}
 Z\le G\le(1+C/r)Z,\qquad 0\le B_{<}\le Cr^{-2}Z .
\end{equation}

Suppose $d>d_j$. On each interval $[R,R+1]$ with $R$ large we fix
$D=Z(R)^{-1/2}$ and write $\widehat X=D^T X D$. By
\eqref{eq:gram-relative}, $\widehat G\ge\widehat Z\ge I_d$.
For each $r$ the form $\widehat B_\beta$ is a sum of $d_j$ squares
of linear forms, so its kernel has dimension at least $d-d_j$.
On this kernel $\widehat {\mathsf Q}=\widehat G-\widehat B_\beta$ agrees with $\widehat
G$ and hence dominates the identity. Since $\widehat {\mathsf Q}$ is nonnegative on the
whole space, $\operatorname{tr}\widehat {\mathsf Q}\ge d-d_j$. This bound holds at each
radius, even though the kernel may vary with $r$.
We integrate $Y'+2\beta Y\ge2g{\mathsf Q}$ and use $2e^{-A/r}\ge1$ in
\eqref{eq:circle-monotone} to obtain
\[
 \widehat Z'(r)\ge g\int_R^r e^{-2\beta(r-s)}\widehat {\mathsf Q}(s)\,ds .
\]
Since $\widehat Z(R+1)\ge\widehat Z(R)=I_d$, a second integration gives
\[
 \begin{aligned}
 \frac{\det Z(R+1)}{\det Z(R)}
 &=\det\widehat Z(R+1)
 \ge 1+\operatorname{tr}(\widehat Z(R+1)-I_d)\\
 &\ge 1+g(d-d_j)\int_0^1(1-t)e^{-2\beta t}\,dt>1 .
 \end{aligned}
\]
The last bound is independent of $R$. Iteration and monotonicity
of $\det Z$ give \eqref{eq:gram-growth} since $G\ge Z$.

It follows that $\dim(\mathcal N_{j+1}/\mathcal N_j)\le d_j$.
Otherwise we could choose $d=d_j+1$ independent classes with
representatives $\phi_\ell\in\mathcal N_{j+1}$. With $\kappa$ from
\eqref{eq:gram-growth} we take
$0<\epsilon<\min\{\beta_{j+1}-\beta_j,\kappa/(2d)\}$.
Hadamard's inequality and \eqref{eq:circle-descent} at $\beta_{j+1}$ give
\[
 c_0 e^{\kappa r}\le\det G(r)
 \le e^{2d\epsilon r}\prod_{\ell=1}^d I_{\beta_j+\epsilon}(\phi_\ell,r)
 =o(e^{2d\epsilon r}),
\]
which contradicts $2d\epsilon<\kappa$.

\subsection{Construction and dimension at the critical rates}

To construct a Jacobi field of growth rate $\beta_j$, we solve for a more slowly growing correction using surjectivity at an intermediate weight. For
$1\le j\le L+1$ and $\beta_{j-1}<\delta<\beta_j$,
\begin{equation}\label{eq:radial-surjection}
 A_{-\delta}=e^{-\delta\langle x\rangle}H e^{\delta\langle x\rangle}
       :H^2(\R^2;\R^2)\longrightarrow L^2(\R^2;\R^2)
 \quad\hbox{is onto}.
\end{equation}

Let $\ell=\langle x\rangle$ and $\tau=\pm\delta$. Then
\[
 A_\tau=e^{\tau\ell}He^{-\tau\ell}
       =H+2\tau\nabla\ell\cdot\nabla+\tau\Delta\ell-\tau^2|\nabla\ell|^2.
\]
Replacing $\ell$ and $M$ by $s$ and $M_i(y)$ gives the end operator
of Section~\ref{sec:nondegeneracy} with $T_i$ and $\tau$ as above.
We complexify and take the Fourier transform in $s$ to obtain
$T_i+\xi^2-\delta^2+2\mathrm i\tau\xi$. On each eigenspace with
$\mu\le\beta_{j-1}$ we have
\[
 |\mu^2+\xi^2-\delta^2+2\mathrm i\tau\xi|^2
 =(\xi^2+(\delta-\mu)^2)(\xi^2+(\delta+\mu)^2)
 \ge(\delta^2-\beta_{j-1}^2)^2 .
\]
On the orthogonal complement of these eigenspaces the real part
is at least $\xi^2+\beta_j^2-\delta^2>0$. Plancherel's theorem
gives the $L^2$ estimate for both signs of $\tau$. Using
$\|\nabla w\|_2\le\epsilon\|\Delta w\|_2+C_\epsilon\|w\|_2$,
we obtain \eqref{eq:end-model-estimate} for these end operators.

For $0<\vartheta\le\theta$ we have on $|y|<2\vartheta s$, $r>R$,
\[
 |\nabla\ell-e_i|\le C(\vartheta+R^{-1}),\qquad
 \Delta\ell=\ell^{-1}+\ell^{-3},\qquad 1-|\nabla\ell|^2=\ell^{-2}.
\]
The difference between $A_\tau$ and the end operator thus has norm
at most $C_\delta(\vartheta+R^{-1}+e^{-cR})$ from $H^2$ to $L^2$.
For fixed $\delta$ we choose $\vartheta$ small and then $R$ large
to absorb this error.

For $w$ supported in $r>R$ outside the narrower cones $|y|<\vartheta s$,
integration by parts cancels the real part of the drift with the term
$\tau\Delta\ell$. By \eqref{eq:well-sector-rate} with this cone width,
\[
 \Re\ip{A_\tau w}{w}
 \ge \|\nabla w\|_2^2+(m_*^2-\delta^2-o(1))\|w\|_2^2 .
\]
Since $\delta<m_*$, we obtain the same $H^2$ estimate there.
The partition of Proposition~\ref{prop:weighted-linear}, adapted to
$\vartheta$, gives a commutator bound of
$C_{\delta,\vartheta}R^{-1}\|w\|_{H^2}$ in $L^2$. Absorbing this term
for large $R$ and applying the interior estimate gives
\eqref{eq:weighted-apriori} with $A_\tau$ in place of $H_\delta$.
Compactness of restriction to $H^1(B_{2R})$ gives a finite-dimensional
kernel and the estimate without the local term on its $H^2$ orthogonal
complement. Hence $A_\tau$ has closed range.

If $z\in L^2$ annihilates the range of $A_{-\delta}$, then
$A_\delta z=0$ in the sense of distributions. We write the drift
as a divergence plus a bounded multiple of $z$ to obtain
$(1-\Delta)z\in H^{-1}$. Hence $z\in H^1$, and the equation then
gives $z\in H^2$. The Jacobi field $e^{-\delta\ell}z$ tends to zero,
so $e^{-\delta\ell}z=\xi\cdot\nabla U$ for some $\xi\in\R^2$ by the
description of $\mathcal K_0$. On each end we let $s\to\infty$ with
$y$ fixed. By \eqref{eq:end-decay}, $(\xi\cdot n_i)Q_i'(y)=0$.
The $n_i$ span $\R^2$, so $z=0$, proving \eqref{eq:radial-surjection}.

Put $\beta=\beta_j$ and let $P$ be a $C^2$ field such that
$|HP|\le Ce^{(\beta-c)r}$ for some $c>0$. For
$\max\{\beta_{j-1},\beta-c\}<\delta<\beta$, we have
$e^{-\delta\ell}HP\in L^2$. We solve for $w$ in the $H^2$
orthogonal complement of $\ker A_{-\delta}$ and define $\Phi$ by
\begin{equation}\label{eq:critical-correction}
 A_{-\delta}w=-e^{-\delta\langle x\rangle}HP,\qquad
 \Phi=P+e^{\delta\langle x\rangle}w .
\end{equation}
Then $H\Phi=0$, and Sobolev embedding gives
\[
 |\Phi-P|\le Ce^{\delta r},\qquad
 \|e^{-\beta r}(\Phi-P)\|_{L^2(\partial B_r)}
       \le C\sqrt r\,e^{-(\beta-\delta)r}\longrightarrow0 .
\]

For $1\le j\le L$ we choose $\theta$ so small that $m_*\theta<b_0/2$.
For $z\in\mathcal B_i$ with $T_i z=\beta^2z$ we set
\[
 p_{i,z}=e^{\beta s}z(y),\qquad
 \zeta=\eta(s)\chi_i,\qquad P_{i,z}=\zeta p_{i,z},
\]
where $\eta$ is a smooth cutoff vanishing for $s\le S_0$ and equal
to one for large $s$. We extend $P_{i,z}$ by zero outside the cone.
Since $(-\Delta+M_i(y))p_{i,z}=0$, we have
\[
 HP_{i,z}=\zeta(M-M_i(y))p_{i,z}
        -2\nabla\zeta\cdot\nabla p_{i,z}-(\Delta\zeta)p_{i,z}.
\]
The terms containing derivatives of $\eta$ have compact support.
On the support of the angular derivatives, $s\le r/\sqrt{1+\theta^2}$,
whereas $s\ge c_1r$ throughout the cone. Thus the exponential decay
of $M-M_i(y)$ gives $|HP_{i,z}|\le Ce^{(\beta-c)r}$ for some $c>0$.
By \eqref{eq:critical-correction} we obtain $d_j$ Jacobi fields
$\Phi_{i,z}\in\mathcal K_\beta$.

We compute the Gram matrix of $e^{-\beta r}\Phi_{i,z}$ in
$L^2(\partial B_r;\R^2)$. The weighted corrections tend to zero in
this space. The principal terms on distinct ends have disjoint
supports, while those on the same end contribute
\[
 \int_{|y|<2\theta s} \eta(s)^2\chi_i^2e^{-2\beta(r-s)}\frac r s
                z(y)\cdot\widetilde z(y)\,dy,\qquad s=\sqrt{r^2-y^2}.
\]
For fixed $y$, $r-s\to0$ and $r/s\to1$. The integrand extended by
zero is bounded by $C_\theta|z(y)||\widetilde z(y)|$. By dominated
convergence the integral tends to $\ip{z}{\widetilde z}_{L^2(\R)}$,
so the Gram matrix tends to $I_{d_j}$.

At $\beta=m_*$ choose a well $a_k$ and a unit vector $v_0$ with
$D^2V(a_k)v_0=m_*^2v_0$. Let $I$ be an open arc with $\overline I$
in the interior of the $k$th sector. We choose a smooth angular
cutoff $\chi$ supported in the interior of this sector and equal
to one near $\overline I$. Narrowing the cones, we have
\eqref{eq:well-sector-rate} on $\operatorname{supp}\chi$ for large $r$.
For $a\in C_c^\infty(I;\R)$ set
\[
 P_a(x)=\eta(r)\chi(x/r)v_0\int_I e^{\beta x\cdot\omega}a(\omega)\,d\omega ,
\]
where $d\omega$ denotes arclength measure and $\eta$ is a smooth cutoff
vanishing near zero and equal to one for large $r$.
Each field $e^{\beta x\cdot\omega}v_0$ solves the equation with
matrix $D^2V(a_k)$. On the support of the angular derivatives we have
$x\cdot\omega\le(1-c_1)r$ for all $\omega\in I$ and some $c_1>0$.
Thus \eqref{eq:well-sector-rate} gives
$|HP_a|\le C_a e^{(\beta-c)r}$ with $c>0$ independent of $a$.
We can therefore use the same $\delta$ in \eqref{eq:critical-correction}
for all $a$, so $\Phi_a$ depends linearly on $a$.

We extend $a$ by zero to $S^1$ and denote rotation through $z$
by $R_z$. Uniformly in $\nu\in S^1$ we have
\[
 \sqrt r\int_{-\pi}^{\pi}e^{-\beta r(1-\cos z)}a(R_z\nu)\,dz
 \longrightarrow\sqrt{2\pi/\beta}\,a(\nu).
\]
After the substitution $u=\sqrt r\,z$, the integrand converges to
$e^{-\beta u^2/2}a(\nu)$ uniformly in $\nu$ for bounded $u$ and is
bounded by $\|a\|_\infty e^{-2\beta u^2/\pi^2}$. Since $\chi a=a$
and the correction is $O(e^{\delta r})$,
\[
 \sqrt r\,e^{-\beta r}\Phi_a(r\nu)
 \longrightarrow \sqrt{2\pi/\beta}\,a(\nu)v_0
 \quad\hbox{uniformly on }S^1.
\]
Consequently
\begin{equation}\label{eq:phase-mass}
 \Phi_a\in\mathcal K_{m_*},\qquad
 \lim_{r\to\infty} I_{m_*}(\Phi_a,r)
        =\frac{2\pi}{m_*}\|a\|_{L^2(I)}^2 .
\end{equation}
Every field in $\mathcal S_L$ grows at a strictly smaller exponential
rate. Thus $a\mapsto[\Phi_a]$ is injective modulo $\mathcal S_L$.

\begin{proof}[Proof of Theorem~\ref{thm:critical}]
For a Jacobi field $\phi$, $\lambda>0$ and $|x|=R>1$, interior
estimates and Sobolev embedding give
\[
 |\phi(x)|^2\le C\int_{B_1(x)}|\phi|^2
 \le Ce^{2\lambda(R+1)}\int_{R-1}^{R+1} I_\lambda(\phi,r)\,dr .
\]
In particular, $\mathcal N_j\subseteq\mathcal K_{\beta_j}$.
If $\phi\in\mathcal N_1$, we take
$0<\lambda<\min\{\beta_1,\varepsilon_*\}$ in \eqref{eq:circle-descent}.
The interior estimate gives $\phi\in\mathcal K_{\varepsilon_*}=\mathcal J$.
Conversely, the rigid motion fields grow at most linearly, so
$\mathcal N_1=\mathcal J=\mathcal S_0$.

For $1\le j\le L$ let $E_j$ be the span of the $d_j$ fields
$\Phi_{i,z}$ at $\beta_j$. Their weighted Gram matrix tends to
$I_{d_j}$, so they are independent modulo $\mathcal N_j$.
For $\phi\in\mathcal K_\alpha$ we have
$I_\lambda(\phi,r)\le C_\phi r e^{-2(\lambda-\alpha)r}$. Hence
\[
 \mathcal N_j\oplus E_j\subseteq\mathcal K_{\beta_j}
 \subseteq\mathcal N_{j+1}.
\]
The bound $\dim(\mathcal N_{j+1}/\mathcal N_j)\le d_j$ forces equality
in both inclusions. Thus $\mathcal N_{j+1}=\mathcal S_j$ for $0\le j\le L$,
which proves \eqref{eq:circle-criterion} even when $L=0$.
If $0<\alpha<m_*$ and $\beta_j\le\alpha<\beta_{j+1}$, then
\[
 \mathcal S_j\subseteq\mathcal K_\alpha
 \subseteq\mathcal N_{j+1}=\mathcal S_j .
\]
Since $\dim\mathcal K_0=2$ and $\dim\mathcal J=3$, the direct sums
and the injection given by \eqref{eq:phase-mass} prove
\eqref{eq:critical-count}.

For $1\le j\le L$, the decomposition
\begin{equation}\label{eq:discrete-span}
 \mathcal S_j=\mathcal K_{\beta_j}=\mathcal S_{j-1}\oplus E_j
\end{equation}
and the Gram matrix limit give a finite limit of $I_{\beta_j}$ on
$\mathcal S_j$, positive precisely off $\mathcal S_{j-1}$.
At $m_*$ every nonzero $a$ in \eqref{eq:phase-mass} gives a finite
positive limit. For $\phi\notin\mathcal S_j$ and $1\le j\le L$,
\eqref{eq:circle-criterion} at $\beta_{j+1}$ gives, for large $r$,
\begin{equation}\label{eq:extra-field}
 I_{\beta_j}(\phi,r)
 =e^{2(\beta_{j+1}-\beta_j)r}I_{\beta_{j+1}}(\phi,r)
 \ge c_\phi e^{2(\beta_{j+1}-\beta_j)r}.
\end{equation}
The exponent is optimal by the finite positive limit attained at
$\beta_{j+1}$.
\end{proof}

For $\phi\in\mathcal S_j$ with $1\le j\le L$ and $\mu_{i,z}=\beta_j$,
the coefficient of $\Phi_{i,z}$ in \eqref{eq:discrete-span} is
\[
 \lim_{s\to\infty}e^{-\beta_j s}
    \int_\R\chi_i\phi(se_i+yn_i)\cdot z(y)\,dy .
\]
On the $i$th end the principal terms give the corresponding
coordinates by dominated convergence and orthonormality.
The corrections and the fields in $\mathcal S_{j-1}$ are bounded
by $Ce^{\delta r}$ for some $0<\delta<\beta_j$. Since
$r-s\le\theta|y|$ on the cone and $m_*\theta<b_0/2$, their
contribution is at most
\[
 Ce^{-(\beta_j-\delta)s}\int_\R e^{\delta\theta|y|}|z(y)|\,dy=o(1).
\]

For $\lambda>0$ and $p\in\R$ set
\[
 \mathcal Z_p(\lambda)=\{\phi:H\phi=0,\ \langle x\rangle^{-p}
                    e^{-\lambda r}\phi\in L^2(\R^2;\R^2)\}.
\]

\begin{corollary}\label{cor:critical-weights}
The critical weighted spaces satisfy
\begin{equation}\label{eq:critical-weights}
 \mathcal Z_p(\beta_j)=
 \begin{cases}
 \mathcal S_{j-1},&p\le1/2,\quad 1\le j\le L+1,\\
 \mathcal S_j,&p>1/2,\quad 1\le j\le L .
 \end{cases}
\end{equation}
For $p>1/2$ the quotient $\mathcal Z_p(m_*)/\mathcal S_L$ is
infinite-dimensional. For $\delta>0$,
$\mathcal Z_0(\delta)=\mathcal J$ if and only if $\delta\le\beta_1$.
\end{corollary}

\begin{proof}
By polar integration the squared weighted norm is
$\int_0^\infty(1+r^2)^{-p}I_{\beta_j}(\phi,r)\,dr$.
On $\mathcal S_{j-1}$ this is finite for every $p$ by the strictly smaller
exponential growth rate. Otherwise \eqref{eq:circle-criterion} gives a positive
or infinite limit of $I_{\beta_j}$, hence divergence for $p\le1/2$
(logarithmic at equality for a finite limit).
For $p>1/2$ and $j\le L$ the finite limit on $\mathcal S_j$ and
\eqref{eq:extra-field} outside it give \eqref{eq:critical-weights}.
At $m_*$ the fields in \eqref{eq:phase-mass} give infinitely many
independent classes modulo $\mathcal S_L$ for $p>1/2$.

For $0<\delta\le\beta_1$ we have
$\mathcal J\subseteq\mathcal Z_0(\delta)\subseteq
\mathcal Z_0(\beta_1)=\mathcal J$. For $\delta>\beta_1$,
$\mathcal Z_0(\delta)$ contains $\mathcal K_{\beta_1}\supsetneq\mathcal J$.
Since $0\le\langle x\rangle-r\le1$, this is equivalent to
$\{\phi:H\phi=0,\ e^{-\delta\langle x\rangle}\phi\in L^2\}=\mathcal J$
precisely for $0<\delta\le\beta_1$.
\end{proof}

\section*{Statements and Declarations}
\medskip
\noindent\textbf{Funding.}
The first author is supported by the National Natural Science Foundation
of China under Grant No.~12471111 and the National Key Research and
Development Program of China under Grant No.~2022YFA1006800.
The second author is supported by the National Natural Science Foundation
of China under Grant No.~12271004 and the Anhui Provincial Funding Projects
under Grant Nos.~gxbjZD2022009 and 2308085J10.
The third author is partially supported by the Hong Kong General Research
Fund of the Research Grants Council of Hong Kong under the project
``New frontiers in singularity formations in nonlinear partial differential equations.''

\medskip
\noindent\textbf{Competing interests.}
The authors have no relevant financial or non-financial interests to disclose.

\medskip
\noindent\textbf{Data availability.}
No datasets were generated or analysed in this study.

\medskip
\noindent\textbf{AI assistance.}
ChatGPT assisted with mathematical exploration, calculations, literature
searches, English drafting and revision, and LaTeX preparation.

\begingroup
\small
\setlength{\bibsep}{3pt plus 1pt minus 1pt}

\endgroup

\Needspace{16\baselineskip}
\bigskip
\begingroup\small
\noindent\textsc{Weiwei Ao}\par
\noindent School of Mathematics and Statistics, Wuhan University, Wuhan 430072, China\par
\noindent\textit{Email:} \texttt{wwao@whu.edu.cn}\par
\medskip
\noindent\textsc{Mingwen Fei}\par
\noindent School of Mathematics and Statistics, Anhui Normal University, Wuhu 241002, China\par
\noindent\textit{Email:} \texttt{mwfei@ahnu.edu.cn}\par
\medskip
\noindent\textsc{Juncheng Wei}\par
\noindent Department of Mathematics, The Chinese University of Hong Kong, Shatin, N.T., Hong Kong\par
\noindent\textit{Email:} \texttt{wei@math.cuhk.edu.hk}\par
\medskip
\noindent\textsc{Lukang Yan}\par
\noindent School of Mathematics and Statistics, Anhui Normal University, Wuhu 241002, China\par
\noindent\textit{Email:} \texttt{ylk00@ahnu.edu.cn}\par
\endgroup
\end{document}